\documentclass[11pt]{amsart}
\usepackage[T1]{fontenc}
\usepackage{lmodern,microtype}
\usepackage[margin=1.05in,bottom=1in]{geometry}
\usepackage{amsmath,amssymb,amsthm,mathtools}
\usepackage{booktabs,tabularx,array}
\usepackage{tikz}
\usetikzlibrary{arrows.meta,cd}
\usepackage[hidelinks]{hyperref}
\newtheorem{theorem}{Theorem}[section]
\newtheorem{corollary}[theorem]{Corollary}
\newtheorem{proposition}[theorem]{Proposition}
\newtheorem{lemma}[theorem]{Lemma}
\theoremstyle{remark}
\newtheorem{remark}[theorem]{Remark}
\numberwithin{equation}{section}
\newcommand{\CCFHComplex}{\mathbb C}
\newcommand{\D}{\mathbb D}
\newcommand{\HH}{\mathcal H}
\newcommand{\EE}{\mathcal E}
\newcommand{\BB}{\mathcal B}
\newcommand{\norm}[1]{\left\lVert#1\right\rVert}
\newcommand{\gen}[2]{[#1]_{#2}}
\newcommand{\sot}{\xrightarrow{\mathrm{SOT}}}
\AddToHook{env/proof/begin}{%
  \renewcommand{\medskip}{\vspace{0.6\baselineskip}}%
}

\AddToHook{cmd/enumerate/after}{}
\AddToHook{cmd/itemize/after}{}

\DeclareMathOperator{\Lat}{Lat}
\DeclareMathOperator{\ran}{ran}
\DeclareMathOperator{\gap}{gap}
\DeclareMathOperator{\ind}{ind}
\title[Bergman invariant subspaces with gaps]{A Construction of Bergman Invariant Subspaces with Infinite-Dimensional Gaps}
\author[B. Chen]{Bonan Chen}
\address{School of Mathematical Sciences\\ Soochow University\\ Suzhou 215006\\ P. R. China}
\email{bnchen@suda.edu.cn}
\author[G. Cheng]{Guozheng Cheng}
\address{School of Mathematical Sciences\\ Dalian University of Technology\\ Dalian 116024\\ P. R. China}
\email{gzhcheng@dlut.edu.cn}
\author[X. Fang]{Xiang Fang}
\address{Department of Applied Mathematics\\ National Yang Ming Chiao Tung University\\ Hsinchu 30010\\ Taiwan}
\email{xfang@nycu.edu.tw}
\author[S. Hou]{Shengzhao Hou}
\address{School of Mathematical Sciences\\ Soochow University\\ Suzhou 215006\\ P. R. China}
\email{shou@suda.edu.cn}
\makeatletter
\@ifundefined{subjclassname@2020}{%
  \@namedef{subjclassname@2020}{\textup{2020} Mathematics Subject Classification}}{}
\makeatother
\date{}
\hypersetup{pdftitle={A Construction of Bergman Invariant Subspaces with Infinite-Dimensional Gaps},pdfauthor={Bonan Chen, Guozheng Cheng, Xiang Fang, Shengzhao Hou},pdfsubject={Bergman invariant subspaces and the Hilbert space invariant subspace problem},pdfkeywords={Bergman space, invariant subspace problem, wandering subspaces}}

\makeatletter
\renewcommand{\l@subsection}{\@tocline{2}{0pt}{2.5pc}{5pc}{}}
\makeatother
\begin{document}

\begin{abstract}
We construct closed invariant subspaces $N\subsetneq M$ of the Bergman space $A^2(\D)$
such that $M/N$ is infinite-dimensional
and no closed invariant subspace lies strictly between $N$ and $M$.
Both subspaces are specified by explicit families of analytic functions.
The construction refines the finite-block method of Claude (Anthropic) \cite{Claude2026},
and the quotient operator on $M/N$ is quasinilpotent.

More generally, for any fixed nonzero invariant subspace $M$,
we realize every operator $T$ on $M\ominus zM$ with $r(T)<1$, up to similarity,
as the quotient operator on $M/N_T$.
The map $T\mapsto N_T$ is bi-Lipschitz on each ball $\norm T\leq\rho<1$
with respect to the operator norm and the gap metric.
Combined with the finite-index theorem of Guo, He, and Hou \cite{GHH2010},
it gives the following characterization:
$M$ contains a maximal closed invariant subspace of infinite codimension in $M$
if and only if $\dim(M\ominus zM)=\infty$.

For the explicit pair $N\subsetneq M$ constructed above,
we obtain invariant subspaces $N_n$ converging to $N$ in the gap metric.
The quotient operator on $M/N_n$ is nilpotent of order $d_n$, where $d_n\to\infty$.
For each $n$, we construct a chain of invariant subspaces
\[
 N_n=L_{n,0}\subsetneq L_{n,1}\subsetneq\cdots
 \subsetneq L_{n,d_n}=M.
\]
Each successive quotient is infinite-dimensional.
The orthogonal projections satisfy
\[
 P_{L_{n,1}}\to P_N,\qquad
 P_{L_{n,d_n-1}}\to P_M
\]
in the strong operator topology.
However, for all sufficiently large $n$,
every intermediate projection remains at distance one from both $P_N$ and $P_M$ in operator norm.
\end{abstract}

\maketitle

\tableofcontents

\section{Introduction}\label{intro:section}

In this paper we shall construct closed invariant subspaces $N\subsetneq M$ of the Bergman space
such that $M/N$ is infinite-dimensional
and there is no closed invariant subspace strictly between $N$ and $M$.
We then study quotient realizations, local deformation, and nearby invariant intervals.

Let $A^2(\D)$ be the Bergman space, with
\[
 \norm f^2=\int_{\D} |f(z)|^2\,\frac{dA(z)}\pi,
 \qquad dA(z)=dx\,dy,
\]
and let $(M_zf)(z)=zf(z)$.
Unless another operator is specified, an invariant subspace is a closed subspace invariant under $M_z$.
The \emph{index} of such a subspace $M$ is the dimension of its wandering subspace,
$$\ind M=\dim(M\ominus zM).$$ 

All Hilbert spaces are complex,  and  we omit subscripts on inner products and norms
when the underlying spaces are clear.
We write $\BB(X,Y)$ for the space of bounded linear operators from $X$ to $Y$,
$\BB(X)=\BB(X,X)$, and $r(T)$ for the spectral radius of $T$.

Let $\Lat(T)$ denote the lattice of closed $T$-invariant subspaces
and $P_E$ the orthogonal projection onto a closed subspace $E$.
The \emph{gap distance} between two closed subspaces $E,F$ of the same Hilbert space is
$$\gap(E,F)=\norm{P_E-P_F}.$$

Given invariant subspaces $N\subsetneq M$,
write $[N,M]_{\mathrm{inv}}$ for the invariant interval between them,
that is, the set of all closed invariant subspaces $L$ satisfying $N\subseteq L\subseteq M$.
We say that this is \emph{an infinite-dimensional gap} if
\[
 [N,M]_{\mathrm{inv}}=\{N,M\},\qquad \dim(M/N)=\infty.
\]
In particular, $N$ is maximal among proper invariant subspaces of $M$;
maximality here is relative to $M$, not to the full Bergman space.

The invariant subspace problem asks
whether every bounded operator on a separable infinite-dimensional complex Hilbert space
has a nonzero \emph{proper} closed invariant subspace.
The question has an equivalent formulation in the Bergman space (see \cite[p.~277]{ARS}):
if $N\subsetneq M$ are closed invariant subspaces and $\dim(M/N)\geq 2$,
does there exist a closed invariant subspace $L$ such that $N\subsetneq L\subsetneq M$?  
 Indeed, multiplication by $z$ induces an operator on $M/N$,
represented on $M\ominus N$ by the compression of $M_z$.
Conversely, the universality theorem for strict contractions of Apostol, Bercovici, Foia\c{s}, and Pearcy \cite{ABFP1985}
realizes any bounded operator, after nonzero scalar rescaling,
as such a compression (see also \cite{BFP1985}).
See Hedenmalm, Richter, and Seip \cite[Corollary 6.2]{HRS1996},
Aleman, Richter, and Sundberg \cite[p.~277]{ARS},
and Guo, He, and Hou \cite{GHH2010} for this connection.

\subsection{Origin of the method and Bergman-space context}

Claude (Anthropic) \cite{Claude2026} coupled cyclic nilpotent blocks
and used polynomials in the resulting operator to rule out nontrivial closed invariant subspaces.
The classical compression theorem then gives the existence of an infinite-dimensional Bergman gap.
Badea \cite{Badea2026} and Nayak \cite{Nayak2026} give detailed accounts of Claude's construction
and show how to choose the perturbations so that the limit is quasinilpotent.
We include the finite-block argument of \cite[Lemmas~3.1--3.2 and Sections~4--5]{Claude2026} with this refinement.
Our construction specifies both the analytic generators and the operator matrix.

In \cite[Section~7]{Claude2026}, Claude credits OpenAI's backward-intertwiner construction \cite{OpenAI2026},
as summarized by Xie \cite[Section~9.4.3]{Xie2026}, as a source of inspiration.
This earlier work on hyperinvariant subspaces draws on Domar \cite{Domar1981},
Grabiner \cite{Grabiner1982}, and Atzmon and Sodin \cite{AtzmonSodin1999}.

Hedenmalm, Richter, and Seip \cite{HRS1996} realized every strict contraction on a separable Hilbert space,
up to unitary equivalence, as a quotient operator on $M/N$,
with both $N$ and $M$ contained in any prescribed invariant subspace of infinite index.
For a prescribed upper endpoint $M$ of infinite index, $(M_z|_M)^*$ is onto with infinite-dimensional kernel and hence universal by Caradus's criterion \cite{Caradus1969}.
Taking adjoints shows that every bounded operator on $\ell^2$ can be realized as a quotient operator on some $M/N$, up to similarity and multiplication by a nonzero scalar.
Here we fix an arbitrary nonzero invariant subspace $M$
and realize every $T\in\BB(M\ominus zM)$ with $r(T)<1$, up to similarity, as a quotient operator on $M/N_T$.
We then study how $N_T$ and $[N_T,M]_{\mathrm{inv}}$ vary with $T$.

Building on the higher-index constructions of Hedenmalm \cite{Hedenmalm1993}
and Hedenmalm, Richter, and Seip \cite{HRS1996},
we use interpolation on sparse rings to obtain explicit estimates.
The discrete representation of point evaluation and the factorization of its weights
have precedents in Brown, Shields, and Zeller \cite{BSZ1960}
and Aleman, Richter, and Sundberg \cite[Proposition~7.3]{ARS2002}.
The realization for fixed $M$ uses the coefficient estimates of Aleman, Richter, and Sundberg \cite{ARS}
and fits within Shimorin's analytic model \cite{Shimorin2001}.

\subsection{An explicit infinite-dimensional gap}

For $\mathcal F\subseteq A^2(\D)$, let $[\mathcal F]$ be the closed invariant subspace generated by $\mathcal F$.
Our first theorem gives explicit generators for both subspaces.

\begin{samepage}
\begin{theorem}\label{intro:A}
There are nonzero closed invariant subspaces $N\subsetneq M\subsetneq A^2(\D)$ such that
\[
 \dim(M/N)=\infty,\qquad [N,M]_{\mathrm{inv}}=\{N,M\}.
\]
The quotient operator $Q$ on $M/N$, defined by $Q(f+N)=zf+N$, is quasinilpotent.
More precisely, there are functions $f_j,h_j\in A^2(\D)$
and an operator $T_*=(t_{ij})$ on $\ell^2$ with $\norm{T_*}\leq 1/16$
such that $Q$ is similar to $T_*$ and
\[
 M=[f_j:j\ge1],\qquad N=[h_j:j\ge1],\qquad
 h_j=zf_j-\sum_{i=1}^{\infty}t_{ij}f_i.
\]
The functions $f_j$ are given by convergent series of normalized Bergman kernels.
For each $j$, the series $\sum_{i=1}^{\infty}t_{ij}f_i$ converges in the Bergman norm.
\end{theorem}
\end{samepage}

Thus the quotient operator $Q$ in Theorem~\ref{intro:A} acts on a separable infinite-dimensional Hilbert space
and has no nontrivial closed invariant subspaces.
Sections~\ref{sec:transfer}--\ref{sec:application} give a direct proof of Theorem~\ref{intro:A},
without invoking the general compression theorem
or assuming the existence of a counterexample to the invariant subspace problem.

In Section~\ref{blk:section}, following Claude's finite-block construction \cite{Claude2026}
and the refinements of Badea \cite{Badea2026} and Nayak \cite{Nayak2026},
we construct a quasinilpotent contraction $C$ on $\ell^2$
as a norm limit of infinite amplifications of cyclic nilpotent matrices.
We obtain explicit lower bounds for polynomial separation on the finite blocks
and show that the separation persists in the limit.
In particular, for any nonzero vectors $\xi,\eta\in\ell^2$,
there exists a polynomial $q\in z^2\CCFHComplex[z]$ such that
\[
 \norm{q(C)}\le 2,\qquad
 \operatorname{Re}\langle q(C)\xi,\eta\rangle>0.
\]
Consequently, every nonzero vector is cyclic for $C$.

In Section~\ref{sec:application}, we take $T_*=C/16$
and use the functions constructed in Section~\ref{seed:section}
to obtain the invariant subspaces $N$ and $M$ in Theorem~\ref{intro:A}.
We show that $Q$ is similar to $T_*$, which completes the proof.
Propositions~\ref{app:concrete} and~\ref{app:separation}
give quantitative estimates for the similarity and polynomial separation, respectively.
Appendix~\ref{seed:appendix} gives finite kernel-sum approximations to the $f_j$ and rational approximations to the $h_j$, with explicit error bounds.

\subsection{Quotient realizations in a fixed upper subspace}
Fix a nonzero invariant subspace $M\subset A^2(\D)$ and write $W=M\ominus zM$.
With respect to the orthogonal decomposition
\[
  M=W\oplus zM,
\]
a subspace $N\subseteq M$ is called a \emph{graph over $zM$}
if there exists a bounded linear operator $\Gamma:zM\to W$ such that
\[
  N=\operatorname{graph}\Gamma
   :=\{u+\Gamma u:u\in zM\}.
\]

Using the coefficient estimates of Aleman, Richter, and Sundberg \cite{ARS},
we show that for every $S\in\BB(W)$ with $r(S)<1$, the invariant subspace
\[
  N_S=[\{zw-Sw:w\in W\}]
\]
is the graph of a bounded operator $\Gamma_S:zM\to W$.
Moreover, the quotient operator on $M/N_S$ is similar to $S$,
and the map $S\mapsto\Gamma_S$ is analytic (Theorem~\ref{ch:chart}).
The subspaces $N_S$ are precisely those $N\in\Lat(M_z|_M)$ for which $\gap(N,zM)<1$.
For $\norm{S_1},\norm{S_2}\le\rho<1$, Proposition~\ref{ch:bounds} gives
\[
 c_\rho\norm{S_1-S_2}\le\gap(N_{S_1},N_{S_2})
 \le K_\rho\norm{S_1-S_2},
\]
where $c_\rho,K_\rho>0$ depend only on $\rho$.

Combined with the finite-index theorem of Guo, He, and Hou \cite{GHH2010},
this realization shows that $M$ is the upper endpoint of an infinite-dimensional gap
if and only if $\ind M=\infty$ (Theorem~\ref{idx:criterion}).
In this case, for any $\lambda\in\D$,
the lower endpoint can be chosen arbitrarily close to $(z-\lambda)M$ in the gap metric,
with quotient spectrum $\{\lambda\}$ (Corollary~\ref{idx:localization}).
At finite index, quotients with spectral radius less than one are necessarily finite-dimensional,
and Proposition~\ref{idx:quotient-realization} characterizes the corresponding operators up to similarity.

For an invariant pair $N\subsetneq M$ and $\lambda\in\D$, put
\[
 W_L(\lambda)=L\ominus(z-\lambda)L\quad(L=N,M),
 \qquad
 \mathcal I_\lambda=P_{W_M(\lambda)}|_{W_N(\lambda)}.
\]
For $N=N_S$, bounded changes of coordinates identify the relative-fiber map $\mathcal I_\lambda$
with $\lambda I-S$ (Theorem~\ref{fib:pencil}).
For any infinite-dimensional gap with quotient operator $Q$,
$\mathcal I_\lambda$ is injective with dense range
and is invertible precisely when $\lambda\notin\sigma(Q)$ (Corollary~\ref{fib:maximal}).

\subsection{Deformation and degeneration of invariant intervals}

For any invariant pair $N\subsetneq M$ in $A^2(\D)$ whose quotient operator $Q$ satisfies $r(Q)<1$,
every sufficiently small operator-norm perturbation of $Q$
is similar to the quotient operator on $M/N'$
for some invariant subspace $N'$ close to $N$ in the gap metric (Theorem~\ref{ch:local-deformation}).
If the pair is an infinite-dimensional gap,
there exist nonmaximal invariant subspaces $N'_j\subsetneq M$ with $\gap(N'_j,N)\to0$
such that, for all sufficiently large $j$,
\[
 N'_j\subsetneq L\subsetneq M
 \quad\Longrightarrow\quad
 \gap(L,N)=\gap(L,M)=1
\]
for every invariant subspace $L$.
In particular, maximality is not open in the gap topology (Theorem~\ref{deg:general-instability}).

Every invariant subspace $M$ of infinite index admits a more structured degeneration.
There exist an infinite-dimensional gap $N\subsetneq M$ with quasinilpotent quotient operator
and invariant subspaces $N_n$ with $\gap(N_n,N)\to0$
such that the quotient operators on $M/N_n$ are nilpotent of exact orders $d_n\to\infty$.
Each interval contains a strict chain
\[
 N_n=L_{n,0}\subsetneq\cdots\subsetneq L_{n,d_n}=M,
\]
with every successive quotient infinite-dimensional (Theorem~\ref{deg:flags}).
For all sufficiently large $n$, every strictly intermediate member has unit gap distance from both $N$ and $M$.
Nevertheless, for every fixed $k\ge1$,
\[
 P_{L_{n,k}}\sot P_N,\qquad
 P_{L_{n,d_n-k}}\sot P_M
 \quad\text{as }n\to\infty.
\]
Here $\sot$ denotes convergence in the strong operator topology.
Propositions~\ref{deg:gap} and~\ref{deg:strong} give these conclusions for the canonical realization.
For the explicit pair in Theorem~\ref{intro:A},
see \eqref{deg:explicit-models} and the argument that follows it.

\newpage
\section{Intertwining maps and quotient realizations}\label{sec:transfer}

In Proposition~\ref{tr:main}, we show how to realize a prescribed bounded operator $T$ on a Hilbert space $\EE$
as a quotient operator up to similarity.
Let $A$ be a bounded operator on a Hilbert space $\HH$ with a bounded left inverse $B$,
and let $F\EE$ be a closed complement of $A\HH$.
Under the assumptions in \eqref{tr:identities} and the summability condition \eqref{tr:summability},
we construct a bounded surjection $R_T:\HH\to\EE$ satisfying
\[
 R_TF=I,\qquad R_TA=TR_T.
\]
In Proposition~\ref{tr:division},
we show that $D_T=A-FTR_T$ is a bounded isomorphism from $\HH$ onto $N_T$ with inverse $B|_{N_T}$.
Proposition~\ref{tr:shifted} extends this result to $A-\lambda I$ whenever $I-\lambda B$ is invertible.

Finally, in Proposition~\ref{tr:finite-division}, we identify $\HH/A^d\HH$ with $\EE^d$ for each integer $d\ge1$.
Under this identification, the operator induced by $A$ is the truncated shift on $\EE^d$.
If $T^d=0$, we also identify $N_T/A^d\HH$ with the kernel of the row operator $[I,T,\ldots,T^{d-1}]$.

The complement $F\EE$ is not required to be orthogonal to $A\HH$.
This generality is needed for the explicit Bergman construction in Section~\ref{seed:section}.
For an arbitrary fixed Bergman invariant subspace,
we later use the orthogonal wandering-space complement in Section~\ref{ch:section}.

\subsection{Normalized quotients and invariant subspaces}

Let $\HH$ and $\EE$ be nonzero complex Hilbert spaces.
Suppose that $A,B\in\BB(\HH)$, $F\in\BB(\EE,\HH)$ and $L\in\BB(\HH,\EE)$ satisfy
\begin{equation}\label{tr:identities}
BA=I,\qquad AB+FL=I,\qquad BF=0,\qquad LA=0,\qquad LF=I.
\end{equation}
These identities give the direct sum decomposition
\[
\HH=A\HH\dotplus F\EE,
\qquad f=A(Bf)+F(Lf),\quad f\in\HH.
\]
Here $\dotplus$ denotes a direct sum whose summands need not be orthogonal.
We reserve $\oplus$ for orthogonal direct sums.
Since $BA=I$, $A$ is bounded below and $A\HH$ is closed.
The complementary projections are $AB$ and $FL$.
For $X\subseteq\HH$, let $[X]_A$ denote the smallest closed $A$-invariant subspace containing $X$.
In particular, the notation $[\mathcal F]$ in the introduction stands for $[\mathcal F]_{M_z}$.

\begin{proposition}\label{tr:main}
Assume \eqref{tr:identities}, and let $T\in\BB(\EE)$ satisfy
\begin{equation}\label{tr:summability}
\sum_{k=0}^{\infty}\norm{T^k}\norm{B^k}<\infty.
\end{equation}
Define
\begin{equation}\label{tr:series}
R_T=\sum_{k=0}^{\infty}T^kLB^k,\qquad N_T=\ker R_T,
\qquad H_T=AF-FT.
\end{equation}
Then the following hold.
\begin{itemize}
\item[(i)] \emph{Intertwining map.}
The series defining $R_T$ converges in operator norm.
The operator $R_T$ is a bounded surjection and satisfies
\begin{equation}\label{tr:normalization}
R_TF=I,\qquad R_TA=TR_T,\qquad R_T=L+TR_TB.
\end{equation}
Consequently, $N_T$ is closed and $A$-invariant.

\item [(ii)] \emph{Quotient realization.}
The induced map $\HH/N_T\to\EE$, $f+N_T\mapsto R_Tf$, is a bounded isomorphism with inverse $u\mapsto Fu+N_T$. If
\[
 \mathcal Q_T=\HH\ominus N_T,\qquad
 Q_T=P_{\mathcal Q_T}A|_{\mathcal Q_T},
\]
then $U_T=R_T|_{\mathcal Q_T}$ satisfies
\begin{equation}\label{tr:similarity}
U_T^{-1}=P_{\mathcal Q_T}F,
\qquad U_TQ_T=TU_T,
\qquad \norm{U_T}\norm{U_T^{-1}}\le\norm{R_T}\norm F.
\end{equation}

\item [(iii)]\emph{Generating relations.}
For $G=[F\EE]_A$, one has
\begin{equation}\label{tr:relations}
[H_T\EE]_A=N_T\cap G.
\end{equation}
In particular, the relations generate $N_T$ whenever $G=\HH$.
\end{itemize}
\end{proposition}

\begin{proof}
The series defining $R_T$ converges absolutely in operator norm by \eqref{tr:summability}.
Since $BF=0$ and $LF=I$, we have $R_TF=I$, so $R_T$ is surjective.
Moreover, $LA=0$ and $B^kA=B^{k-1}$ for $k\ge1$ give $R_TA=TR_T$.
Separating the zeroth term of the series yields $R_T=L+TR_TB$.
Consequently, $N_T$ is closed and $A$-invariant.

Since $R_TF=I$, the operator $FR_T$ is a bounded projection onto $F\EE$ with kernel $N_T$. Hence
\begin{equation}\label{tr:complement}
\HH=N_T\dotplus F\EE.
\end{equation}
It follows that the induced map from $\HH/N_T$ onto $\EE$ is a bounded isomorphism with inverse $u\mapsto Fu+N_T$.
Identifying $\HH/N_T$ with $\mathcal Q_T=\HH\ominus N_T$, we obtain
\[
U_T^{-1}=P_{\mathcal Q_T}F.
\]
Since $N_T$ is $A$-invariant, the identity $R_TA=TR_T$ gives $U_TQ_T=TU_T$.
Finally, $\norm{U_T}\le\norm{R_T}$ and $\norm{U_T^{-1}}\le\norm F$,
proving the norm estimate in \eqref{tr:similarity}.

Set $G=[F\EE]_A$ and $G'=[H_T\EE]_A$.
Since $R_TH_T=0$, we have $G'\subseteq N_T\cap G$.
For every $k\ge1$, the telescoping identity
\begin{equation}\label{tr:telescoping}
A^kF-FT^k
=\sum_{j=0}^{k-1}A^{k-1-j}H_TT^j
\end{equation}
and the relations in \eqref{tr:normalization} give, for each $u\in\EE$,
\[
 (I-FR_T)A^kFu=A^kFu-FT^ku
 =\sum_{j=0}^{k-1}A^{k-1-j}H_TT^ju\in G'.
\]
Indeed, $H_TT^ju\in H_T\EE$ and $G'$ is $A$-invariant.
For $k=0$, the left-hand side vanishes since $R_TF=I_{\EE}$.

Now $I-FR_T$ is a bounded projection onto $N_T$.
Since $F\EE\subseteq G$, it leaves $G$ invariant, and therefore
\[
(I-FR_T)G=N_T\cap G.
\]
As $G$ is the closed linear span of the ranges of $A^kF$,
the preceding inclusions imply $(I-FR_T)G\subseteq G'$.
Thus $N_T\cap G=G'$, proving \eqref{tr:relations}.
\end{proof}

\begin{remark}
The condition $G=\HH$ in the final assertion of Proposition~\ref{tr:main} is not automatic.
Let $S$ be the unilateral shift on $\ell^2$.
In this example we index the standard basis $(e_n)_{n\ge0}$ starting at zero.
Take $\HH=\ell^2\oplus\mathbb C$, $\EE=\mathbb C$, and define
\[
A=S\oplus I,\qquad B=S^*\oplus I,\qquad
Fu=(ue_0,0),\qquad L(x,c)=x_0, \quad x=(x_n)_{n\ge0}\in\ell^2,
\ c\in\mathbb C.
\]
Then \eqref{tr:identities} holds.
For $T=0$, however, $R_0=L$ and
\[
N_0=S\ell^2\oplus\mathbb C,
\qquad
[H_0\EE]_A=S\ell^2\oplus\{0\}.
\]

\end{remark}

The factorization $R_T=U_TP_{\mathcal Q_T}$ gives the commutative diagram
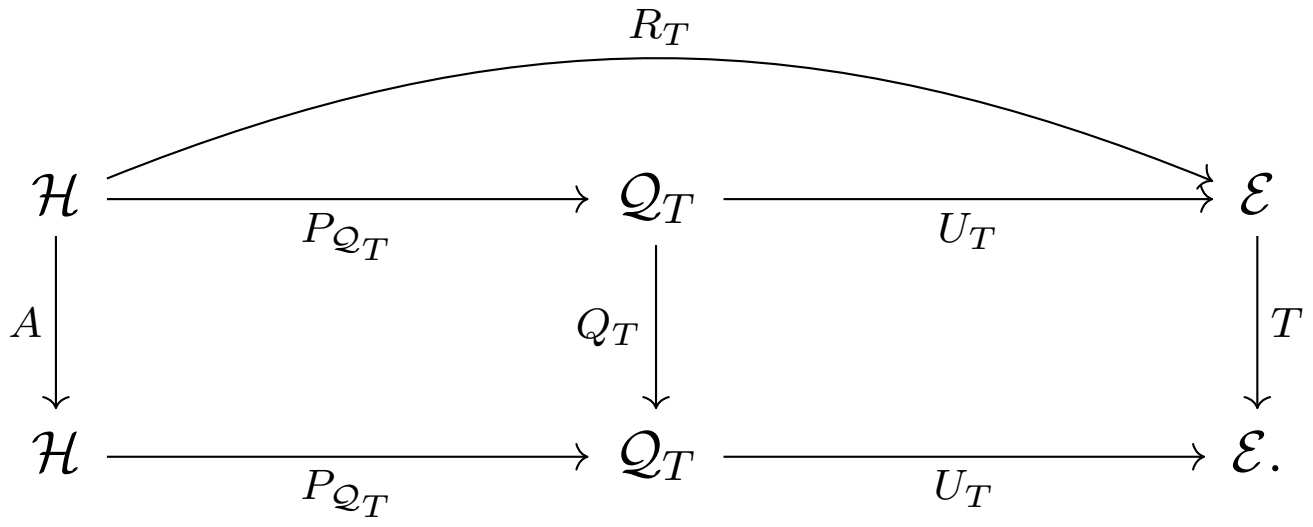
\[
\begin{tikzcd}[column sep=32mm,row sep=11mm]
 \HH \arrow[r,"P_{\mathcal Q_T}"'] \arrow[d,"A"']
     \arrow[rr,bend left=22,"R_T"]
 & \mathcal Q_T \arrow[r,"U_T"'] \arrow[d,"Q_T"']
 & \EE \arrow[d,"T"] \\
 \HH \arrow[r,"P_{\mathcal Q_T}"']
 & \mathcal Q_T \arrow[r,"U_T"']
 & \EE .
\end{tikzcd}
\]
The similarity in \eqref{tr:similarity} also identifies the invariant subspaces of the quotient.
The next corollary records this correspondence and its behavior in the gap metric.

\begin{corollary}\label{tr:lattice}
Under the hypotheses of Proposition~\ref{tr:main},
the correspondence $K\mapsto R_T^{-1}(K)$ is an order isomorphism from $\Lat(T)$ onto
\[
\{Y\in\Lat(A):N_T\subseteq Y\subseteq\HH\}.
\]
Moreover, if $\kappa_T=\norm{U_T}\norm{U_T^{-1}}$, then for any closed subspaces $K_1,K_2\subseteq\EE$,
\begin{equation}\label{tr:lattice-gap}
\kappa_T^{-1}\gap(K_1,K_2)
\le\gap(R_T^{-1}(K_1),R_T^{-1}(K_2))
\le\kappa_T\gap(K_1,K_2).
\end{equation}
\end{corollary}

\begin{proof}
For every closed subspace $K\subseteq\EE$,
\[
R_T^{-1}(K)=N_T\oplus U_T^{-1}(K).
\]
Every closed subspace containing $N_T$ has such a decomposition.
Together with $U_TQ_T=TU_T$, this gives the asserted order isomorphism.

Since the sum is orthogonal,
\[
\gap(R_T^{-1}(K_1),R_T^{-1}(K_2))
=\gap(U_T^{-1}(K_1),U_T^{-1}(K_2)).
\]
For any bounded isomorphism $V$ and closed subspaces $X,Y$ of its domain,
\[
\gap(VX,VY)
\le\norm V\norm{V^{-1}}\gap(X,Y).
\]
Applying this estimate to $U_T^{-1}$ and $U_T$ proves \eqref{tr:lattice-gap}.
\end{proof}

\subsection{Division operators and the lower invariant subspace}

We next describe the lower space $N_T$ itself.
The following proposition gives an isomorphism from $\HH$ onto $N_T$ that sends $Fu$ to $AFu-FTu$.
Its inverse is the division operator on $N_T$.

\begin{proposition}\label{tr:division}
Under the hypotheses of Proposition~\ref{tr:main}, set
\[
D_T=A-FTR_T.
\]
Then $D_T:\HH\to N_T$ is a bounded isomorphism, with
\begin{equation}\label{tr:D-identities}
D_T^{-1}=B|_{N_T},\qquad D_TN_T=AN_T,
\qquad D_TF=H_T.
\end{equation}
Moreover,
\[
\frac{\norm f}{\norm B}\le\norm{D_Tf}
\le(\norm A+\norm F\norm T\norm{R_T})\norm f,\quad f\in\HH.
\]
\end{proposition}

\begin{proof}
The identities already proved give
\[
R_TD_T=0,\qquad BD_T=I,\qquad
D_TB=I-FL-FTR_TB=I-FR_T.
\]
Thus $D_T$ maps into $N_T$, is injective, and has the displayed inverse on $N_T$.
Its restriction to $N_T$ equals $A$, and $R_TF=I$ gives $D_TF=H_T$. 
The lower bound follows from $BD_T=I$, while the upper bound follows from $D_T=A-FTR_T$.

\end{proof}

\begin{proposition}\label{tr:shifted}
Under the hypotheses of Proposition~\ref{tr:main},
let $\lambda\in\mathbb C$ be such that $I-\lambda B$ is invertible.
Set
\[
A_\lambda=A-\lambda I,\quad
B_\lambda=B(I-\lambda B)^{-1},\quad
L_\lambda=L(I-\lambda B)^{-1}.
\]
Then the identities \eqref{tr:identities} hold for $(A_\lambda,B_\lambda,F,L_\lambda)$.
Moreover, $R_T$ satisfies
\begin{equation}\label{tr:shifted-recurrence}
R_T=L_\lambda+(T-\lambda I)R_TB_\lambda.
\end{equation}
Consequently,
\[
D_\lambda=A_\lambda-F(T-\lambda I)R_T:\HH\to N_T
\]
is a bounded isomorphism with inverse $B_\lambda|_{N_T}$, and
\begin{equation}\label{tr:shifted-decompositions}
\HH=F\EE\dotplus A_\lambda\HH,
\qquad N_T=H_T\EE\dotplus A_\lambda N_T.
\end{equation}
\end{proposition}

\begin{proof}
Since $BA=I$ and $BF=0$, we have
\[
(I-\lambda B)A=A_\lambda,
\qquad (I-\lambda B)^{-1}F=F.
\]
Consequently,
\[
B_\lambda A_\lambda=I,\quad
L_\lambda A_\lambda=0,\quad
B_\lambda F=0,\quad L_\lambda F=I.
\]
Moreover,
\[
(A_\lambda B_\lambda+FL_\lambda)(I-\lambda B)
=(A-\lambda I)B+FL=I-\lambda B,
\]
so $A_\lambda B_\lambda+FL_\lambda=I$.
In particular,
\[
\HH=F\EE\dotplus A_\lambda\HH.
\]

The identity $R_T=L+TR_TB$ yields
\[
R_T(I-\lambda B)=L+(T-\lambda I)R_TB,
\]
which proves \eqref{tr:shifted-recurrence}.
Since $R_TA_\lambda=(T-\lambda I)R_T$ and $R_TF=I$, we obtain
\[
R_TD_\lambda=0,\qquad
B_\lambda D_\lambda=I,\qquad
D_\lambda B_\lambda=I-FR_T.
\]
Thus $D_\lambda$ is a bounded isomorphism from $\HH$ onto $N_T$, with inverse $B_\lambda|_{N_T}$.

Finally, $D_\lambda|_{N_T}=A_\lambda|_{N_T}$ and $D_\lambda F=AF-FT=H_T$.
Applying $D_\lambda$ to the decomposition \eqref{tr:complement} gives
\[
N_T=H_T\EE\dotplus A_\lambda N_T,
\]
as required.
\end{proof}

\subsection{Coordinates for finite-step quotients}

We next describe $\HH/A^d\HH$ using finitely many division coefficients.
When $T^d=0$, these coordinates also give a finite-sum formula for $R_T$.

\begin{proposition}\label{tr:finite-division}
Assume \eqref{tr:identities}, and let $d\ge1$ be an integer.
\begin{enumerate}
\item[(i)] The subspace $A^d\HH$ is closed, and
\[
\mathcal J_d:\HH/A^d\HH\longrightarrow\EE^d,\qquad
\mathcal J_d(f+A^d\HH)=(LB^kf)_{k=0}^{d-1}
\quad(f\in\HH)
\]
is a bounded isomorphism with inverse
\[
\mathcal J_d^{-1}((u_k)_{k=0}^{d-1})
=\sum_{k=0}^{d-1}A^kFu_k+A^d\HH
\quad(u_k\in\EE).
\]

\item[(ii)] Define $\Sigma_d\in\BB(\EE^d)$ by
\[
(\Sigma_du)_0=0,\qquad
(\Sigma_du)_k=u_{k-1}\quad(1\le k<d),
\qquad u=(u_k)_{k=0}^{d-1}\in\EE^d.
\]
Then
\[
\mathcal J_d(Af+A^d\HH)
=\Sigma_d\mathcal J_d(f+A^d\HH)
\quad(f\in\HH).
\]

\item[(iii)] Suppose $T\in\BB(\EE)$ satisfies $T^d=0$.
Then $A^d\HH\subseteq N_T$.
The row operator
\[
[I,T,\ldots,T^{d-1}]:\EE^d\longrightarrow\EE,\qquad
(u_k)_{k=0}^{d-1}\longmapsto\sum_{k=0}^{d-1}T^ku_k
\quad(u_k\in\EE)
\]
satisfies
\begin{equation}\label{tr:finite-row}
\mathcal J_d(N_T/A^d\HH)
=\ker[I,T,\ldots,T^{d-1}].
\end{equation}
Moreover,
\[
[I,T,\ldots,T^{d-1}]\Sigma_d
=T[I,T,\ldots,T^{d-1}].
\]
\end{enumerate}
\end{proposition}

\begin{proof}
Since $B^dA^d=I$, the range $A^d\HH$ is closed.
The identities \eqref{tr:identities} give
\[
I-A^dB^d=\sum_{k=0}^{d-1}A^kFLB^k,
\]
and, for $0\le j,k<d$,
\[
LB^jA^kF=\delta_{jk}I,\qquad LB^jA^d=0.
\]
These identities show that the maps in (i) are well defined and inverse to one another; both are bounded.
The relations $LA=0$ and $LB^jA=LB^{j-1}$ for $1\le j<d$ give (ii).

If $T^d=0$, then
\[
R_Tf=\sum_{k=0}^{d-1}T^kLB^kf
=[I,T,\ldots,T^{d-1}]\mathcal J_d(f+A^d\HH)
\quad(f\in\HH).
\]
Hence $A^d\HH\subseteq N_T$ and \eqref{tr:finite-row} holds.
Finally, for $u=(u_k)_{k=0}^{d-1}\in\EE^d$,
\[
[I,T,\ldots,T^{d-1}]\Sigma_du
=\sum_{k=0}^{d-2}T^{k+1}u_k
=T\sum_{k=0}^{d-1}T^ku_k,
\]
where the last equality uses $T^d=0$.
\end{proof}

Suppose that $T^d=0$.
Write $W_T=[I,T,\ldots,T^{d-1}]$
and let $\widetilde A_d$ and $\widetilde R_T$ denote the maps induced by $A$ and $R_T$ on $\HH/A^d\HH$, respectively.
Then the following diagram commutes.
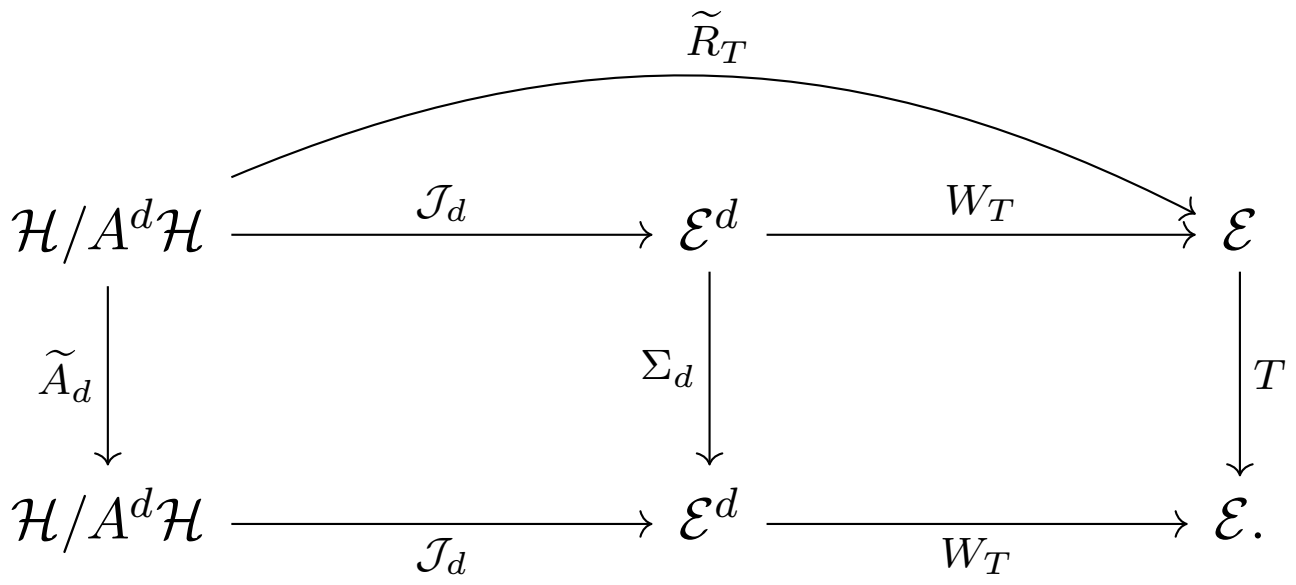
\[
\begin{tikzcd}[column sep=28mm,row sep=12mm]
 \HH/A^d\HH
 \arrow[r,"\mathcal J_d"]
 \arrow[d,"\widetilde A_d"']
 \arrow[rr,bend left=25,"\widetilde R_T"]
 &
 \EE^d
 \arrow[r,"W_T"]
 \arrow[d,"\Sigma_d"']
 &
 \EE
 \arrow[d,"T"]
 \\
 \HH/A^d\HH
 \arrow[r,"\mathcal J_d"']
 &
 \EE^d
 \arrow[r,"W_T"']
 &
 \EE .
\end{tikzcd}
\]

\newpage
\section{An invariant subspace with bounded division}\label{seed:section}

We now construct a closed invariant subspace $M_0\subsetneq A^2(\D)$
and bounded operators $F:\ell^2\to M_0$, $L:M_0\to\ell^2$, and $B_F\in\BB(M_0)$
satisfying \eqref{tr:identities} with $A=M_z|_{M_0}$.
We also obtain explicit norm bounds.
The construction is based on functions $f_j\in A^2(\D)$ and bounded linear functionals $\ell_i$ satisfying
\begin{equation}\label{seed:moments}
\ell_i(pf_j)=\delta_{ij}p(0),
\qquad p\in\CCFHComplex[z],
\end{equation}
where $\CCFHComplex[z]$ denotes the ring of polynomials in $z$ with complex coefficients.

The construction uses the higher-index methods of Hedenmalm \cite{Hedenmalm1993},
the interpolation and quotient-evaluation methods of Hedenmalm, Richter, and Seip \cite{HRS1996},
and the summable representations of evaluation of Brown, Shields, and Zeller \cite{BSZ1960},
as applied to Bergman invariant subspaces in \cite[Proposition~7.3]{ARS2002}.

\subsection{Interpolation on sparse rings}

Define
\begin{equation}\label{seed:rings}
 \delta_1=2^{-8},\qquad
 \delta_m=2^{-4m}\delta_{m-1}^{3}\quad(m\ge2),\qquad
 r_m=1-\delta_m,\qquad n_m=(16\delta_m)^{-1}.
\end{equation}
Then $n_m\in\mathbb N$.
Set
\[
 \Lambda_m=\{r_me^{2\pi i k/n_m}:0\le k<n_m\},\qquad
 \Lambda=\bigcup_{m\ge1}\Lambda_m.
\]
For $a\in\D$, let
\[
 k_a(z)=\frac{1-|a|^2}{(1-\overline a z)^2},\qquad
 \langle f,k_a\rangle=(1-|a|^2)f(a),\qquad \norm{k_a}=1.
\]
For general Bergman interpolation, see \cite{Seip1993,SeipRegular1993}.
Here we use a direct Gram-matrix estimate for the sequence $\Lambda$. 

\begin{lemma}\label{seed:gram}
For finitely supported $c=(c_a)_{a\in\Lambda}\in\ell^2(\Lambda)$, define
\[
 \mathsf Kc=\sum_{a\in\Lambda}c_ak_a.
\]
Then $\mathsf K$ extends to a bounded operator $\mathsf K:\ell^2(\Lambda)\to A^2(\D)$,
and $G=\mathsf K^*\mathsf K$ satisfies
\begin{equation}\label{seed:gram-bound}
 \norm{G-I}<\frac1{16}.
\end{equation}
The normalized evaluation operator
\[
 \mathsf E:A^2(\D)\longrightarrow\ell^2(\Lambda),\qquad
 \mathsf Ef=\bigl((1-|a|^2)f(a)\bigr)_{a\in\Lambda}
\]
is bounded and onto.
For $\mathsf V=\mathsf K G^{-1}$, one has
\begin{equation}\label{seed:EV}
 \mathsf E\mathsf V=I,\qquad
 \norm{\mathsf E}\le\sqrt{\frac98},\qquad
 \norm{\mathsf V}\le\sqrt{\frac87}.
\end{equation}
\end{lemma}

\begin{proof}
For $n\ge1$, set $\Lambda_{\le n}=\bigcup_{i=1}^{n}\Lambda_i$.
Let $G^{(n)}$ be the Gram matrix of the normalized kernels $(k_a)_{a\in\Lambda_{\le n}}$.
Its entries are
\[
 g_{ab}=\langle k_b,k_a\rangle
 =\frac{(1-|a|^2)(1-|b|^2)}{(1-\overline b a)^2}.
\]
Grouping the rows and columns by rings, we obtain
\[
 G^{(n)}=(G_{im})_{1\le i,m\le n},\qquad
 G_{im}=(g_{ab})_{a\in\Lambda_i,\,b\in\Lambda_m}
 :\ell^2(\Lambda_m)\longrightarrow\ell^2(\Lambda_i).
\]

\smallskip
Step 1.
For $a\in\Lambda_m$ and $b=ae^{2\pi i j/n_m}$ with $1\le j<n_m$,
\[
 |g_{ab}|\le\frac{\delta_m^2}{r_m^2\sin^2(\pi j/n_m)}.
\]
Since $\sin(\pi j/n_m)\ge 2\min(j,n_m-j)/n_m$, each row satisfies
\[
 \sum_{\substack{b\in\Lambda_m\\ b\ne a}}|g_{ab}|
 \le\frac{\delta_m^2n_m^2}{2r_m^2}
      \sum_{j=1}^\infty j^{-2}
 \le\frac1{256},
\]
where we used $\delta_m n_m=1/16$, $r_m^2>7/8$ and $\sum_{j\ge1}j^{-2}\le7/4$.
Since $g_{aa}=1$ and $g_{ab}=\overline{g_{ba}}$,
this bound applies to both the absolute row sums and the absolute column sums of $G_{mm}-I$.
The Schur test gives $\norm{G_{mm}-I}\le1/256$.

\smallskip
Step 2.
For $i<m$, $a\in\Lambda_i$ and $b\in\Lambda_m$,
we have $|1-\overline b a|\ge1-r_ir_m\ge\delta_i$,
so $|g_{ab}|\le4\delta_m/\delta_i$.
The Hilbert--Schmidt norm gives
\[
 \norm{G_{im}}\le\norm{G_{im}}_{\mathrm{HS}}
 =\biggl(\sum_{a\in\Lambda_i}\sum_{b\in\Lambda_m}|g_{ab}|^2\biggr)^{1/2}
 \le4\frac{\delta_m}{\delta_i}\sqrt{n_in_m}.
\]
Using $n_k=(16\delta_k)^{-1}$ and $\delta_m=2^{-4m}\delta_{m-1}^3\le2^{-4m}\delta_i^3$, we obtain
\begin{equation}\label{seed:cross-block}
 \norm{G_{im}}
 \le\frac14\sqrt{\frac{\delta_m}{\delta_i^3}}
 \le\frac14\,4^{-m}.
\end{equation}

\smallskip
Step 3.
The norm of the block diagonal part of $G^{(n)}-I$ is at most $1/256$.
Since $G_{mi}=G_{im}^*$, the triangle inequality gives
\[
 \norm{G^{(n)}-I}
 \le\frac1{256}+2\sum_{m=2}^n\sum_{i=1}^{m-1}\norm{G_{im}}
 \le\frac1{256}+\frac12\sum_{m=2}^\infty(m-1)4^{-m}
 =\frac1{256}+\frac1{18}<\frac1{16}.
\]
For any finitely supported $c$, choose $n$ with $\operatorname{supp}c\subseteq\Lambda_{\le n}$.
The uniform bound above gives
\[
 \bigl|\norm{\mathsf Kc}_{A^2(\D)}^2-\norm{c}_{\ell^2(\Lambda)}^2\bigr|
 \le\left(\frac1{256}+\frac1{18}\right)\norm{c}_{\ell^2(\Lambda)}^2.
\]
Hence $\mathsf K$ extends boundedly and $\norm{G-I}\le1/256+1/18$, proving \eqref{seed:gram-bound}.

The reproducing identity gives $\mathsf E=\mathsf K^*$ and $\mathsf E\mathsf K=G$.
Since $\frac78I\le G\le\frac98I$, $G$ is invertible,
and $\mathsf V=\mathsf K G^{-1}$ satisfies $\mathsf E\mathsf V=I$ and $\mathsf V^*\mathsf V=G^{-1}$.
The bounds in \eqref{seed:EV} follow from
\[
 \norm{\mathsf E}^2=\norm G\le\frac98,
 \qquad \norm{\mathsf V}^2=\norm{G^{-1}}\le\frac87.\qedhere
\]
\end{proof}

\subsection{Signed Poisson representations}

To construct the functionals in \eqref{seed:moments},
we need summable representations of evaluation at zero on disjoint parts of the interpolation sequence.

For $j\ge1$, set
\[
 I_j=\{2^{j-1}(2k-1):k\ge1\},\qquad
 \Lambda^{(j)}=\bigcup_{m\in I_j}\Lambda_m.
\]
The sets $\Lambda^{(j)}$ are disjoint.
For each $\zeta\in\partial\D$ and each $m\ge1$, choose $a_m\in\Lambda_m$
so that the angular distance between $a_m/|a_m|$ and $\zeta$ is minimal. Then
\begin{equation}\label{seed:approach}
 |\zeta-a_m|\le\delta_m+\frac\pi{n_m}
 =(1+16\pi)(1-|a_m|).
\end{equation}
Since each $I_j$ is unbounded, $\Lambda^{(j)}$ approaches every boundary point nontangentially.
The proof uses the dominating-sequence idea of \cite{BSZ1960}; see also \cite[Proposition~7.3]{ARS2002}.

\begin{lemma}\label{seed:weights}
For each $j\ge1$, there exist finitely supported vectors $w_j^{(k)}=(w_{j,a}^{(k)})_{a\in\Lambda^{(j)}}$
with rational entries, $k\ge0$, such that
\[
w_j:=\sum_{k=0}^{\infty}w_j^{(k)}
\quad\text{converges in }\ell^1(\Lambda^{(j)}),
\]
and
\begin{equation}\label{seed:weight-identities}
\norm{w_j}_1\le3,\qquad
\sum_{a\in\Lambda^{(j)}}w_{j,a}p(a)=p(0)
\quad(p\in\CCFHComplex[z]).
\end{equation}
Moreover, for $k,s\ge0$,
\begin{equation}\label{seed:weight-stages}
\norm{w_j^{(k)}}_1<\frac{3}{2^{k+1}},\qquad
\norm{w_j-\sum_{k=0}^{s}w_j^{(k)}}_1
\le \frac{3}{2^{s+1}}.
\end{equation}
\end{lemma}

\begin{proof}
Fix $j$ and let $dm$ denote normalized arc length on $\partial\D$.
We work over the real scalars in the density argument.
Put
\[
 P_a(\zeta)=\frac{1-|a|^2}{|\zeta-a|^2},\qquad
 \mathcal P_jw=\sum_{a\in\Lambda^{(j)}}w_aP_a.
\]
Since $\int_{\partial\D}P_a\,dm=1$, the operator
\[
 \mathcal P_j:\ell^1(\Lambda^{(j)})
 \longrightarrow L^1(\partial\D,dm)
\]
is contractive.
For real $g\in L^\infty(\partial\D,dm)$,
\[
 (\mathcal P_j^*g)_a
 =\int_{\partial\D}g(\zeta)P_a(\zeta)\,dm(\zeta).
\]
By Fatou's theorem \cite[Chapter I, Section 2, Theorem 2.1]{GarnettMarshall2005} and \eqref{seed:approach},
\[
 \norm{\mathcal P_j^*g}_{\ell^\infty}
 =\norm{g}_{L^\infty}.
\]
For every $t>0$ and every real $g\in L^\infty(\partial\D,dm)$, we therefore have
\[
 \sup_{\norm{w}_{\ell^1}\le t}\int_{\partial\D}g\,\mathcal P_jw\,dm
=\sup_{\norm{h}_{L^1(dm)}\le t}\int_{\partial\D}gh\,dm.
\]
The Hahn--Banach separation theorem now gives
\[
 \overline{\mathcal P_j(\{w:\norm{w}_{\ell^1}\le t\})}^{\,L^1(dm)}
 =\{h\in L^1(\partial\D,dm):\norm{h}_{L^1(dm)}\le t\}.
\]

Starting with $\rho_{j,0}\equiv1$,
choose finitely supported rational-valued vectors $w_j^{(k)}$ inductively so that
\[
 \rho_{j,k+1}=\rho_{j,k}-\mathcal P_jw_j^{(k)},\qquad
 \norm{w_j^{(k)}}_1<\frac32\,2^{-k},\qquad
 \norm{\rho_{j,k+1}}_{L^1(dm)}<2^{-(k+1)}.
\]
The preceding density statement, followed by truncation and rational approximation,
permits this choice whenever $\norm{\rho_{j,k}}_{L^1(dm)}\le2^{-k}$.
Consequently, the series defining $w_j$ converges in $\ell^1$,
with $\norm{w_j}_1\le3$ and the tail estimate in \eqref{seed:weight-stages}.
Moreover,
\[
 (\mathcal P_jw_j)(\zeta)=1
 \quad\text{for }m\text{-a.e. }\zeta\in\partial\D,
\]
since $\rho_{j,k}\to0$ in $L^1(dm)$.
For $p\in\CCFHComplex[z]$,
absolute convergence and the Poisson formula applied to the real and imaginary parts of $p$ give
\[
 \sum_{a\in\Lambda^{(j)}}w_{j,a}p(a)
 =\int_{\partial\D}p(\zeta)\mathcal P_jw_j(\zeta)\,dm(\zeta)
 =p(0).\qedhere
\]
\end{proof}

\subsection{The invariant subspace and bounded division}

Combining the interpolation operator with these weights gives the required functions and bounded division map.

\begin{lemma}\label{seed:main}
Let $(e_j)_{j\ge1}$ be the standard orthonormal basis of $\ell^2$.
There exist functions $f_j\in A^2(\D)$ and bounded linear functionals $\ell_i$ on $A^2(\D)$
satisfying \eqref{seed:moments} for all $i,j\ge1$ such that the following hold.

\begin{itemize}

\item[(i)] \emph{Functions and functionals.}
The closed invariant subspace
\[
 M_0=[f_j:j\ge1]
\]
is nonzero and proper.
The formulas
\[
 Fe_j=f_j,\qquad
 Lf=(\ell_i(f))_{i\ge1},\quad f\in M_0,
\]
define bounded operators $F:\ell^2\to M_0$ and $L:M_0\to\ell^2$ satisfying
\begin{equation}\label{seed:FL-bounds}
 \norm F\le\sqrt{\frac{24}{7}},\qquad
 \norm L\le\sqrt{\frac{27}{8}}.
\end{equation}

\item[(ii)] \emph{Direct sum decomposition.}
Let $A_0=M_z|_{M_0}$.
Then
\begin{equation}\label{seed:splitting}
 LF=I,\qquad \ker L=A_0M_0=zM_0,\qquad
 M_0=F\ell^2\dotplus zM_0=\gen{F\ell^2}{A_0}.
\end{equation}
In particular,
\[
 \dim(M_0\ominus zM_0)=\infty.
\]

\item[(iii)] \emph{Division operator.}
The operator $B_F:M_0\to M_0$ defined by
\[
 B_Ff=\frac{f-FLf}{z},\qquad f\in M_0,
\]
is bounded and satisfies
\begin{equation}\label{seed:division-bound}
 \norm{B_F}\le\sqrt2\left(1+\frac9{\sqrt7}\right)<7.
\end{equation}
Moreover,
\begin{equation}\label{seed:division-identities}
 B_FA_0=I,\quad A_0B_F+FL=I,\quad
 B_FF=0,\quad LA_0=0,\quad LF=I.
\end{equation}

\end{itemize}
\end{lemma}

\begin{proof}
\noindent \textbf{(i)} For each $j\ge1$, define $a_j\in\ell^2(\Lambda)$ by
\[
 a_j(a)=
 \begin{cases}
 |w_{j,a}|^{1/2},&a\in\Lambda^{(j)},\\
 0,&a\notin\Lambda^{(j)}.
 \end{cases}
\]
By Lemma~\ref{seed:weights},
\[
 \norm{a_j}_2^2=\norm{w_j}_1\le3.
\]
Since the supports of the $a_j$ are pairwise disjoint,
the operator $\mathsf U:\ell^2\to\ell^2(\Lambda)$ defined by $\mathsf Ue_j=a_j$
satisfies $\norm{\mathsf U}\le\sqrt3$.
Set
\begin{equation}\label{seed:generators}
 F=\mathsf V\mathsf U,\qquad
 f_j=Fe_j=\sum_{a\in\Lambda}(G^{-1}a_j)_a k_a,
 \qquad M_0=\gen{F\ell^2}{M_z}.
\end{equation}
Since the finite linear combinations of the $e_j$ are dense in $\ell^2$, we have
\[
 M_0=[f_j:j\ge1].
\]
By Lemma~\ref{seed:gram},
\[
 \mathsf EF=\mathsf U,\qquad
 \norm F\le\norm{\mathsf V}\norm{\mathsf U}
 \le\sqrt{\frac{24}{7}}.
\]

For $w_{i,a}\ne0$, put $\sigma_{i,a}=w_{i,a}/|w_{i,a}|$ and define
\[
 \ell_i(f)=
 \sum_{\substack{a\in\Lambda^{(i)}\\w_{i,a}\ne0}}
 \sigma_{i,a}|w_{i,a}|^{1/2}(\mathsf Ef)_a,
 \qquad f\in A^2(\D).
\]
By the Cauchy--Schwarz inequality,
\[
 |\ell_i(f)|^2
 \le\norm{w_i}_1
 \sum_{a\in\Lambda^{(i)}}|(\mathsf Ef)_a|^2
 \le3\sum_{a\in\Lambda^{(i)}}|(\mathsf Ef)_a|^2.
\]
Since the sets $\Lambda^{(i)}$ are pairwise disjoint, Lemma~\ref{seed:gram} gives
\[
 \sum_{i\ge1}|\ell_i(f)|^2
 \le3\norm{\mathsf Ef}_{\ell^2(\Lambda)}^2
 \le\frac{27}{8}\norm{f}_{A^2(\D)}^2.
\]
Thus each $\ell_i$ is a bounded linear functional on $A^2(\D)$, and the operator
\[
 L:M_0\to\ell^2,\qquad
 Lf=(\ell_i(f))_{i\ge1},
\]
satisfies $\norm L\le\sqrt{27/8}$.
This proves \eqref{seed:FL-bounds}.

Since $\mathsf Ef_j=\mathsf Ue_j=a_j$, we have
\[
 (\mathsf E(pf_j))_a=p(a)a_j(a),
 \qquad p\in\CCFHComplex[z],\quad a\in\Lambda.
\]
Hence, by Lemma~\ref{seed:weights},
\[
 \ell_i(pf_j)
 =\delta_{ij}\sum_{a\in\Lambda^{(i)}}w_{i,a}p(a)
 =\delta_{ij}p(0).
\]
This proves \eqref{seed:moments}.
We shall verify in (ii) that $M_0$ is nonzero and proper.

\medskip
\noindent \textbf{(ii)} Taking $p=1$ in \eqref{seed:moments} gives
\[
 LFe_j=Lf_j=e_j,\qquad j\ge1.
\]
Thus $LF=I$.
Moreover,
\[
 \ell_i(zpf_j)=0,\qquad
 p\in\CCFHComplex[z],\quad i,j\ge1.
\]
Since finite polynomial combinations of the $f_j$ are dense in $M_0$, it follows that
\[
 zM_0\subseteq\ker L.
\]

Conversely, for $f=\sum_{j=1}^Jp_jf_j$, where $p_j\in\CCFHComplex[z]$, we have
\[
 Lf=\sum_{j=1}^Jp_j(0)e_j
\]
and therefore
\[
 f-FLf
 =\sum_{j=1}^J\bigl(p_j-p_j(0)\bigr)f_j
 \in zM_0.
\]
Since $zM_0$ is closed, density gives
\[
 (I-FL)M_0\subseteq zM_0.
\]
In particular, if $f\in\ker L$, then $f=(I-FL)f\in zM_0$. Hence
\[
 \ker L=zM_0=A_0M_0.
\]
Since $LF=I$, the operator $FL$ is a bounded projection onto $F\ell^2$ with kernel $zM_0$.
Consequently,
\[
 M_0=F\ell^2\dotplus zM_0.
\]
The identity $M_0=\gen{F\ell^2}{A_0}$ follows from \eqref{seed:generators}.
This proves \eqref{seed:splitting}.

Since $L$ is surjective and $\ker L=zM_0$, we have
\[
 M_0/zM_0\simeq\ell^2.
\]
Thus
\[
 \dim(M_0\ominus zM_0)=\infty.
\]
In particular, $M_0\ne\{0\}$.
Since $A^2(\D)/zA^2(\D)$ is one-dimensional, we also have $M_0\ne A^2(\D)$.

\medskip
\noindent \textbf{(iii)} By (ii), $f-FLf\in zM_0$ for every $f\in M_0$. Hence
\[
 B_Ff=\frac{f-FLf}{z}
\]
defines a linear operator on $M_0$.
Since
\[
 \norm{zg}\ge2^{-1/2}\norm g,
 \qquad g\in A^2(\D),
\]
it follows from \eqref{seed:FL-bounds} that
$$
 \norm{B_Ff}
 \le\sqrt2\norm{f-FLf}
 \le\sqrt2(1+\norm F\norm L)\norm f
 \le\sqrt2\left(1+\frac9{\sqrt7}\right)\norm f.
 $$
This proves \eqref{seed:division-bound}.

By definition,
\[
 A_0B_F=I-FL.
\]
Since $LA_0=0$ and $LF=I$, we obtain
\[
 B_FA_0f=\frac{zf-FL(zf)}{z}=f,
 \qquad f\in M_0,
\]
and
\[
 B_FFu=\frac{Fu-FLFu}{z}=0,
 \qquad u\in\ell^2.
\]
This proves \eqref{seed:division-identities}.
\end{proof}

The formula for $B_F$ follows the argument in \cite[proof of Lemma~2.2, p.~17]{HRS1996}.
With 
$$(\HH,\EE,A,B)=(M_0,\ell^2,A_0,B_F),$$
the identities in \eqref{seed:division-identities} are precisely those in \eqref{tr:identities}.
Moreover, if $T\in\BB(\ell^2)$ satisfies $\norm T\le1/7$,
then \eqref{seed:division-bound} gives $\norm T\norm{B_F}<1$,
so \eqref{tr:summability} holds.
Thus Proposition~\ref{tr:main} applies.

By Corollary~\ref{tr:lattice}, the closed invariant subspaces between $\ker R_T$ and $M_0$
correspond bijectively to the closed $T$-invariant subspaces of $\ell^2$.
To obtain the infinite-dimensional gap in Theorem~\ref{intro:A},
we therefore seek a quasinilpotent operator $T_*$ on $\ell^2$ such that
\[
 \norm{T_*}\le\frac1{16},
 \qquad
 \Lat(T_*)=\{\{0\},\ell^2\}.
\]
In Section~\ref{blk:section},
we construct a quasinilpotent contraction $C$ on $\ell^2$ with no nontrivial closed invariant subspaces.
In Section~\ref{sec:application}, we take $T_*=C/16$ and complete the proof of Theorem~\ref{intro:A}.

\newpage
\section{Finite blocks and polynomial separation}\label{blk:section}

In the infinite-dimensional quotient $M_0/N$ sought in Theorem~\ref{intro:A},
we want the polynomial multiples of every nonzero class to be dense.
In other words,
\[
 \inf_{p\in\CCFHComplex[z],\,h\in N}\norm{g-pf-h}_{A^2(\D)}=0
 \qquad (f\in M_0\setminus N,\ g\in M_0).
\]

Proposition~\ref{tr:main} allows us to choose $N$ by first prescribing
the quotient operator up to similarity.
Indeed, as shown at the end of Section~\ref{seed:section},
for any $T\in\BB(\ell^2)$ with $\norm T\le 1/16$,
we may take $N=\ker R_T$.
Under the isomorphism $M_0/N\to\ell^2$ given by $f+N\mapsto R_Tf$,
we have
\[
 pf+N\longmapsto p(T)R_Tf.
\]
Thus the density condition above is equivalent to every nonzero
vector in $\ell^2$ being cyclic for $T$.
Since $T$ must also be quasinilpotent, it suffices to construct
a quasinilpotent contraction $C$ on $\ell^2$ for which every
nonzero vector is cyclic.
Following Claude \cite[Sections~2--3]{Claude2026}
and the refinements of Badea \cite{Badea2026}
and Nayak \cite{Nayak2026},
we construct $C$ as the norm limit of infinite amplifications
$\widehat C_n$ of finite-dimensional cyclic nilpotent contractions $C_n$.

Since the separating polynomials may vary with $n$,
we first estimate their coefficients to control the effect
of subsequent perturbations and preserve polynomial separation
in the limit.
\subsection{Cyclic blocks and polynomial coefficients}
\label{blk:block-preliminaries}

Let $K$ be a complex Hilbert space of dimension $d\ge1$,
and let $T\in\BB(K)$ be a nilpotent contraction with a unit cyclic vector $e$.
We call $(K,T)$ a \emph{block}.
Then $T^d=0$, and 
$$
e,Te,\ldots,T^{d-1}e
$$ 
form a basis of $K$.
We fix $e$ for each block and suppress it in the notation.

Let
\[
 (z^d)=\{z^dq(z):q\in\CCFHComplex[z]\}
\]
be the ideal generated by $z^d$.
Expanding $p(T)e$ in the above basis shows that $p(T)e=0$ if and only if $p\in(z^d)$.
Consequently, the map
\[
 \CCFHComplex[z]/(z^d)\longrightarrow K,\qquad
 [p]\longmapsto p(T)e,
\]
where $[p]=p+(z^d)$, is a linear isomorphism.
Under this identification, $T$ acts by $[p]\mapsto[zp]$,
and the Hilbert norm on the quotient is given by
\[
 \norm{[p]}=\norm{p(T)e}_K.
\]
For $0\le k\le d$,
\begin{equation}\label{blk:cyclic-ranges}
 \ran T^k
 =\operatorname{span}\{T^je:k\le j<d\}
 =\ker T^{d-k}.
\end{equation}
If $0\ne v\in K$ has first nonzero cyclic coordinate at index $k$,
then $v=T^kp(T)e$ for some polynomial $p$ with $p(0)\ne0$.
Write
\[
 \CCFHComplex[T]=\{p(T):p\in\CCFHComplex[z]\}
\]
for the polynomial algebra generated by $T$.
Since $p(T)$ is invertible,
\begin{equation}\label{blk:cyclic-orbit}
 \CCFHComplex[T]v=\ran T^k,
 \qquad
 T^2\CCFHComplex[T]v=\ran T^{k+2}.
\end{equation}
Here $\ran T^m=\{0\}$ for $m\ge d$.

Set
\[
\mathcal I(T)=T^2\mathbb C[T],\qquad
\mathcal I_1(T)=\{U\in\mathcal I(T):\norm U\le1\}.
\]
The following perturbation estimate, based on \cite[Section~2, (1)]{Claude2026}, is uniform over $\mathcal I_1(T)$.

\begin{lemma}\label{blk:coefficient-bound}
For each block $(K,T)$ there is a constant $L(T)\geq1$ with the following property.
Every $U\in\mathcal I_1(T)$ has a unique polynomial representative of the form
\[
  U=T^2p_U(T),
\]
where $\deg p_U\leq d-3$ if $d\geq3$; for $d=1,2$ we use $p_U=0$.
For contractions $A_1,A_2$ on the same Hilbert space,
\begin{align}
  \norm{p_U(A_1)}&\leq L(T),\label{blk:coeff-norm}\\
  \norm{p_U(A_1)-p_U(A_2)}&\leq L(T)\norm{A_1-A_2},\label{blk:coeff-diff}\\
  \norm{A_1^2p_U(A_1)-A_2^2p_U(A_2)}&\leq2L(T)\norm{A_1-A_2}.\label{blk:coeff-full-diff}
\end{align}
\end{lemma}

\begin{proof}
\addtolength{\belowdisplayskip}{-4pt}
\addtolength{\belowdisplayshortskip}{-4pt}
Assume first that $d\geq3$ and fix $U\in\mathcal I_1(T)$.
By definition, $U=T^2q(T)$ for some polynomial $q\in\mathbb C[z]$. Write
\[
 q(z)=\sum_{k=0}^{d-3}a_kz^k+z^{d-2}r(z),
 \qquad r\in\mathbb C[z].
\]
Since $T^d=0$, we have
\[
 U=\sum_{k=0}^{d-3}a_kT^{k+2}=T^2p_U(T),
 \qquad
 p_U(z)=\sum_{k=0}^{d-3}a_kz^k.
\]
Applying $U$ to the cyclic vector $e$, we obtain
\[
 Ue=\sum_{k=0}^{d-3}a_kT^{k+2}e.
\]
Since $T^2e,\ldots,T^{d-1}e$ are linearly independent,
the coefficients $a_0,\ldots,a_{d-3}$ are uniquely determined by $Ue$.
This proves the uniqueness of $p_U$.

To estimate these coefficients, define the linear map $J_T:\mathbb C^d\to K$ by
\[
 J_T(x_0,\ldots,x_{d-1})
 =\sum_{j=0}^{d-1}x_jT^je.
\]
Since $e,Te,\ldots,T^{d-1}e$ form a basis of $K$, the map $J_T$ is invertible.
The above expansion of $Ue$ in this basis gives
\[
 J_T^{-1}Ue=(0,0,a_0,\ldots,a_{d-3}).
\]
Since $\norm{Ue}\leq1$, this gives
\[
  \Big(\sum_{k=0}^{d-3}|a_k|^2\Big)^{1/2}\leq\norm{J_T^{-1}}.
\]
We may therefore take
\[
  L(T)=\max\{1,d^{3/2}\norm{J_T^{-1}}\}.
\]
The Cauchy--Schwarz inequality then gives
\[
  \sum_{k=0}^{d-3}(k+1)|a_k|\leq L(T).
\]
For $d=1,2$ the ideal is zero and we may take $L(T)=1$.
In both cases, the bound is uniform in $U$ and is fixed before the later choice of a polynomial for a vector pair.
For $k\geq1$, the identity
\[
 A_1^k-A_2^k=\sum_{i=0}^{k-1}A_1^i(A_1-A_2)A_2^{k-1-i}
\]
gives $\norm{A_1^k-A_2^k}\leq k\norm{A_1-A_2}$.
Summing the coefficient bounds, and using $k+2\leq2(k+1)$ for the last inequality, proves the result.
\end{proof}

The next lemma is the multiplier lemma of Claude \cite[Lemma~3.1]{Claude2026}, whose proof we include. 

\begin{lemma}\label{blk:multipliers}
Let $d\geq1$ and $0<\tau\leq1$.
There exist an integer $D\geq2d+1$ and complex numbers $u_0,\ldots,u_{D-1}$ such that
\begin{equation}\label{blk:multiplier-bounds}
  u_0=-1,\qquad u_{D-1}=1,\qquad |u_j|\leq\tau\quad(0<j<D-1),
\end{equation}
and
\begin{equation}\label{blk:multiplier-product}
  \prod_{j=0}^{D-1}(1-u_jz)\equiv1\pmod{z^d}.
\end{equation}
\end{lemma}

\begin{proof}
\addtolength{\belowdisplayskip}{-2pt}
\addtolength{\belowdisplayshortskip}{-2pt}
With $u_0=-1$ and $u_{D-1}=1$ as in \eqref{blk:multiplier-bounds},
the first and last factors in \eqref{blk:multiplier-product} are $1+z$ and $1-z$.
Their product $1-z^2$ is invertible modulo $z^d$, so the required congruence is equivalent to
\[
  \prod_{j=1}^{D-2}(1-u_jz)\equiv (1-z^2)^{-1}\pmod{z^d}.
\]
We shall write the product on the left as $g(z)^\nu$, where $g$ is a polynomial with $g(0)=1$.
The nonzero $u_j$ in this product will be the reciprocals of the zeros of $g$.
Thus the bound $|u_j|\leq\tau$ will follow if $g$ has no zeros in $|z|\leq\tau^{-1}$.

Put $\nu=\lceil d\tau^{-d}\rceil$ and $m=\lfloor(d-1)/2\rfloor$.
Let $g$ be the sum of the terms of degree less than $d$ in the binomial expansion of $(1-z^2)^{-1/\nu}$. Then
\[
  g(z)=\sum_{k=0}^{m}h_kz^{2k},\qquad
  h_0=1,\qquad
  h_k=\frac{k-1+1/\nu}{k}\,h_{k-1}\quad(k\geq1).
\]
Since $g(z)\equiv(1-z^2)^{-1/\nu}\pmod{z^d}$, we have
\[
  g(z)^\nu\equiv(1-z^2)^{-1}\pmod{z^d}.
\]

The recurrence gives $h_1=1/\nu$ and $0<h_{k+1}\leq h_k$ for $k\geq1$.
Hence, for $|z|\leq\tau^{-1}$,
\[
  |g(z)-1|
  \leq \frac{1}{\nu}\sum_{k=1}^{m}\tau^{-2k}
  \leq \frac{m\tau^{-d}}{\nu}
  \leq \frac{m}{d}<1,
\]
where we used $2m<d$ and $0<\tau\leq1$.
Thus every zero of $g$ has modulus greater than $\tau^{-1}$.

List the reciprocals of the zeros of $g$, counted with multiplicity,
in lexicographic order of their real and imaginary parts.
Since $\deg g=2m\leq d-1$, we may append zeros to obtain $\lambda_1,\ldots,\lambda_{d-1}$.
As $g(0)=1$, we have
\[
  g(z)=\prod_{i=1}^{d-1}(1-\lambda_i z),\qquad
  |\lambda_i|\leq\tau\quad(1\leq i\leq d-1).
\]

Set $D=\nu(d-1)+2d+1\geq2d+1$, $u_0=-1$ and $u_{D-1}=1$.
Take $\nu$ consecutive copies of each $\lambda_i$ in the order above, followed by $2d-1$ zeros.
This gives exactly $\nu(d-1)+2d-1=D-2$ entries $u_1,\ldots,u_{D-2}$,
each of modulus at most $\tau$, as required by \eqref{blk:multiplier-bounds}.
For $d=1,2$ we have $g=1$, so all these entries are zero.
Finally, \eqref{blk:multiplier-product} follows from
\[
  \prod_{j=0}^{D-1}(1-u_jz)
  =(1-z^2)g(z)^\nu\equiv1\pmod{z^d}.\qedhere
\]
\end{proof}

\subsection{Coupled blocks and polynomial separation}
\label{blk:coupled-operator}\label{blk:reach-split}

Let $(K,T)$ be a block of dimension $d$ with unit cyclic vector $e$.
Fix $\tau>0$ such that $\norm T+\tau\le1$.
Choose $D\ge2d+1$ and $u_0,\ldots,u_{D-1}$ as in Lemma~\ref{blk:multipliers}.
Write 
$$
K^D=\bigoplus_{j=0}^{D-1}K
$$
for the orthogonal direct sum of $D$ copies of $K$.
For $b\in K$ and $0\le j<D$, define $[b]_j\in K^D$ by
\[
  ([b]_j)_k=\delta_{jk}b \qquad(0\le k<D).
\]
Here $\delta_{jk}$ is the Kronecker delta.
In particular, $[e]_0=(e,0,\ldots,0)$.

We shall construct a nilpotent contraction $S$ on $K^D$ such that $[e]_0$ is cyclic for $S$ and
\[
\norm{S-T^{\oplus D}}\le\tau.
\]
For Lemma~\ref{blk:step}(iii), we also need a polynomial in $S$
whose first and last diagonal blocks are $-T$ and $T$, respectively.

\smallskip
\noindent\emph{Two commuting operators.}
For $v=(v_0,\ldots,v_{D-1})\in K^D$, use the convention $v_{-1}=0$.
Define $X,Y\in\BB(K^D)$ by
\begin{equation}\label{blk:block-xy}
  (Xv)_j=Tv_j,\qquad
  (Yv)_j=u_jTv_j+\tau v_{j-1}
  \qquad(0\le j<D).
\end{equation}
The operator $X=T^{\oplus D}$ satisfies $X^d=0$
and commutes with both the diagonal and the shift parts of $Y$.
By \eqref{blk:multiplier-bounds}, the first and last diagonal blocks of $Y$ are $-T$ and $T$,
and all the other diagonal blocks have norm at most $\tau\norm T$.
The shift term has norm $\tau$, so 
$$
\norm Y\le\norm T+\tau\le1.
$$
To make $Y$ a polynomial in $S$, we shall arrange that
$$S^d=\varepsilon Y$$ for some $\varepsilon>0$.

\smallskip
\noindent\emph{A basis of $K^D$.}
For $0\le i<d$ and $0\le j<D$, set
\[
  g_{i,j}=X^iY^j[e]_0.
\]
The index $j$ in $g_{i,j}$ counts applications of $Y$.
The vector $g_{i,j}$ may have nonzero components in summands of index less than $j$.
For example, $g_{0,1}=-[Te]_0+\tau[e]_1$.
More precisely,
\[
  (g_{i,j})_j=\tau^j T^i e,\qquad
  (g_{i,j})_k=0 \quad(j<k<D).
\]
Indeed, each application of $Y$ increases the summand index by at most one.
The only term in $Y^j[e]_0$ that reaches summand $j$ comes from using the shift at every step and is $\tau^j[e]_j$.
Applying $X^i$ gives the two formulas above.

Suppose that
\[
 \sum_{j=0}^{D-1}\sum_{i=0}^{d-1}c_{i,j}g_{i,j}=0
\]
for some scalars $c_{i,j}$, not all zero. Let
\[
 r=\max\{j: c_{i,j}\ne0
 \text{ for some }0\le i<d\}.
\]
Since $(g_{i,j})_r=0$ whenever $j<r$, taking the $r$-th component gives
\[
 \tau^r\sum_{i=0}^{d-1}c_{i,r}T^ie=0.
\]
Since $\tau>0$ and $e,Te,\ldots,T^{d-1}e$ form a basis of $K$, we have
\[
 c_{0,r}=c_{1,r}=\cdots=c_{d-1,r}=0,
\]
contrary to the choice of $r$.
Thus the $dD$ vectors $g_{i,j}$ are linearly independent and hence form a basis of $K^D$.

To determine the action of $Y$ on $g_{i,D-1}$, we show that $Y^D=0$.
With the convention $[b]_D=0$, \eqref{blk:block-xy} gives
\[
  (Y-u_jX)[b]_j=\tau[b]_{j+1}
  \qquad(b\in K,\ 0\le j<D).
\]
Starting with $[b]_j$ and applying the factors $Y-u_kX$ in the order $k=j,j+1,\ldots,D-1$ therefore gives zero.
Since $XY=YX$, the factors commute.
Hence the product over all $0\le k<D$ annihilates every summand.
By \eqref{blk:multiplier-product}, there are $a_d,\ldots,a_D\in\mathbb C$ such that
\[
  \prod_{k=0}^{D-1}(1-u_kz)=1+\sum_{\ell=d}^{D}a_\ell z^\ell.
\]
Expanding the operator product and using $X^d=0$, we obtain
\[
  0=\prod_{k=0}^{D-1}(Y-u_kX)
   =Y^D+\sum_{\ell=d}^{D}a_\ell X^\ell Y^{D-\ell}
   =Y^D.
\]
With $g_{d,j}=0$ for $0\le j<D$ and $g_{i,D}=0$ for $0\le i<d$, we now have
\[
  Xg_{i,j}=g_{i+1,j},\qquad Yg_{i,j}=g_{i,j+1}
  \qquad(0\le i<d,\ 0\le j<D).
\]

\begin{figure}[htbp]
\centering
\begin{tikzpicture}[x=1cm,y=1cm,>=Stealth,
   cyclicstep/.style={->,line width=.55pt},
   jump/.style={->,line width=.53pt,dash pattern=on 3pt off 2pt},
   every node/.style={inner sep=2pt}]
  \node (a) at (0,0)     {$g_{0,j}$};
  \node (b) at (1.8,0)   {$g_{1,j}$};
  \node (c) at (3.28,0)  {$\cdots$};
  \node (d) at (4.96,0)  {$g_{d-1,j}$};
  \node (e) at (7.22,0)  {$g_{0,j+1}$};
  \node (f) at (9.18,0)  {$g_{1,j+1}$};
  \node (g) at (10.83,0) {$\cdots$};
  \node (h) at (12.65,0) {$g_{d-1,j+1}$};
  \foreach \s/\t in {a/b,b/c,c/d,e/f,f/g,g/h}
    \draw[cyclicstep] (\s) -- (\t);
  \draw[cyclicstep,line width=.85pt]
    (d) -- node[above=1pt] {$\varepsilon$} (e);
  \draw[jump] (a.north) .. controls +(0,1.05) and +(0,1.05) ..
    node[midway,above] {$S^d=\varepsilon Y$} (e.north);
  \draw[jump] (d.south) .. controls +(0,-1.05) and +(0,-1.05) ..
    node[midway,below] {$S^d=\varepsilon Y$} (h.south);
\end{tikzpicture}
\caption{The action of $S$ on two consecutive chains for $d\ge4$ and $0\le j<D-1$.
Unmarked solid arrows have weight one.
Each dashed arrow represents $d$ successive applications of $S$.}
\label{fig:cyclic-step}
\end{figure}
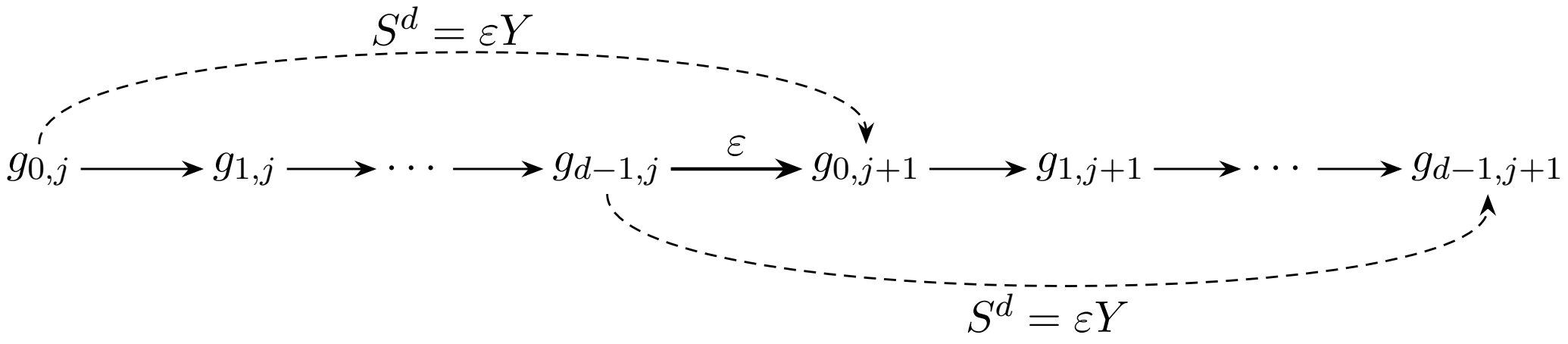

\smallskip
\noindent\emph{Construction of $S$.}
For each $0\le j<D$, the vectors $g_{0,j},\ldots,g_{d-1,j}$ form a chain for $X$.
To join these $D$ chains, define $R\in\BB(K^D)$ on the basis by
\[
  Rg_{i,j}=
  \begin{cases}
    0, & 0\le i<d-1,\\
    g_{0,j+1}, & i=d-1
  \end{cases}
  \qquad(0\le j<D).
\]
Since this basis need not be orthonormal,
we use the operator norm of $R$ to choose the size of the perturbation. Set
\[
  \varepsilon=\frac{\tau}{1+\norm R},\qquad S=X+\varepsilon R.
\]
Then, for $0\le j<D$,
\[
  Sg_{i,j}=g_{i+1,j}\quad(0\le i<d-1),\qquad
  Sg_{d-1,j}=\varepsilon g_{0,j+1}.
\]
As illustrated in Figure~\ref{fig:cyclic-step},
applying $S$ $d-i$ times to $g_{i,j}$ gives $\varepsilon g_{0,j+1}$.
Applying $S$ another $i$ times gives
\[
  S^dg_{i,j}=\varepsilon S^ig_{0,j+1}
  =\varepsilon g_{i,j+1}=\varepsilon Yg_{i,j}.
\]
For $j=D-1$ both sides are zero.

The formula for $S^dg_{i,j}$ and the choice of $\varepsilon$ give
\begin{equation}\label{blk:coupled-identities}
  S^d=\varepsilon Y,\qquad
  \norm{S-X}=\varepsilon\norm R\le\tau.
\end{equation}
In particular, $\norm S\le\norm T+\tau\le1$.
Put $q=dD$.
Then $S^q=\varepsilon^D Y^D=0$.
Since $S^i[e]_0=g_{i,0}$ for $0\le i<d$, we also have
\[
  S^{i+dj}[e]_0=(S^d)^j g_{i,0}
  =\varepsilon^j Y^j g_{i,0}=\varepsilon^j g_{i,j}
  \qquad(0\le i<d,\ 0\le j<D).
\]
As $\varepsilon>0$, the vectors $S^k[e]_0$, $0\le k<q$, form a basis of $K^D$.
Thus $(K^D,S)$ is a block of dimension $q$ with unit cyclic vector $[e]_0$.

We next show that this coupling gives the required polynomial separation
and independent actions on the two endpoint copies.

For $v=(v_0,\ldots,v_{D-1})\in K^D$, set
\[
 V^-v=\sqrt2\,v_0,\qquad V^+v=\sqrt2\,v_{D-1}.
\]
We establish the two endpoint properties of \cite[Lemma~3.2]{Claude2026}.

\begin{lemma}\label{blk:step}
Let $(K,T)$ be a block of dimension $d$, and let $\tau>0$ satisfy $\norm T+\tau\leq1$.
There exist $D\geq2d+1$, a block $(K^D,S)$, and a constant $\mu>0$ such that
\begin{enumerate}
\item[(i)] $\norm{S-T^{\oplus D}}\leq\tau$.

\item[(ii)] \emph{(Polynomial separation)}
If $v,w\in K^D$ satisfy $\norm v,\norm w\leq2$ and $\norm{V^-v},\norm{V^+w}\geq1/2$,
there is $U\in\mathcal I_1(S)$ such that
\[
 \operatorname{Re}\langle Uv,w\rangle\geq\mu.
\]

\item[(iii)] \emph{(Independent endpoint actions)}
For any $U_-,U_+\in\mathcal I_1(T)$, there is $G\in\mathcal I_1(S)$ such that
\begin{equation}\label{blk:split-bound}
 \norm{G-(U_-\oplus0\oplus\cdots\oplus0\oplus U_+)}
 \leq24L(T)\tau.
\end{equation}
\end{enumerate}
\end{lemma}

\begin{proof}
Choose $D\geq2d+1$ and $u_0,\ldots,u_{D-1}$ as in Lemma~\ref{blk:multipliers}, and put $q=dD$.
Let $X=T^{\oplus D}$ and let $Y$ be given by \eqref{blk:block-xy}.
For these $X$ and $Y$, fix a block $(K^D,S)$ and a number $\varepsilon>0$ satisfying \eqref{blk:coupled-identities}.
Then $S^d=\varepsilon Y$ and
\[
  \norm{S-T^{\oplus D}}=\norm{S-X}\leq\tau,
\]
which proves (i).

\smallskip
\noindent\emph{Polynomial separation.}
Let $E_-,E_+$ be the orthogonal projections onto the first and last copies of $K$, respectively, and set $a=d^2$.
Since $S^a=\varepsilon^dY^d$, $u_0=-1$, $u_{D-1}=1$, and $T^d=0$,
\[
 E_-S^a=0,\qquad S^aE_+=0.
\]
By \eqref{blk:cyclic-ranges} applied to $S$,
\[
 \ran S^a\subseteq\ker E_-,\qquad
 E_+K^D\subseteq\ker S^a=\ran S^{q-a}.
\]
If $v_0\ne0$, then $v\notin\ran S^a$.
Its first nonzero cyclic coordinate therefore has index $k<a$.
Since $D\geq2d+1$,
\[
 q-a=d(D-d)\geq d(d+1)\geq k+2,
\]
and \eqref{blk:cyclic-orbit} gives
\[
 S^2\mathbb C[S]v=\ran S^{k+2}
 \supseteq\ran S^{q-a}\supseteq E_+K^D.
\]
Thus, if also $w_{D-1}\ne0$, some $U_0\in S^2\mathbb C[S]$ satisfies
\[
 U_0v=E_+w,\qquad
 \langle U_0v,w\rangle=\norm{E_+w}^2>0.
\]
As $S^q=0$,
\[
 \max_{2\le\ell<q}|\langle S^\ell v,w\rangle|>0.
\]
The maximum is continuous in $(v,w)$, and the admissible pairs in (ii) form a nonempty compact set. Hence
\[
 \mu_{\min}:=\min_{(v,w)}\max_{2\le\ell<q}
              |\langle S^\ell v,w\rangle|>0,
\]
where the minimum is taken over these pairs.
For each pair, choose a maximizing $\ell$ and a unimodular scalar $\omega$
such that $\langle\omega S^\ell v,w\rangle=|\langle S^\ell v,w\rangle|$.
Then $U=\omega S^\ell\in\mathcal I_1(S)$ satisfies (ii) for every $0<\mu\le\mu_{\min}$.
We give an explicit choice of $\mu$ after the proof.

\smallskip
\noindent\emph{Independent endpoint actions.}
We first approximate $X^2E_-$ and $X^2E_+$ by polynomials in $S$.
Recall from \eqref{blk:block-xy} that $X=T^{\oplus D}$. Set
\[
  Z=X(E_+-E_-)=(-T)\oplus0\oplus\cdots\oplus0\oplus T.
\]
Since $X$ commutes with $E_-$ and $E_+$ and $E_-E_+=0$, we have
\[
  Z^2=X^2(E_++E_-),\qquad XZ=X^2(E_+-E_-).
\]
Taking the sum and the difference gives
\begin{equation}\label{blk:endpoint-quadratics}
  \tfrac12(Z^2\pm XZ)=X^2E_\pm.
\end{equation}
The multiplier bounds \eqref{blk:multiplier-bounds} and \eqref{blk:block-xy} give $\norm{Y-Z}\leq2\tau$.
As $S,X,Y,Z$ are contractions and $\norm{S-X}\leq\tau$,
\[
 \norm{Y^2-Z^2}\leq6\tau,\qquad
 \norm{SY-XZ}\leq3\tau.
\]
Define
\[
 W_\pm=\tfrac12(Y^2\pm SY)
 =\tfrac12(\varepsilon^{-2}S^{2d}
              \pm\varepsilon^{-1}S^{d+1})\in\mathcal I(S).
\]
Then \eqref{blk:endpoint-quadratics} yields
\begin{equation}\label{blk:endpoint-approx}
 \norm{W_\pm-X^2E_\pm}\leq\tfrac92\tau.
\end{equation}

For $U_\pm\in\mathcal I_1(T)$, let $U_\pm=T^2p_\pm(T)$,
where $p_\pm$ are the representatives from Lemma~\ref{blk:coefficient-bound}, and put
\[
 C_{\mathrm{end}}=U_-\oplus0\oplus\cdots\oplus0\oplus U_+,
 \qquad G_0=p_-(S)W_-+p_+(S)W_+.
\]
Since
\[
 C_{\mathrm{end}}=p_-(X)X^2E_-+p_+(X)X^2E_+,
\]
\eqref{blk:coeff-norm}, \eqref{blk:coeff-diff}, and \eqref{blk:endpoint-approx} imply
\[
 \norm{G_0-C_{\mathrm{end}}}
 \leq\sum_{s\in\{-,+\}}
   \Bigl(\norm{p_s(S)}\norm{W_s-X^2E_s}
     +\norm{p_s(S)-p_s(X)}\norm{X^2E_s}\Bigr)
 \leq11L(T)\tau.
\]
Set $\beta=12L(T)\tau$ and $G=G_0/(1+\beta)$.
Since $G_0\in\mathcal I(S)$ and $\norm{G_0}\leq1+\beta$, we have $G\in\mathcal I_1(S)$.
Moreover,
\[
 \norm{G-C_{\mathrm{end}}}
 \leq\beta\norm G+\norm{G_0-C_{\mathrm{end}}}
 \leq2\beta=24L(T)\tau,
\]
proving (iii).
\end{proof}

\smallskip
\noindent\emph{An explicit lower bound for the separation constant.}
The compactness argument in Lemma~\ref{blk:step}(ii) shows that $\mu_{\min}>0$.
To specify the parameters in the next subsection,
we now bound $\mu_{\min}$ from below in terms of the coupled block.
Retain $q=dD$, $a=d^2$ and the projections $E_-,E_+$ from the proof.
As in the proof of Lemma~\ref{blk:coefficient-bound}, let
\[
 J_S:\CCFHComplex^q\longrightarrow K^D,\qquad
 J_Se_i=b_i:=S^i[e]_0\quad(0\le i<q)
\]
be the map from the standard basis to the cyclic basis. Set
\[
 \kappa=\norm{J_S}\norm{J_S^{-1}},\qquad
 \delta=\frac{1}{4\sqrt2\,d\kappa}.
\]
For $v,w$ as in Lemma~\ref{blk:step}(ii), put
\[
 \alpha_i=\frac{(J_S^{-1}v)_i}{2\norm{J_S^{-1}}},\qquad
 \beta_j=\frac{\langle b_{q-1-j},w\rangle}{2\norm{J_S}}
 \qquad(0\le i,j<q).
\]
Then $|\alpha_i|,|\beta_j|\le1$.
Since $E_-S^a=0$, only the first $a$ cyclic coordinates of $v$ contribute to $E_-v$. Hence
\[
 \frac1{2\sqrt2}\le\norm{E_-v}
 \le \norm{J_S}\Bigl(\sum_{i<a}|(J_S^{-1}v)_i|^2\Bigr)^{1/2}
 \le 2\kappa\sqrt a\max_{i<a}|\alpha_i|.
\]
Every unit vector $h\in E_+K^D$ belongs to $\ran S^{q-a}=\operatorname{span}\{b_{q-a},\ldots,b_{q-1}\}$.
Expanding $h$ in this basis gives
\[
 |\langle h,w\rangle|
 \le \norm{J_S^{-1}h}
     \Bigl(\sum_{j<a}|\langle b_{q-1-j},w\rangle|^2\Bigr)^{1/2}
 \le 2\kappa\sqrt a\max_{j<a}|\beta_j|.
\]
Taking the supremum over $h$ and using $\norm{E_+w}\ge1/(2\sqrt2)$, we conclude that
\[
 \max_{i<a}|\alpha_i|\ge\delta,\qquad
 \max_{j<a}|\beta_j|\ge\delta.
\]

Define $\theta_k=\theta_k(S)$ by
\[
 \theta_0=\delta,\qquad
 \theta_{k+1}=\frac{\theta_k^2}{4q}\quad(k\ge0).
\]
The $2q+1$ intervals $[\theta_{k+1},\theta_k)$, $0\le k\le2q$, are disjoint.
At least one contains none of the $2q$ numbers $|\alpha_i|,|\beta_j|$.
Fix such a $k$ and let $i_0,j_0$ be the least indices
for which $|\alpha_{i_0}|\ge\theta_k$ and $|\beta_{j_0}|\ge\theta_k$, respectively.
Since $\theta_k\le\delta$, both indices are less than $a$.
In the sum over $i+j=i_0+j_0$, every pair other than $(i_0,j_0)$ has either $i<i_0$ or $j<j_0$.
Thus at least one factor in each of the other terms has modulus less than $\theta_{k+1}$.
It follows that
\[
 \left|\sum_{i+j=i_0+j_0}\alpha_i\beta_j\right|
 \ge\theta_k^2-q\theta_{k+1}
 =\frac34\theta_k^2\ge\frac34\theta_{2q}^2.
\]
Set $\ell=q-1-i_0-j_0$.
Since $q\ge2a+d$, we have $2\le d+1\le\ell<q$.
The identities $S^\ell b_i=b_{i+\ell}$ for $i+\ell<q$ and $S^\ell b_i=0$ otherwise give
\[
 \langle S^\ell v,w\rangle
 =4\kappa\sum_{i+j=i_0+j_0}\alpha_i\beta_j,\qquad
 |\langle S^\ell v,w\rangle|\ge3\kappa\theta_{2q}^2.
\]
Since $\kappa\ge1$, we may therefore take
\[
 0<\mu:=\theta_{2q}(S)^2\le\mu_{\min}
\]
in Lemma~\ref{blk:step}(ii), with $U=\omega S^\ell$ for a suitable unimodular scalar $\omega$.

\subsection{Construction of the limiting operator}
\label{blk:limiting-operator}\label{blk:tower}

We apply Lemma~\ref{blk:step} repeatedly
to obtain cyclic nilpotent contractions $C_n$ on finite-dimensional spaces $K_n$.
At each step we compare $C_{n+1}$ with a direct sum of copies of $C_n$.
To pass to the limit, we shall realize these direct sums on a single Hilbert space $\mathcal K$
and prove that the resulting operators $\widehat C_n$ converge in norm to a quasinilpotent contraction $C$.
We follow \cite[Sections~4--5]{Claude2026}.

\medskip
\noindent\emph{Step 1. Choice of the perturbation at level $n+1$.}
Start with
\[
  K_0=\mathbb C,\quad C_0=0,\quad c_0=1,\quad d_0=1,\quad
  \tau_0=\mu_0=1.
\]
Here $\mu_0$ is an initial value.
For $n\ge1$, $\mu_n$ will be the separation constant in Lemma~\ref{blk:step}(ii) for $C_n$.

Suppose that the blocks $(K_j,C_j)$ and the positive numbers $\tau_j,\mu_j$
have been chosen for $0\le j\le n$.
Write $d_n=\dim K_n$ and let $c_n$ be the chosen unit cyclic vector for $C_n$.
We assume inductively that
\[
  \norm{C_n}\le\sum_{j=1}^{n}\tau_j,
\]
where the sum is zero for $n=0$.
Using the cyclic basis $c_n,C_nc_n,\ldots,C_n^{d_n-1}c_n$,
fix $L_n=L(C_n)$ as in the proof of Lemma~\ref{blk:coefficient-bound}.

For a perturbation of size $\tau_{n+1}$,
the error in Lemma~\ref{blk:step}(iii) is at most $\gamma_{n+1}=24L_n\tau_{n+1}$.
We choose $\tau_{n+1}$ to be the largest number of the form $2^{-k}$, $k\ge1$ an integer, for which
\begin{align}
  \tau_{n+1}
  &\le \tfrac12\tau_n,
  \label{blk:tower-halving}\\
  \gamma_{n+1}
  &\le 2^{-n-3}\min_{0\le j\le n}\mu_j,
  \label{blk:tower-split-choice}\\
  2d_n\tau_{n+1}
  &\le 2^{-2nd_n}\le e^{-nd_n}.
  \label{blk:tower-spectral-choice}
\end{align}
Such a choice is possible
since all three upper bounds for $\tau_{n+1}$ are positive and depend only on data already fixed.
The last comparison in \eqref{blk:tower-spectral-choice} follows from $\log 4>1$.

The first bound makes the perturbations summable.
The second ensures that later errors remain small compared with every separation constant already obtained.
The third will control $C^{d_n}$, where $d_n$ is the nilpotency order of $C_n$.

\medskip
\noindent\emph{Step 2. Construction of the next block.}
By the induction hypothesis and \eqref{blk:tower-halving},
\[
  \norm{C_n}+\tau_{n+1}
  \le\sum_{j=1}^{n+1}\tau_j
  \le\sum_{j=1}^{n+1}2^{-j}<1.
\]
We may therefore apply Lemma~\ref{blk:step}.
In the construction of Subsection~\ref{blk:coupled-operator},
take $(K,T,e,\tau)=(K_n,C_n,c_n,\tau_{n+1})$
and use the multipliers in the order fixed in the proof of Lemma~\ref{blk:multipliers}.
Write $D_{n+1}$ for the resulting integer $D$
and $C_{n+1}$ for the operator $S$ in \eqref{blk:coupled-identities}.
Then
\[
  K_{n+1}=K_n^{D_{n+1}},\qquad
  d_{n+1}=D_{n+1}d_n,\qquad D_{n+1}\ge2d_n+1,
\]
and $c_{n+1}=[c_n]_0$ is a unit cyclic vector for $C_{n+1}$.
Part~(i) of Lemma~\ref{blk:step} gives
\begin{equation}\label{blk:tower-step}
  \norm{C_{n+1}-C_n^{\oplus D_{n+1}}}\le\tau_{n+1}.
\end{equation}
In particular, $\norm{C_{n+1}}\le\norm{C_n}+\tau_{n+1} \le\sum_{j=1}^{n+1}\tau_j$, as required for the next step.

For part~(ii), use the explicit bound following Lemma~\ref{blk:step} with $d=d_n$, $q=d_{n+1}$ and $S=C_{n+1}$.
We may now set
\[
  \mu_{n+1}=\theta_{2d_{n+1}}(C_{n+1})^2>0.
\]
This completes the induction.
In particular, the choice of $\tau_{n+1}$ uses only $\mu_0,\ldots,\mu_n$,
whereas $\mu_{n+1}$ depends on the new block.

We next bound the accumulated error in Lemma~\ref{blk:step}(iii) after any fixed level $n\ge0$.
For $m>n$, replacing $n$ by $m-1$ in \eqref{blk:tower-split-choice} gives
\[
  \gamma_m\le 2^{-m-2}\min_{0\le j<m}\mu_j
  \le 2^{-m-2}\mu_n.
\]
Consequently,
\begin{equation}\label{blk:tower-split-tail}
  \sum_{m=n+1}^{\infty}\gamma_m
  \le \mu_n\sum_{m=n+1}^{\infty}2^{-m-2}
  =2^{-n-2}\mu_n\le\tfrac14\mu_n.
\end{equation}

\medskip
\noindent\emph{Step 3. The Hilbert space $\mathcal K$.}
We embed $K_n$ in $K_{n+1}$ so that both endpoint maps in Lemma~\ref{blk:step} recover the original vector. Define
\begin{equation}\label{blk:tower-embedding}
  \iota_n:K_n\longrightarrow K_{n+1},\qquad
  \iota_n b=\frac{[b]_0+[b]_{D_{n+1}-1}}{\sqrt2}.
\end{equation}
The two summands are orthogonal, so $\iota_n$ is an isometry.
At this step $V^-\iota_n b=V^+\iota_n b=b$ for every $b\in K_n$.
Notice that $\iota_n c_n$ differs from the cyclic vector $c_{n+1}=[c_n]_0$.

Identify $K_n$ with $\iota_n K_n$ and let $\mathcal K$ be the completion of $\bigcup_{n\ge0}K_n$.
Since $d_n\to\infty$, the space $\mathcal K$ is separable and infinite-dimensional.
Let $P_n$ be the orthogonal projection of $\mathcal K$ onto $K_n$.
The subspaces $K_n$ increase and have dense union, so $P_n\to I$ strongly.

To fix coordinates on $\mathcal K$, begin with the unit vector $1\in K_0$.
Given an ordered orthonormal basis of $K_n$, form the basis of $K_{n+1}$ by listing the vectors
\[
  \iota_n b,\qquad
  \frac{[b]_0-[b]_{D_{n+1}-1}}{\sqrt2},\qquad
  [b]_j\quad(1\le j\le D_{n+1}-2)
\]
in the indicated order.
In the first two groups and for each fixed $j$ in the last group,
$b$ runs through the basis of $K_n$ in its given order.
In the last group $j$ increases from $1$ to $D_{n+1}-2$.
The first two groups form an orthonormal basis of the sum of the two endpoint copies of $K_n$.
The remaining groups give the bases of the intervening summands.
Throughout the paper, we use this ordered orthonormal basis to identify $\mathcal K$ unitarily with $\ell^2$.
Under this identification, $K_n$ is the span of the first $d_n$ coordinate vectors.

\medskip
\noindent\emph{Step 4. Amplification to $\mathcal K$.}
The estimate \eqref{blk:tower-step} compares $C_{n+1}$ with $C_n^{\oplus D_{n+1}}$ on $K_{n+1}$.
The latter agrees with $C_n$ on the embedded copy of $K_n$.
We use this compatibility to extend any fixed $U\in\BB(K_n)$ to $\mathcal K$.
For $m\ge n$, define $U_{n,m}\in\BB(K_m)$ recursively by
\[
  U_{n,n}=U,\qquad U_{n,m+1}=U_{n,m}^{\oplus D_{m+1}}.
\]
By \eqref{blk:tower-embedding}, for $b\in K_m$ we have
\[
  U_{n,m+1}\iota_m b
  =\frac{[U_{n,m}b]_0+[U_{n,m}b]_{D_{m+1}-1}}{\sqrt2}
  =\iota_m U_{n,m}b.
\]
Thus the operators $U_{n,m}$ agree on the embedded subspaces.
Since $\norm{U_{n,m}}=\norm U$, they determine a unique operator $\widehat U\in\BB(\mathcal K)$ with
\[
  \widehat U|_{K_m}=U_{n,m}\quad(m\ge n),\qquad
  \norm{\widehat U}=\norm U.
\]
Direct sums preserve products and adjoints.
Hence, for fixed $n$, the map $U\mapsto\widehat U$ is an isometric unital $*$-homomorphism.
Thus $\widehat{p(U)}=p(\widehat U)$ for every polynomial $p$.
Starting the same sequence of direct sums at level $n+1$ also gives
\[
  \widehat{U^{\oplus D_{n+1}}}=\widehat U.
\]

In the ordered bases of Step~3, $U_{n,m+1}$ acts as $U_{n,m}$ on each of the $D_{m+1}$ groups of basis vectors.
Indeed, it replaces $b$ by $U_{n,m}b$ in each of the three formulas for the basis vectors.
Thus the matrix of $U_{n,m}$ is a direct sum of $d_m/d_n$ copies of the matrix of $U$.
Passing to the limit gives countably many copies.
With $\mathcal F_n$ a copy of $\ell^2$ indexing these summands, we obtain
\begin{equation}\label{blk:tensor-amplification}
  \mathcal K\simeq K_n\otimes\mathcal F_n,\qquad
  \widehat U=U\otimes I_{\mathcal F_n}.
\end{equation}
For each $n$ the unitary identification is the same for all $U\in\BB(K_n)$.

\medskip
\noindent\emph{Step 5. Norm convergence and quasinilpotence.}
Apply Step~4 at level $n+1$ to the two operators in \eqref{blk:tower-step}.
Since the amplification of $C_n^{\oplus D_{n+1}}$ is $\widehat C_n$, we have
\[
  \norm{\widehat C_{n+1}-\widehat C_n}
  =\norm{C_{n+1}-C_n^{\oplus D_{n+1}}}\le\tau_{n+1}.
\]
By \eqref{blk:tower-halving}, $\sum_{k\ge1}\tau_k<\infty$.
The contractions $\widehat C_n$ therefore converge in operator norm to a contraction $C\in\BB(\mathcal K)$, and
\begin{equation}\label{blk:tower-limit}
  \norm{C-\widehat C_n}
  \le\sum_{k=n+1}^{\infty}\tau_k\le2\tau_{n+1}.
\end{equation}

To prove quasinilpotence, we estimate $\|C^{d_n}\|$ at the nilpotency orders $d_n$ of the finite blocks.
See also Badea~\cite[Theorem~8.3]{Badea2026} and Nayak~\cite[Corollary~5.6]{Nayak2026}.
Since $C_n^{d_n}=0$, we have $\widehat C_n^{d_n}=0$.
The identity
\[
  C^{d_n}-\widehat C_n^{d_n}
  =\sum_{j=0}^{d_n-1}C^{d_n-1-j}
    (C-\widehat C_n)\widehat C_n^j
\]
and the contractivity of both operators give
\[
  \norm{C^{d_n}}
  \le d_n\norm{C-\widehat C_n}
  \le 2d_n\tau_{n+1}\le e^{-nd_n},
\]
where the last two inequalities follow from \eqref{blk:tower-limit} and \eqref{blk:tower-spectral-choice}.
It follows that
\[
r(C)\le\norm{C^{d_n}}^{1/d_n}\le e^{-n}
\]
for every $n\ge1$.
Hence $r(C)=0$ and $\sigma(C)=\{0\}$.

Table~\ref{tab:tau-conditions} summarizes the three estimates.
In Subsection~\ref{blk:separation-subsection}, we shall obtain a lower bound of $\mu_n/2$ by averaging.
The total error from repeated applications of Lemma~\ref{blk:step}(iii)
and the passage from $\widehat C_m$ to $C$
will be at most $\mu_n/4$ by \eqref{blk:tower-split-tail} and \eqref{blk:tower-limit}.

\begin{table}[htbp]
\centering
\caption{The three bounds on $\tau_{n+1}$ and their consequences.}
\label{tab:tau-conditions}
\smallskip
\renewcommand{\arraystretch}{1.35}
\begin{tabular*}{.97\linewidth}{@{\extracolsep{\fill}}cll@{}}
\toprule
Condition & Estimate & Purpose\\
\midrule
\eqref{blk:tower-halving}
 & $\norm{C-\widehat C_n}\le2\tau_{n+1}$
 & Norm convergence\\
\eqref{blk:tower-split-choice}
 & $\sum_{m>n}\gamma_m\le\mu_n/4$
 & Preservation of separation\\
\eqref{blk:tower-spectral-choice}
 & $\norm{C^{d_n}}^{1/d_n}\le e^{-n}$
 & Quasinilpotence\\
\bottomrule
\end{tabular*}
\end{table}

\subsection{Separation at the limit}\label{blk:separation-subsection}

Badea \cite[Lemma~7.1 and Theorem~7.3]{Badea2026} and Nayak \cite[Lemma~4.1 and Theorem~5.5]{Nayak2026}
give related arguments for passing the polynomial separation estimates from the finite blocks to the limit.

For $k\ge1$, let $V_k^\pm:K_k\to K_{k-1}$ be the endpoint maps from Lemma~\ref{blk:step}:
\[
 V_k^-v=\sqrt2\,v_0,\qquad
 V_k^+v=\sqrt2\,v_{D_k-1},
\qquad v=(v_j)_{j=0}^{D_k-1}\in K_k.
\]
They restrict to the identity on the embedded $K_{k-1}$, and
\begin{equation}\label{blk:endpoint-average}
 \frac12\Bigl(\norm{V_k^-v}^2+\norm{V_k^+v}^2\Bigr)
 =\norm{v_0}^2+\norm{v_{D_k-1}}^2\le\norm v^2.
\end{equation}

For $m\ge n\ge1$ and $\omega=(\omega_{n+1},\ldots,\omega_m) \in\{-,+\}^{m-n}$, set
\[
V^\omega
=V_{n+1}^{\omega_{n+1}}\cdots V_m^{\omega_m}
:K_m\to K_n.
\]
For any family $(X_\omega)$ indexed by these words, write
\[
\mathbb E_\omega X_\omega
=2^{-(m-n)}
\sum_{\omega\in\{-,+\}^{m-n}}X_\omega.
\]
When $m=n$, the word is empty and $V^\omega=I$. 
Iterating \eqref{blk:endpoint-average} gives
\begin{equation}\label{blk:word-average}
 \mathbb E_\omega\norm{V^\omega v}^2\le\norm v^2
 \quad(v\in K_m),\qquad
 V^\omega a=a\quad(a\in K_n).
\end{equation}

\begin{lemma}\label{blk:recursive-splitting-lemma}
For $m\ge n\ge1$, let $U_\omega\in\mathcal I_1(C_n)$ be given for each $\omega\in\{-,+\}^{m-n}$, and set
\begin{equation}\label{blk:averaged-endpoint-operator}
 G_m=\mathbb E_\omega(V^\omega)^*U_\omega V^\omega.
\end{equation}
Then $\norm{G_m}\le1$, and there exists $U_m\in\mathcal I_1(C_m)$ such that
\begin{equation}\label{blk:recursive-splitting}
 \norm{U_m-G_m}\le\sum_{k=n+1}^{m}\gamma_k.
\end{equation}
\end{lemma}

\begin{proof}
For $v,w\in K_m$, the Cauchy--Schwarz inequality and \eqref{blk:word-average} give
\[
 |\langle G_mv,w\rangle|
 \le\mathbb E_\omega\norm{V^\omega v}\norm{V^\omega w}
 \le\norm v\norm w.
\]
The assertion is immediate for $m=n$.
For $m>n$, write each word as $\omega=(\nu,s)$, where $s\in\{-,+\}$ is its last sign.
Then $V^\omega=V^\nu V_m^s$ with $V^\nu:K_{m-1}\to K_n$.
For each $s$, set
\[
 G_{m-1}^s=2^{-(m-1-n)}
 \sum_{\nu\in\{-,+\}^{m-1-n}}(V^\nu)^*U_{(\nu,s)}V^\nu
 \in\BB(K_{m-1}).
\]
Grouping the terms of \eqref{blk:averaged-endpoint-operator} by the last sign gives
\[
 G_m
 =\tfrac12(V_m^-)^*G_{m-1}^-V_m^-
   +\tfrac12(V_m^+)^*G_{m-1}^+V_m^+
 =G_{m-1}^-\oplus0\oplus\cdots\oplus0\oplus G_{m-1}^+.
\]
For $m=n+2$, this groups $U_{--}$ with $U_{+-}$ and $U_{-+}$ with $U_{++}$,
as shown in Figure~\ref{fig:endpoint-recursion}.
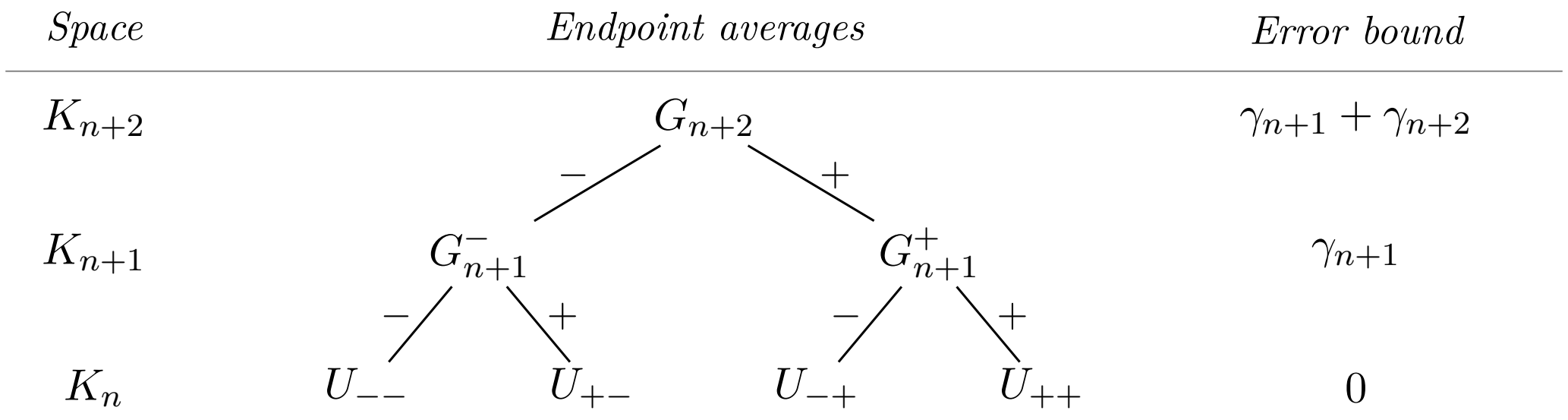
\begin{figure}[htbp]
\centering
\begin{tikzpicture}[x=1cm,y=1cm,
   branch/.style={line width=.57pt},
   sign/.style={inner sep=0pt,font=\small,yshift=2pt},
   op/.style={inner sep=1.3pt}]
  \node[font=\small\itshape] at (0,0.78) {Space};
  \node[font=\small\itshape] at (5.32,0.78) {Endpoint averages};
  \node[font=\small\itshape] at (11.00,0.78) {Error bound};
  \draw[black!50,line width=.36pt] (-.77,.42) -- (12.80,.42);
  \node at (0,0) {$K_{n+2}$};
  \node at (0,-1.17) {$K_{n+1}$};
  \node at (0,-2.34) {$K_n$};
  \node[op] (root) at (5.32,0) {$G_{n+2}$};
  \node[op] (a) at (3.36,-1.17) {$G_{n+1}^-$};
  \node[op] (b) at (7.28,-1.17) {$G_{n+1}^+$};
  \node[op] (aa) at (2.38,-2.34) {$U_{--}$};
  \node[op] (ab) at (4.34,-2.34) {$U_{+-}$};
  \node[op] (ba) at (6.30,-2.34) {$U_{-+}$};
  \node[op] (bb) at (8.26,-2.34) {$U_{++}$};
  \foreach \p/\l/\r in {root/a/b,a/aa/ab,b/ba/bb}{
    \draw[branch] (\p) -- node[sign,xshift=-6pt] {$-$} (\l);
    \draw[branch] (\p) -- node[sign,xshift=6pt] {$+$} (\r);
  }
  \node at (11,0) {$\gamma_{n+1}+\gamma_{n+2}$};
  \node at (11,-1.17) {$\gamma_{n+1}$};
  \node at (11,-2.34) {$0$};
\end{tikzpicture}
\caption{For $m=n+2$, split first by $\omega_{n+2}$, then by $\omega_{n+1}$.
Each parent is the direct sum of its two children with zero blocks in between.
The right column bounds the distance to $\mathcal I_1(C_k)$ at level $k$.}
\label{fig:endpoint-recursion}
\end{figure}

By induction, there are $U^\pm\in\mathcal I_1(C_{m-1})$ with
\[
 \norm{U^\pm-G_{m-1}^\pm}
 \le\sum_{k=n+1}^{m-1}\gamma_k.
\]
Lemma~\ref{blk:step}(iii) gives $U_m\in\mathcal I_1(C_m)$ with
\[
 \norm{U_m-G_m}
 \le\gamma_m+
   \max_{s\in\{-,+\}}\norm{U^s-G_{m-1}^s}
 \le\sum_{k=n+1}^{m}\gamma_k.\qedhere
\]
\end{proof}

\begin{theorem}\label{blk:limit}
Let $C=\lim_{n\to\infty}\widehat C_n$ be the quasinilpotent contraction on $\mathcal K\simeq\ell^2$
constructed in Subsection~\ref{blk:limiting-operator}.
For every nonzero $\xi,\eta\in\mathcal K$,
there exists $q\in z^2\CCFHComplex[z]$ with $\norm{q(C)}\le2$ such that
\begin{equation}\label{blk:limiting-separation}
 \operatorname{Re}\langle q(C)\xi,\eta\rangle>0.
\end{equation}
If $\norm\xi=\norm\eta=1$ and $n\ge1$ satisfies
\[
 \norm{(I-P_{n-1})\xi},\ \norm{(I-P_{n-1})\eta}<\frac18,
\]
then $q$ may be chosen so that
\[
\operatorname{Re}\langle q(C)\xi,\eta\rangle>\mu_n/8.
\]
Consequently, every nonzero vector is cyclic for $C$ and
\[
\Lat(C)=\{\{0\},\mathcal K\}.
\]
\end{theorem}

\begin{proof}
It suffices to prove the quantitative separation estimate for unit vectors $\xi,\eta\in\mathcal K$,
since the assertion for arbitrary nonzero vectors follows by normalization.

Since $P_k\to I$ strongly, there exists $n\ge1$ satisfying the two inequalities in the statement.
Fix any such $n$ and put
\[
 a=P_{n-1}\xi,\qquad b=P_{n-1}\eta,
 \qquad\norm a,\norm b>\frac78.
\]
For $m\ge n$, set $v=P_m\xi$, $w=P_m\eta$.
By \eqref{blk:word-average},
\[
 \begin{aligned}
 \mathbb E_\omega\norm{V^\omega v-a}^2
 &\le\norm{v-a}^2<\frac1{64},\\
 \mathbb E_\omega\norm{V^\omega w-b}^2
 &\le\norm{w-b}^2<\frac1{64}.
 \end{aligned}
\]
Chebyshev's inequality gives a set $\Gamma_m$ of more than half the words on which
\[
 \norm{V^\omega v-a},\ \norm{V^\omega w-b}<\frac14.
\]
For $\omega\in\Gamma_m$,
\[
 \norm{V^\omega v},\ \norm{V^\omega w}<\frac54<2,
\]
and, since $V_n^-a=a$ and $V_n^+b=b$,
\[
 \begin{aligned}
 \norm{V_n^-V^\omega v}
 &>\frac78-\frac{\sqrt2}{4}>\frac12,\\
 \norm{V_n^+V^\omega w}
 &>\frac78-\frac{\sqrt2}{4}>\frac12.
 \end{aligned}
\]
By Lemma~\ref{blk:step}(ii), choose $U_\omega\in\mathcal I_1(C_n)$ such that
\[
 \operatorname{Re}\langle U_\omega V^\omega v,V^\omega w\rangle_{K_n}
 \ge\mu_n\quad(\omega\in\Gamma_m),
\]
and set $U_\omega=0$ otherwise.
By \eqref{blk:averaged-endpoint-operator},
\[
 \operatorname{Re}\langle G_mv,w\rangle_{K_m}
 =\mathbb E_\omega\operatorname{Re}
   \langle U_\omega V^\omega v,V^\omega w\rangle_{K_n}
 \ge\frac{\mu_n}{2}.
\]
Lemma~\ref{blk:recursive-splitting-lemma} yields $U_m\in\mathcal I_1(C_m)$ with
\[
 \operatorname{Re}\langle U_mv,w\rangle
 \ge\frac{\mu_n}{2}-\sum_{k=n+1}^{m}\gamma_k.
\]

By Lemma~\ref{blk:coefficient-bound},
choose the reduced polynomial $q_m(z)=z^2p_{U_m}(z)$ satisfying $U_m=q_m(C_m)$.
Its amplification is $\widehat U_m=q_m(\widehat C_m)$, with $\norm{\widehat U_m}\le1$.
The uniform estimate \eqref{blk:coeff-full-diff} and \eqref{blk:tower-limit} give
\[
 \norm{q_m(C)-\widehat U_m}
 \le2L_m\norm{C-\widehat C_m}
 \le4L_m\tau_{m+1}\le\gamma_{m+1}.
\]
In particular, $\norm{q_m(C)}\le1+\gamma_{m+1}\le2$.
Moreover,
\[
 \bigl|\langle\widehat U_m\xi,\eta\rangle_{\mathcal K}
   -\langle U_mv,w\rangle_{K_m}\bigr|
 \le\norm{\xi-v}+\norm{\eta-w}.
\]
By \eqref{blk:tower-split-tail},
\[
 \begin{aligned}
 \operatorname{Re}\langle q_m(C)\xi,\eta\rangle
 &\ge\frac{\mu_n}{2}-\sum_{k=n+1}^{m+1}\gamma_k
       -\norm{\xi-P_m\xi}-\norm{\eta-P_m\eta}\\
 &\ge\frac{\mu_n}{4}
       -\norm{\xi-P_m\xi}-\norm{\eta-P_m\eta}.
 \end{aligned}
\]
Since $P_m\to I$ strongly, choose $m\ge n$ with
\[
 \norm{\xi-P_m\xi}+\norm{\eta-P_m\eta}<\frac{\mu_n}{8}.
\]
Then $q=q_m$ satisfies
\[
 \norm{q(C)}\le2,\qquad
 \operatorname{Re}\langle q(C)\xi,\eta\rangle
 >\frac{\mu_n}{8}>0.
\]
If $0\ne\xi\in\mathcal K$, then
\[
 \overline{\{p(C)\xi:p\in\CCFHComplex[z]\}}=\mathcal K;
\]
otherwise a nonzero vector orthogonal to this subspace would contradict \eqref{blk:limiting-separation}.
Hence $\Lat(C)=\{\{0\},\mathcal K\}$.
\end{proof}

\newpage

\section{Proof of Theorem~\ref{intro:A}}\label{sec:application}

\begin{figure}[htbp]
\centering
\begin{tikzpicture}[
  box/.style={
    draw,
    line width=.5pt,
    align=center,
    inner sep=5pt,
    font=\small
  },
  arr/.style={
    -{Stealth[length=2mm]},
    line width=.55pt
  }
]

\node[box,minimum width=4.15cm,
      minimum height=2.05cm] (A) at (-4.85,0)
{
 Section~\ref{sec:transfer}\\[3pt]
 Proposition~\ref{tr:main}\\[4pt]
 $R_TA=TR_T$\\[2pt]
 $N_T=\ker R_T$
};

\node[box,minimum width=4.15cm,
      minimum height=2.05cm] (B) at (0,0)
{
 Section~\ref{seed:section}\\[3pt]
 Lemma~\ref{seed:main}\\[4pt]
 $M,F,L,B_F$\\[2pt]
 $\norm{B_F}<7$
};

\node[box,minimum width=4.5cm,
      minimum height=2.05cm] (C) at (4.85,0)
{
 Section~\ref{blk:section}\\[3pt]
 Theorem~\ref{blk:limit}\\[4pt]
 $\sigma(C)=\{0\}$\\[2pt]
 $\Lat(C)=\{\{0\},\ell^2\}$
};

\node[box,minimum width=9.5cm,
      minimum height=2.15cm] (D) at (0,-3.25)
{
 Proposition~\ref{app:concrete}\\[5pt]
 $\displaystyle
 T_*=\frac{C}{16},\qquad
 R=\sum_{k=0}^{\infty}T_*^kLB_F^k$\\[6pt]
 $N=\ker R,\qquad UQ=T_*U$
};

\node[box,minimum width=5.6cm,
      minimum height=2.1cm] (E) at (-3.65,-6.55)
{
 $M/N\simeq\ell^2$\\[4pt]
 $\sigma(Q)=\{0\}$\\[4pt]
 $[N,M]_{\mathrm{inv}}=\{N,M\}$
};

\node[box,minimum width=6.7cm,
      minimum height=2.1cm] (F) at (3.35,-6.55)
{
 $f_j=Fe_j$\\[4pt]
 $h_j=(M_zF-FT_*)e_j$\\[4pt]
 $M=[f_j:j\ge1],\quad N=[h_j:j\ge1]$
};

\node[box,minimum width=4.5cm,
      minimum height=.9cm] (G) at (0,-9.15)
{
 \textbf{Theorem~\ref{intro:A}}
};

\draw[arr] (A.south) --
  ([xshift=-3.3cm]D.north);
\draw[arr] (B.south) -- (D.north);
\draw[arr] (C.south) --
  ([xshift=3.3cm]D.north);

\draw[arr] ([xshift=-2.5cm]D.south)
  -- (E.north);
\draw[arr] ([xshift=2.5cm]D.south)
  -- (F.north);

\draw[arr] (E.south) --
  ([xshift=-1.2cm]G.north);
\draw[arr] (F.south) --
  ([xshift=1.2cm]G.north);

\end{tikzpicture}
\caption{Outline of the proof of Theorem~\ref{intro:A}.}
\label{fig:proof-theorem-A}
\end{figure}
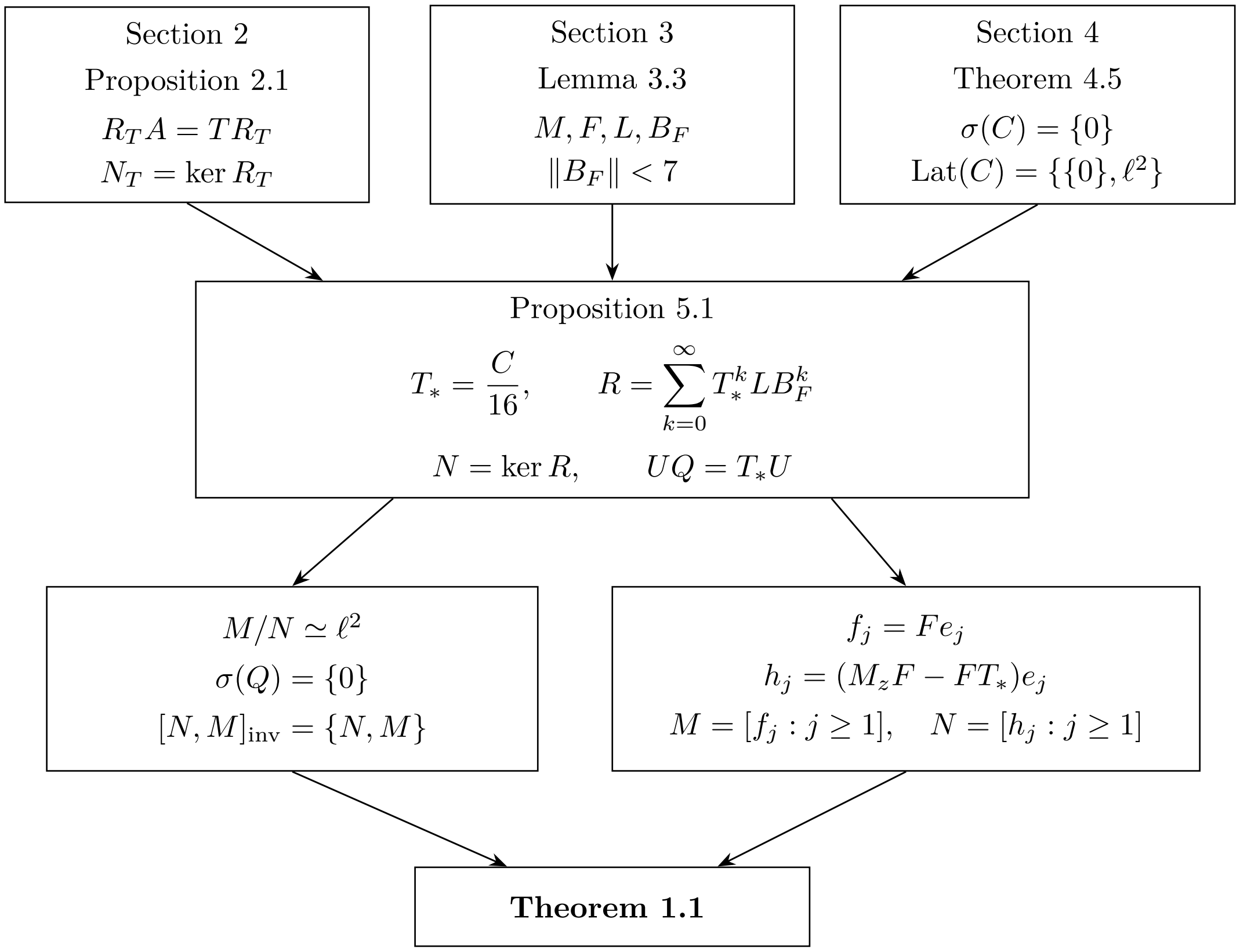

We now combine the quotient realization in Proposition~\ref{tr:main},
the Bergman-space construction in Lemma~\ref{seed:main},
and the finite-block construction in Theorem~\ref{blk:limit}
to obtain the invariant subspaces $N$ and $M$ in Theorem~\ref{intro:A}.
Figure~\ref{fig:proof-theorem-A} summarizes the proof.

\begin{proposition}\label{app:concrete}
Let $M=M_0$, and let $F,L,B_F$ be as in Lemma~\ref{seed:main}.
Let $C=\lim_{n\to\infty}\widehat C_n$ be the contraction on $\ell^2$
constructed in Subsection~\ref{blk:limiting-operator}.
Set $T_*=C/16$.
Then the following hold.

\begin{enumerate}
\item[(i)] The series
\[
 R=\sum_{k=0}^{\infty}T_*^kLB_F^k
\]
converges in operator norm, and $R:M\to\ell^2$ is a bounded surjection. Moreover,
\begin{equation}\label{app:definition}
 N=\ker R=[(M_zF-FT_*)\ell^2]_{M_z}
\end{equation}
is a nonzero proper closed invariant subspace of $M$, with $\dim(M/N)=\infty$.

\item[(ii)] Set
\[
 \mathcal Q=M\ominus N,\qquad
 Q=P_{\mathcal Q}M_z|_{\mathcal Q},\qquad
 U=R|_{\mathcal Q}.
\]
Then $U:\mathcal Q\to\ell^2$ is a bounded isomorphism, $UQ=T_*U$, and
\begin{equation}\label{app:bounds}
 \norm R\le\frac{16}{9}\sqrt{\frac{27}{8}},
 \qquad
 U^{-1}=P_{\mathcal Q}F,\qquad
 \norm U\norm{U^{-1}}\le\frac{16}{\sqrt7}.
\end{equation}

\item[(iii)] The operator $Q$ is quasinilpotent, and
\[
 [N,M]_{\mathrm{inv}}=\{N,M\}.
\]
\end{enumerate}
\end{proposition}

\begin{proof}
By Lemma~\ref{seed:main},
\[
 \norm{B_F}<7,\qquad
 \norm F\le\sqrt{\frac{24}{7}},\qquad
 \norm L\le\sqrt{\frac{27}{8}},
 \qquad M=[F\ell^2]_{M_z}.
\]
Since $\norm{T_*}\le1/16$,
\[
 \sum_{k=0}^{\infty}\norm{T_*^k}\norm{B_F^k}
 \le\sum_{k=0}^{\infty}(7/16)^k
 =\frac{16}{9}.
\]
Thus Proposition~\ref{tr:main} applies with
\[
 (\HH,\EE,A,B)=(M,\ell^2,M_z|_M,B_F),
 \qquad T=T_*.
\]
It gives the bounded surjection $R$, the kernel identity \eqref{app:definition}, and the isomorphisms
\[
 M/N\simeq\ell^2,\qquad
 U:\mathcal Q\longrightarrow\ell^2,\qquad
 UQ=T_*U,\qquad U^{-1}=P_{\mathcal Q}F.
\]
Moreover,
\[
 \begin{aligned}
 \norm R
 &\le\frac{16}{9}\norm L
 \le\frac{16}{9}\sqrt{\frac{27}{8}},\\
 \norm U\norm{U^{-1}}
 &\le\norm R\norm F
 \le\frac{16}{\sqrt7}.
 \end{aligned}
\]
By Proposition~\ref{tr:division}, $D_{T_*}:M\to N$ is an isomorphism, so $N\ne\{0\}$.
Since $M/N\simeq\ell^2$, $N$ is proper and $\dim(M/N)=\infty$.

Theorem~\ref{blk:limit} gives
\[
 \sigma(C)=\{0\},\qquad
 \Lat(C)=\{\{0\},\ell^2\}.
\]
Consequently,
\[
 \sigma(T_*)=\{0\},\qquad
 \Lat(T_*)=\{\{0\},\ell^2\}.
\]
Since $UQ=T_*U$, the operator $Q$ is quasinilpotent.
Finally, Corollary~\ref{tr:lattice} gives
\[
 [N,M]_{\mathrm{inv}}
 =\{R^{-1}(\{0\}),R^{-1}(\ell^2)\}
 =\{N,M\}.\qedhere
\]
\end{proof}

In the ordered orthonormal bases of Subsection~\ref{blk:limiting-operator},
the entries of each $C_n$ are algebraic.
Indeed, the numbers $\tau_{n+1}$ are dyadic,
and the multipliers in Lemma~\ref{blk:multipliers} are obtained from polynomials with rational coefficients.
For a finite matrix $X$ with algebraic entries, $\norm X$ is algebraic
since $\norm X^2$ is the largest eigenvalue of $X^*X$.
The assertion now follows by induction from the formulas for the coupled blocks and the changes of basis.
In these coordinates $\widehat C_n$ is the direct sum of countably many copies of $C_n$.
Since $T_*=C/16$, \eqref{blk:tower-limit} gives
\[
 \norm{T_*-\frac{\widehat C_n}{16}}
 \le\frac18\,\tau_{n+1}.
\]
Hence the finite blocks determine $T_*$ to arbitrary accuracy in operator norm.

\begin{proof}[Completion of the proof of Theorem~\ref{intro:A}]
By Proposition~\ref{app:concrete}, it remains to identify the generators of $M$ and $N$.
Let $(e_j)_{j\ge1}$ be the standard orthonormal basis of $\ell^2$.
By \eqref{seed:generators}, each $f_j=Fe_j$ is a convergent series of normalized Bergman kernels. Write
\[
 T_*e_j=\sum_{i=1}^{\infty}t_{ij}e_i.
\]
Since $F$ is bounded, the series in
\begin{equation}\label{app:generators}
 h_j=(M_zF-FT_*)e_j=zf_j-\sum_{i=1}^{\infty}t_{ij}f_i
\end{equation}
converges in $A^2(\D)$ and locally uniformly on $\D$.
It follows from \eqref{seed:generators} and \eqref{app:definition} that
\[
 M=[f_j:j\ge1],\qquad N=[h_j:j\ge1].\qedhere
\]
\end{proof}

\medskip
\noindent\emph{Polynomial separation for the Bergman compression.}
The similarity also transfers the quantitative separation estimate from $C$ to the Bergman compression $Q$.
The following proposition states the resulting bound directly in $A^2(\D)$.

\begin{proposition}\label{app:separation}
Let $\mathcal Q$, $Q$ and $U$ be as in Proposition~\ref{app:concrete}.
For unit vectors $f,g\in\mathcal Q$, put
\[
 \xi=\frac{Uf}{\norm{Uf}},\qquad
 \eta=\frac{(U^{-1})^*g}{\norm{(U^{-1})^*g}}.
\]
Let $P_k$ be the orthogonal projection of $\ell^2$ onto $K_k$
and let $\mu_n$ be as in Step~2 of Subsection~\ref{blk:limiting-operator}.
For every $n\ge1$ such that
\[
 \max\{\norm{(I-P_{n-1})\xi},\norm{(I-P_{n-1})\eta}\}<1/8,
\]
there exists $q\in z^2\CCFHComplex[z]$ satisfying
\begin{equation}\label{app:separation-bound}
 \norm{q(Q)}\le\frac{32}{\sqrt7},\qquad
 \operatorname{Re}\langle q(Q)f,g\rangle
 >\frac{\sqrt7}{128}\mu_n.
\end{equation}
For any $m\ge n$ with $\norm{(I-P_m)\xi}+\norm{(I-P_m)\eta}<\mu_n/8$,
one may choose $q$ with $\deg q\le d_m-1$, where $d_m=\dim K_m$.
Moreover,
\[
 \langle q(Q)f,g\rangle_{\mathcal Q}
 =\langle q(M_z)f,g\rangle_{A^2(\D)}.
\]
\end{proposition}

\begin{proof}
Since $P_k\to I$ strongly, admissible $n$ exist,
and for each such $n$ all sufficiently large $m$ satisfy the second condition.
Fix any such $n,m$.
The proof of Theorem~\ref{blk:limit} at level $m$ gives $p\in z^2\CCFHComplex[z]$ with
\[
 \norm{p(C)}\le2,\qquad
 \operatorname{Re}\langle p(C)\xi,\eta\rangle>\mu_n/8.
\]
There $p(z)=z^2p_{U_m}(z)$, so $\deg p\le d_m-1$ by Lemma~\ref{blk:coefficient-bound}.
Put $q(z)=p(16z)$.
Since $UQ=(C/16)U$, we have $q(Q)=U^{-1}p(C)U$.
Thus \eqref{app:bounds} gives $\norm{q(Q)}\le2\norm{U^{-1}}\norm U\le32/\sqrt7$ and
\[
\begin{aligned}
 \operatorname{Re}\langle q(Q)f,g\rangle_{\mathcal Q}
 &=\operatorname{Re}\langle p(C)Uf,(U^{-1})^*g\rangle_{\ell^2}\\
 &>\frac{\mu_n}{8}\norm{Uf}\norm{(U^{-1})^*g}
 \ge\frac{\mu_n}{8\norm{U^{-1}}\norm U}
 \ge\frac{\sqrt7}{128}\mu_n.
\end{aligned}
\]
Finally, invariance of $N$ in $M$ gives $q(Q)=P_{\mathcal Q}q(M_z)|_{\mathcal Q}$, proving the last identity.
\end{proof}

\newpage
\section{Canonical realization in a fixed upper subspace}
\label{ch:section}

Fix a nonzero closed invariant subspace $M\subseteq A^2(\D)$ and let
\[
  W=M\ominus zM
\]
be its wandering subspace.
Let $\EE$ be a complex Hilbert space of the same dimension as $W$,
and fix an isometry $J:\EE\to M$ with range $W$.

For every $T\in\BB(\EE)$ with $r(T)<1$,
we construct a closed invariant subspace $N_T\subsetneq M$
such that the operator induced by $M_z$ on $M/N_T$ is similar to $T$.
We then study the family $T\mapsto N_T$ through its graph representation and gap estimates.

The construction uses the Bergman coefficient estimates of Aleman, Richter, and Sundberg \cite{ARS}.
Related analytic models are developed in \cite{Shimorin2001,Chavan2018,BallBolotnikov2013}.

\subsection{The classical coefficient estimate}

Set
\[
  A=M_z|_M,\qquad Z=AM=zM.
\]
Then $W=M\ominus AM$.
The space $W$ is nonzero.
Since $J:\EE\to M$ is an isometry with range $W$, we have
\[
  J^*J=I_{\EE},\qquad JJ^*=P_W.
\]
Define
\begin{equation}\label{ch:left-inverse}
  B=(A^*A)^{-1}A^*.
\end{equation}

Since $\norm{Af}\ge2^{-1/2}\norm f$ for $f\in M$,
$A^*A$ is invertible, $Z$ is closed, and $\norm B\le\sqrt2$.
As $AB=P_Z$,
\begin{equation}\label{ch:identities}
 BA=I_M,\quad AB+JJ^*=I_M,\quad BJ=0,\quad J^*A=0,\quad J^*J=I_{\EE}.
\end{equation}

\begin{lemma}\label{ch:ars}
With the notation above, $M=\gen{W}{A}$, and $I-\lambda B$ is invertible for every $\lambda\in\D$.
For $f\in M$, the analytic function
\[
 \mathcal A_f(\lambda)=J^*(I-\lambda B)^{-1}f,
 \qquad \lambda\in\D,
\]
satisfies
\begin{equation}\label{ch:ars-integral}
 \int_{\D}\norm{\mathcal A_f(\lambda)}_{\EE}^2\,\frac{dA(\lambda)}\pi
 \le\norm{f}_M^2.
\end{equation}
In particular, $r(B)\le1$ and
\begin{equation}\label{ch:coefficients}
 \sum_{k=0}^{\infty}\frac{\norm{J^*B^kf}_{\EE}^2}{k+1}\le\norm{f}_M^2.
\end{equation}
\end{lemma}

\begin{proof}
By \cite[Theorem~3.5]{ARS}, we have $M=\gen{W}{A}$.
For each $\lambda\in\D$, \cite[Lemma~3.1]{ARS} gives the direct sum decomposition
\[
  M=W\dotplus(A-\lambda I)M.
\]
Let $Q_\lambda$ denote the projection onto $W$ along $(A-\lambda I)M$.
Since $BA=I_M$ and $B|_W=0$, we have
\[
  (I-\lambda B)(w+Ah)=w+(A-\lambda I)h
  \qquad(w\in W,\ h\in M).
\]
As $M=W\oplus AM$ and $A-\lambda I$ is injective,
the two decompositions show that $I-\lambda B$ is invertible and that
\[
  Q_\lambda=P_W(I-\lambda B)^{-1},
\]
as in \cite[(3.8)]{ARS}.

Since $JJ^*=P_W$, it follows that
\[
  Q_\lambda f
  =JJ^*(I-\lambda B)^{-1}f
  =J\mathcal A_f(\lambda).
\]
As $J$ is an isometry, we obtain
\[
  \norm{\mathcal A_f(\lambda)}_{\EE}
  =\norm{Q_\lambda f}_M.
\]
The estimate
\[
  \int_{\D}\norm{Q_\lambda f}_M^2
  \,\frac{dA(\lambda)}{\pi}
  \le\norm f^2
\]
follows from \cite[Theorem~3.5]{ARS} (see also \cite[proof of Proposition~4.9]{ARS}).
This proves \eqref{ch:ars-integral}.

The invertibility of $I-\lambda B$ for $\lambda\in\D$ gives $r(B)\le1$, so
\[
 \mathcal A_f(\lambda)=\sum_{k=0}^{\infty}\lambda^kJ^*B^kf
 \qquad(\lambda\in\D).
\]
For each $0<r<1$, we apply Parseval's identity to the function $\theta\mapsto\mathcal A_f(re^{i\theta})$.
Integrating with respect to $2r\,dr$ over $(0,1)$ and using \eqref{ch:ars-integral}, we obtain
\[
 \sum_{k=0}^{\infty}\frac{\norm{J^*B^kf}_{\EE}^2}{k+1}
 =\int_{\D}\norm{\mathcal A_f(\lambda)}_{\EE}^2
   \frac{dA(\lambda)}\pi
 \le\norm{f}_M^2,
\]
which proves \eqref{ch:coefficients}.
\end{proof}

For the orthogonal choice $F=J$, $L=J^*$,
Proposition~\ref{tr:finite-division} and \eqref{ch:coefficients} give, for every integer $d\ge1$,
\begin{equation}\label{ch:finite-division-bounds}
 \norm{\mathcal J_d}\le\sqrt d,\qquad
 \norm{\mathcal J_d^{-1}}\le\sqrt d.
\end{equation}
Indeed, for $f\in M$,
\[
 \norm{\mathcal J_d(f+A^dM)}_{\EE^d}^2
 =\sum_{k=0}^{d-1}\norm{J^*B^kf}_{\EE}^2\le d\norm{f}_M^2.
\]
Taking the infimum over representatives gives the first bound.
For $u=(u_0,\ldots,u_{d-1})\in\EE^d$,
\[
 \norm{\mathcal J_d^{-1}u}_{M/A^dM}
 \le\norm{\sum_{k=0}^{d-1}A^kJu_k}_M
 \le\sqrt d\,\norm{u}_{\EE^d},
\]
since $A$ is a contraction and $J$ is isometric.

\subsection{Graph representation and canonical realization}
The geometric formula used here is classical; see \cite[Corollary 3.4(i)]{KMM2003}.
We include its short operator calculation to keep track of the metric entering our estimates.

\begin{lemma}\label{ch:graph-gap}
Let $M\subseteq A^2(\D)$ be a nonzero closed invariant subspace, and set $W=M\ominus zM$ and $Z=zM$.
For a closed subspace $N\subseteq M$, the following are equivalent:
\begin{enumerate}
\item[(i)] $N$ is the graph of a bounded operator $\Gamma:Z\to W$.
\item[(ii)] $\gap(N,Z)<1$.
\end{enumerate}
In this case,
\begin{equation}\label{ch:gap-formula}
\gap(N,Z)=\frac{\norm\Gamma}{\sqrt{1+\norm\Gamma^2}}.
\end{equation}
For any two closed subspaces $X,Y\subseteq M$,
\begin{equation}\label{ch:directed-gap}
\gap(X,Y)=
\max\{\norm{(I-P_X)P_Y},\norm{(I-P_Y)P_X}\}.
\end{equation}
\end{lemma}

\begin{proof}
Suppose $d=\gap(N,Z)<1$.
Then
\[
 \norm{P_Zn}^2\ge(1-d^2)\norm n^2
 \quad(n\in N),\qquad
 \norm{I_Z-P_ZP_N|_Z}\le d<1.
\]
Thus $P_Z|_N$ is injective with closed range, while $P_ZP_N|_Z$ is invertible.
Hence $P_Z|_N:N\to Z$ is a bounded isomorphism, and
\[
 N=\{x+\Gamma x:x\in Z\},\qquad
 \Gamma=P_W(P_Z|_N)^{-1}.
\]

Conversely, suppose $N$ is the graph of $\Gamma$, and put $G=(I_Z+\Gamma^*\Gamma)^{-1}$.
Relative to $W\oplus Z$,
\[
 P_N=
 \begin{pmatrix}
 \Gamma G\Gamma^*&\Gamma G\\
 G\Gamma^*&G
 \end{pmatrix},
 \qquad
 (P_N-P_Z)^2=
 \begin{pmatrix}
 \Gamma G\Gamma^*&0\\
 0&I_Z-G
 \end{pmatrix}.
\]
Both diagonal blocks have norm $\norm{\Gamma}^2/(1+\norm{\Gamma}^2)$, proving \eqref{ch:gap-formula}.

Finally, for closed subspaces $X,Y\subseteq M$,
\[
 (P_X-P_Y)^2
 =P_X(I-P_Y)P_X+(I-P_X)P_Y(I-P_X).
\]
The two terms act on orthogonal subspaces, so
\[
 \norm{P_X-P_Y}^2
 =\max\left\{
 \norm{(I-P_Y)P_X}^2,
 \norm{(I-P_X)P_Y}^2
 \right\},
\]
which proves \eqref{ch:directed-gap}.
\end{proof}

We now apply this graph description to the quotient maps.
Retain $A=M_z|_M$, $W=M\ominus zM$, $Z=zM$,
the isometry $J:\EE\to M$ with range $W$,
and the left inverse $B$ in \eqref{ch:left-inverse}. Set
\[
 \Omega=\{T\in\BB(\EE):r(T)<1\}.
\]
For $T\in\Omega$, define
\begin{equation}\label{ch:realization}
 R_T=\sum_{k=0}^{\infty}T^kJ^*B^k,\qquad
 N_T=\ker R_T,\qquad H_T=AJ-JT.
\end{equation}
To compare this notation with the introduction, put $S=JTJ^*|_W\in\BB(W)$.
For $w=Ju$ with $u\in\EE$ we have
\[
 zw-Sw=(AJ-JT)u=H_Tu.
\]
Recall that for $\Gamma\in\BB(Z,W)$, the graph of $\Gamma$ is the closed subspace of $M=Z\oplus W$ defined by
\[
 \operatorname{graph}\Gamma
 =\{x+\Gamma x:x\in Z\}.
\]

\begin{theorem}\label{ch:chart}
For each $T\in\Omega$, the following hold.
\begin{enumerate}
\item[(i)] The operator $R_T:M\to\EE$ is bounded and onto, and
\begin{equation}\label{ch:normalized}
 R_TJ=I,\qquad R_TA=TR_T,\qquad
 R_T=J^*+TR_TB,\qquad N_T=\gen{H_T\EE}{A}.
\end{equation}
The quotient operator on $M/N_T$ is similar to $T$
via the bounded isomorphism $M/N_T\to\EE$, $f+N_T\mapsto R_Tf$.
Moreover,
\begin{equation}\label{ch:graph}
 N_T=\operatorname{graph}\Gamma_T,\qquad
 \Gamma_T=-JR_T|_Z=-JTR_TB|_Z.
\end{equation}

\item[(ii)] The operator $T$ is uniquely determined by $N_T$:
\begin{equation}\label{ch:inverse}
 T=-J^*\Gamma_TAJ.
\end{equation}
The map $T\mapsto N_T$ is injective, with image
\[
 \{N_T:T\in\Omega\}
 =\{\operatorname{graph}\Gamma:
 \Gamma\in\BB(Z,W),\ \operatorname{graph}\Gamma\in\Lat(A)\}.
\]

\item[(iii)] With the operator norm on $\Omega$ and the gap metric on $\Lat(A)$,
the map $T\mapsto N_T$ is a homeomorphism from $\Omega$ onto
\[
 \{N\in\Lat(A):\gap(N,Z)<1\}.
\]
The map $T\mapsto\Gamma_T$ is analytic on $\Omega$.
\end{enumerate}
\end{theorem}

\begin{proof}
\noindent \textbf{(i)} Since $r(T)<1$ and $r(B)\le1$, the spectral-radius formula gives
\[
 \lim_{k\to\infty}
 \bigl(\norm{T^k}\norm{B^k}\bigr)^{1/k}
 =r(T)r(B)<1.
\]
Thus \eqref{tr:summability} holds.
Applying Proposition~\ref{tr:main} with $F=J$ and $L=J^*$,
and using the identity $M=\gen{W}{A}$ from Lemma~\ref{ch:ars},
we obtain \eqref{ch:normalized}.
In particular, $R_T:M\to\EE$ is bounded and onto.
By Proposition~\ref{tr:main}(ii), the map
\[
 M/N_T\longrightarrow\EE,\qquad
 f+N_T\longmapsto R_Tf,
\]
is a bounded isomorphism under which the quotient operator on $M/N_T$ is similar to $T$.

We next prove \eqref{ch:graph}.
Since $M=W\oplus Z$ and $R_TJ=I$, we have
\[
 R_T(w+x)=J^*w+R_Tx,
 \qquad w\in W,\quad x\in Z.
\]
Hence
\[
 w+x\in N_T
 \iff J^*w=-R_Tx
 \iff w=-JR_Tx.
\]
It follows that
\[
 N_T=\{x+\Gamma_Tx:x\in Z\},
 \qquad \Gamma_T=-JR_T|_Z.
\]
Since $J^*|_Z=0$, the identity $R_T=J^*+TR_TB$ gives
\[
 R_T|_Z=TR_TB|_Z.
\]
Thus $\Gamma_T=-JTR_TB|_Z$, proving \eqref{ch:graph}.

\medskip
\noindent \textbf{(ii)} Since $AJ\EE\subseteq Z$,
we obtain from \eqref{ch:graph} and \eqref{ch:normalized} that
\[
 -J^*\Gamma_TAJ
 =R_TAJ
 =TR_TJ
 =T.
\]
This proves \eqref{ch:inverse}.
Since $N_T$ uniquely determines $\Gamma_T$, the map $T\mapsto N_T$ is injective.
By (i), each $N_T$ is an $A$-invariant graph over $Z$.

Conversely, let
\[
 N=\operatorname{graph}\Gamma\in\Lat(A),
 \qquad \Gamma\in\BB(Z,W).
\]
Define
\[
 R_N(w+x)=J^*(w-\Gamma x),
 \qquad w\in W,\quad x\in Z,
\]
and set
\[
 T_N=-J^*\Gamma AJ.
\]
Then
\[
 R_NJ=I,\qquad \ker R_N=N,\qquad
 R_NAJ=T_N.
\]
For $f=w+x\in M$, we have
\[
 f-JR_Nf=x+\Gamma x\in N.
\]
Since $AN\subseteq N=\ker R_N$, it follows that
\[
 R_NA(f-JR_Nf)=0.
\]
Consequently,
\[
 R_NAf=R_NAJR_Nf=T_NR_Nf,
\]
and hence $R_NA=T_NR_N$.

We now show that $T_N\in\Omega$.
Since $R_NJ=I$ and $\ker R_N=N$, the restriction
$U=R_N|_{M\ominus N}:M\ominus N\to\EE$ is a bounded isomorphism.
Set $Q_N=(I_M-P_N)A|_{M\ominus N}$.
Since $R_NP_N=0$, we have
\[
 UQ_N=R_NA|_{M\ominus N}=T_NU.
\]
Moreover, $P_ZA=A$, so $Q_N=(P_Z-P_N)A|_{M\ominus N}$.
As $\norm A\le1$, Lemma~\ref{ch:graph-gap} gives
\[
 r(T_N)=r(Q_N)\le\norm{Q_N}\le\norm{P_Z-P_N}\norm A\le\gap(N,Z)<1.
\]

Using $I=JJ^*+AB$, we obtain
\[
 R_N
 =R_NJJ^*+R_NAB
 =J^*+T_NR_NB.
\]
Iterating this identity gives
\[
 R_N=\sum_{k=0}^{m-1}T_N^kJ^*B^k
       +T_N^mR_NB^m.
\]
Since $r(T_N)<1$ and $r(B)\le1$, we have
\[
 \norm{T_N^mR_NB^m}
 \le\norm{R_N}\norm{T_N^m}\norm{B^m}
 \longrightarrow0
 \qquad(m\to\infty).
\]
Therefore,
\[
 R_N=\sum_{k=0}^{\infty}T_N^kJ^*B^k=R_{T_N},
\]
and
\[
 N=\ker R_N=\ker R_{T_N}=N_{T_N}.
\]
This proves the characterization of the image of $T\mapsto N_T$.

\medskip
\noindent \textbf{(iii)} By Lemma~\ref{ch:graph-gap},
every closed subspace $N$ satisfying $\gap(N,Z)<1$
is the graph of a unique operator $\Gamma\in\BB(Z,W)$, given by
\[
 \Gamma=(P_WP_N|_Z)(P_ZP_N|_Z)^{-1}.
\]
Thus $\Gamma$ depends continuously on $N$ in the gap metric.
Consequently, the map
\[
 N\longmapsto T_N=-J^*\Gamma AJ
\]
is continuous on
\[
 \{N\in\Lat(A):\gap(N,Z)<1\}.
\]
By (ii) and Lemma~\ref{ch:graph-gap}, this set is precisely the image of $T\mapsto N_T$.
By \eqref{ch:inverse}, the map $N\mapsto T_N$ is its continuous inverse.

The block matrix for $P_N$ in the proof of Lemma~\ref{ch:graph-gap}
shows that $P_{N_T}$ depends continuously on $\Gamma_T$ in the operator norm.
Thus, to prove continuity in the gap metric, it suffices to show that $T\mapsto\Gamma_T$ is analytic on $\Omega$.
By the spectral-radius formula, the set
\[
 \Omega=\bigcup_{m\ge1}
 \{T\in\BB(\EE):\norm{T^m}<1\}
\]
is open.
%
%
Fix $T_0\in\Omega$ and choose $r(T_0)<q<1$.
By the spectral-radius formula and continuity of $T\mapsto T^m$,
there exist $m\ge1$ and a bounded neighborhood $\mathcal U$ of $T_0$ such that
\[
 \sup_{T\in\mathcal U}\norm{T^m}<q^m.
\]
Writing $k=am+b$, with $0\le b<m$, we obtain
\[
 \norm{T^k}
 \le\norm{T^m}^a\norm{T^b}
 \le Cq^k
 \qquad(T\in\mathcal U,\ k\ge0)
\]
for some $C>0$.
Choose $r(B)<u<1/q$.
Again by the spectral-radius formula, there exists $C'>0$ such that
\[
 \norm{B^k}\le C'u^k,\qquad k\ge0.
\]
Hence
\[
 \norm{T^kJ^*B^k}\le CC'(qu)^k
 \qquad(T\in\mathcal U,\ k\ge0).
\]
Since $qu<1$, the series
\[
 R_T=\sum_{k=0}^{\infty}T^kJ^*B^k
\]
converges uniformly in operator norm on $\mathcal U$.
Each summand is a holomorphic operator-valued polynomial in $T$.
Thus $T\mapsto R_T$ is analytic on $\Omega$, and so is
\[
 T\longmapsto\Gamma_T=-JR_T|_Z.
\]
\end{proof}

\subsection{Quantitative estimates for the canonical family}

We now estimate the norm of $R_T$
and the gap distance between the invariant subspaces associated with two different operators.

\begin{proposition}\label{ch:bounds}
Let $M$ be a nonzero closed invariant subspace of $A^2(\D)$, and set
\[
 A=M_z|_M,\qquad Z=zM,\qquad W=M\ominus zM,
 \qquad B=(A^*A)^{-1}A^*.
\]
Let $J:\EE\to M$ be an isometry with range $W$.
For each $T\in\BB(\EE)$ with $r(T)<1$, recall that
\[
 R_T=\sum_{k=0}^{\infty}T^kJ^*B^k,
 \qquad N_T=\ker R_T.
\]
Then the following hold.

\begin{enumerate}

\item[(i)] For every $T\in\BB(\EE)$ with $r(T)<1$,
\begin{equation}\label{ch:R-bound}
 \norm{R_T}
 \le\left(\sum_{k=0}^{\infty}
 (k+1)\norm{T^k}^2\right)^{1/2}.
\end{equation}

\item[(ii)] If $\norm T=t<1$, then
\begin{equation}\label{ch:base-bound}
 \norm{R_T}\le(1-t^2)^{-1},\qquad
 \gap(N_T,Z)
 =\sqrt{1-\norm{R_T}^{-2}}
 \le t\sqrt{2-t^2}.
\end{equation}

\item[(iii)] Let $0<\rho<1$ and let $S,T\in\BB(\EE)$ satisfy $\norm S,\norm T\le\rho$. Then
\begin{equation}\label{ch:bilipschitz}
 \begin{split}
  \norm{R_S-R_T}
  &\le K_\rho\norm{S-T},\\
  c_\rho\norm{S-T}
  &\le\gap(N_S,N_T)
  \le K_\rho\norm{S-T},
 \end{split}
\end{equation}
where
\[
 c_\rho=\frac{1-\rho^2}{\sqrt{1+\rho^2}},
 \qquad
 K_\rho=\frac{\sqrt{2+4\rho^2}}{(1-\rho^2)^2}.
\]

\end{enumerate}
\end{proposition}

\begin{proof}
\noindent \textbf{(i)} Let $T\in\BB(\EE)$ satisfy $r(T)<1$.
For every $f\in M$, the Cauchy--Schwarz inequality and \eqref{ch:coefficients} give
\[
 \begin{aligned}
 \norm{R_Tf}
 &\le\sum_{k=0}^{\infty}
       \norm{T^k}\norm{J^*B^kf}\\
 &\le
 \left(\sum_{k=0}^{\infty}
       (k+1)\norm{T^k}^2\right)^{1/2}
 \left(\sum_{k=0}^{\infty}
       \frac{\norm{J^*B^kf}^2}{k+1}\right)^{1/2}\\
 &\le
 \left(\sum_{k=0}^{\infty}
       (k+1)\norm{T^k}^2\right)^{1/2}\norm f.
 \end{aligned}
\]
Taking the supremum over all unit vectors $f\in M$ proves \eqref{ch:R-bound}.

\medskip
\noindent \textbf{(ii)} Suppose that $\norm T=t<1$.
Since $\norm{T^k}\le t^k$ and
\[
 \sum_{k=0}^{\infty}(k+1)t^{2k}
 =\frac{1}{(1-t^2)^2},
\]
it follows from (i) that
\[
 \norm{R_T}\le\frac{1}{1-t^2}.
\]

By Theorem~\ref{ch:chart}(i),
\[
 N_T=\operatorname{graph}\Gamma_T,
 \qquad \Gamma_T=-JR_T|_Z.
\]
Since $M=W\oplus Z$ and $R_T|_W=J^*|_W$, we have
$$
 R_TR_T^*
 =(R_T|_W)(R_T|_W)^*
   +(R_T|_Z)(R_T|_Z)^*
 =I_{\EE}+(R_T|_Z)(R_T|_Z)^*.
$$
As $J$ is an isometry, it follows that
\[
 \norm{R_T}^2
 =1+\norm{R_T|_Z}^2
 =1+\norm{\Gamma_T}^2.
\]
Hence, by \eqref{ch:gap-formula},
$$
 \gap(N_T,Z)
 =\frac{\norm{\Gamma_T}}
         {\sqrt{1+\norm{\Gamma_T}^2}}
 =\sqrt{1-\norm{R_T}^{-2}}
 \le\sqrt{1-(1-t^2)^2}
 =t\sqrt{2-t^2}.
 $$
This proves \eqref{ch:base-bound}.

\medskip
\noindent \textbf{(iii)} Let $0<\rho<1$ and suppose that $S,T\in\BB(\EE)$ satisfy $\norm S,\norm T\le\rho$.
For every $k\ge1$, the identity
\[
 S^k-T^k
 =\sum_{j=0}^{k-1}S^j(S-T)T^{k-1-j}
\]
gives
\[
 \norm{S^k-T^k}
 \le k\rho^{k-1}\norm{S-T}.
\]
Since
\[
 R_S-R_T
 =\sum_{k=1}^{\infty}(S^k-T^k)J^*B^k,
\]
the same argument as in (i) yields
$$
 \norm{R_S-R_T}
 \le
 \left(\sum_{k=1}^{\infty}
       (k+1)\norm{S^k-T^k}^2\right)^{1/2}
 \le
 \left(\sum_{k=1}^{\infty}
       (k+1)k^2\rho^{2k-2}\right)^{1/2}
       \norm{S-T}.
$$
Differentiating the geometric series gives
\[
 \sum_{k=1}^{\infty}(k+1)k^2s^{k-1}
 =\frac{2+4s}{(1-s)^4},
 \qquad 0\le s<1.
\]
Taking $s=\rho^2$, we obtain
\[
 \norm{R_S-R_T}
 \le\frac{\sqrt{2+4\rho^2}}{(1-\rho^2)^2}
       \norm{S-T}
 =K_\rho\norm{S-T}.
\]

We next estimate $\gap(N_S,N_T)$ from above.
For $f\in N_T$, the identity $R_SJ=I$ gives
\[
 R_S(f-JR_Sf)=0.
\]
Thus $f-JR_Sf\in N_S$.
Since $R_Tf=0$ and $J$ is an isometry, we have
$$
 \operatorname{dist}(f,N_S)
 \le\norm{JR_Sf}
 =\norm{(R_S-R_T)f}
 \le\norm{R_S-R_T}\norm f.
$$
Interchanging $S$ and $T$ and applying \eqref{ch:directed-gap}, we obtain
\[
 \gap(N_S,N_T)
 \le\norm{R_S-R_T}
 \le K_\rho\norm{S-T}.
\]

It remains to prove the lower bound.
Recall that
\[
 H_T=AJ-JT.
\]
By \eqref{ch:normalized},
\[
 R_SH_T
 =R_SAJ-R_SJT
 =SR_SJ-T
 =S-T,
\]
and similarly $R_TH_T=0$. Hence
\[
 H_T\EE\subseteq N_T.
\]
Since $AJ\EE\subseteq Z$, $JT\EE\subseteq W$ and $Z\perp W$, we have
$$
 \norm{H_Tu}^2
 =\norm{AJu}^2+\norm{JTu}^2
 \le(1+\rho^2)\norm u^2,
 \qquad u\in\EE.
 $$
Moreover, by (ii),
\[
 \norm{R_S}
 \le\frac{1}{1-\norm S^2}
 \le\frac{1}{1-\rho^2}.
\]
Since $R_S$ vanishes on $N_S$ and $H_Tu\in N_T$, it follows that
\[
 \begin{aligned}
 \norm{(S-T)u}
 &=\norm{R_SH_Tu}\\
 &\le\norm{R_S}
       \operatorname{dist}(H_Tu,N_S)\\
 &\le\norm{R_S}\gap(N_S,N_T)\norm{H_Tu}\\
 &\le\frac{\sqrt{1+\rho^2}}{1-\rho^2}
       \gap(N_S,N_T)\norm u.
 \end{aligned}
\]
Taking the supremum over all unit vectors $u\in\EE$ gives
\[
 c_\rho\norm{S-T}
 =\frac{1-\rho^2}{\sqrt{1+\rho^2}}\norm{S-T}
 \le\gap(N_S,N_T).
\]
This completes the proof of \eqref{ch:bilipschitz}.
\end{proof}

\subsection{Canonical coordinates for the explicit construction}

The pair $N\subsetneq M$ of Proposition~\ref{app:concrete} was constructed using the complement $F\ell^2$ of $zM$.
To compare that construction with the orthogonal one,
write $R^F_{T_*}$ for the map $R$ in Proposition~\ref{app:concrete}
and $R^J_T$ for the map $R_T$ in \eqref{ch:realization}.

\begin{proposition}\label{fib:normalize}
Let $M=M_0$, $F$, $L$ and $T_*=C/16$ be as in Proposition~\ref{app:concrete}, and put $N=\ker R^F_{T_*}$.
For every isometry $J:\EE\to M$ with range $W=M\ominus zM$,
the map $V=R^F_{T_*}J:\EE\to\ell^2$ is a bounded isomorphism.
With $\widetilde T=V^{-1}T_*V$, we have
\[
 r(\widetilde T)=0,\qquad
 R^J_{\widetilde T}=V^{-1}R^F_{T_*},\qquad
 N_{\widetilde T}=\ker R^J_{\widetilde T}=N.
\]
\end{proposition}
\begin{proof}
Let $A=M_z|_M$ and $B=(A^*A)^{-1}A^*$ as in \eqref{ch:left-inverse}.
Set $F_0=P_WF$.
Since $M=F\ell^2\dotplus zM$, the map $F_0:\ell^2\to W$ is an isomorphism with inverse $L|_W$.
Using $P_W=I_M-AB$ and $R^F_{T_*}A=T_*R^F_{T_*}$, we obtain
\[
 R^F_{T_*}F_0=R^F_{T_*}F-R^F_{T_*}ABF=I-T_*R^F_{T_*}BF.
\]
The bounds in \eqref{seed:FL-bounds} and \eqref{app:bounds}, together with $\norm B\le\sqrt2$, give
\[
 \norm{T_*R^F_{T_*}BF}
 \le\frac1{16}\frac{16}{9}\sqrt{\frac{27}{8}}
       \sqrt2\sqrt{\frac{24}{7}}
 =\sqrt{\frac27}<1.
\]
Thus $R^F_{T_*}F_0$ and $V=R^F_{T_*}F_0(F_0^{-1}J)$ are invertible.
Put $\widetilde R=V^{-1}R^F_{T_*}$.
Then $\widetilde RJ=I_{\EE}$ and $\widetilde RA=\widetilde T\widetilde R$.
Since $I_M=JJ^*+AB$,
\[
 \widetilde R=J^*+\widetilde T\widetilde RB.
\]
As $r(\widetilde T)=r(T_*)=0$ and $r(B)\le1$, iteration gives
\[
 \widetilde R=\sum_{k=0}^\infty\widetilde T^kJ^*B^k=R^J_{\widetilde T}.
\]
The equality of the kernels follows from the invertibility of $V$.
\end{proof}

\newpage
\section{Quotient realizations and local deformations in a fixed upper subspace}
\label{ch:deformation-section}

The canonical construction gives coordinates for a particular family of quotients.
We now perturb an arbitrary quotient whose spectral radius is less than one,
while keeping its upper subspace fixed.

\begin{theorem}\label{ch:local-deformation}
Let $M\subseteq A^2(\D)$ be a nonzero closed invariant subspace,
and let $N\subsetneq M$ be a closed invariant subspace.
Set
\[
 A=M_z|_M,\qquad W=M\ominus zM,\qquad
 B=(A^*A)^{-1}A^*.
\]
Let $q:M\to M/N$ be the quotient map, and let $Q\in\BB(M/N)$ be determined by $Qq=qA$.
Assume $r(Q)<1$.

For $S\in\BB(M/N)$ with $r(S)<1$, define
\begin{equation}\label{ch:local-series}
 \mathcal R_S=\sum_{k=0}^{\infty}S^kqP_WB^k,\qquad
 \mathcal N(S)=\ker\mathcal R_S,\qquad
 \delta_S=\norm{\mathcal R_S-q}.
\end{equation}
Then the following hold.

\begin{enumerate}
\item[(i)] The series converges in operator norm, and $S\mapsto\mathcal R_S$ is analytic. Moreover,
\[
 \mathcal R_Q=q,\qquad
 \mathcal R_SA=S\mathcal R_S.
\]
In particular, $\mathcal N(S)$ is a closed invariant subspace of $M$.

\item[(ii)] If $\delta_S<1$, then $\mathcal R_S:M\to M/N$ is onto.
The induced map
\[
 U_S:M/\mathcal N(S)\longrightarrow M/N,\qquad
 U_S(f+\mathcal N(S))=\mathcal R_Sf
\]
is a bounded isomorphism satisfying
\begin{equation}\label{ch:local-gap}
 \gap(\mathcal N(S),N)\le\delta_S,\qquad
 \norm{U_S}\norm{U_S^{-1}}
 \le\frac{1+\delta_S}{1-\delta_S}.
\end{equation}
In particular, the quotient operator on $M/\mathcal N(S)$ is similar to $S$.

With $q^*:M/N\to M$ denoting the adjoint of $q$, an isometry onto $M\ominus N$, we have
\begin{equation}\label{ch:local-graph}
 \mathcal N(S)=
 \left\{
 n-q^*(\mathcal R_Sq^*)^{-1}\mathcal R_Sn:
 n\in N
 \right\}.
\end{equation}

\item[(iii)] Let $0<\rho<1$.
If $\norm S,\norm Q\le\rho$, then
\begin{equation}\label{ch:local-Lipschitz}
 \delta_S
 \le K_\rho\norm{q|_W}\norm{S-Q}
 \le K_\rho\norm{S-Q},
\end{equation}
where $K_\rho$ is defined in Proposition~\ref{ch:bounds}.
\end{enumerate}
\end{theorem}

\begin{proof}
\noindent \textbf{(i)} Since $r(B)\le1$ and $r(S)<1$,
the series \eqref{ch:local-series} converges absolutely in operator norm.
The locally uniform power estimates used in the proof of Theorem~\ref{ch:chart} also give analyticity.

The identities $I=P_W+AB$ and $Qq=qA$ yield
\[
 q=qP_W+QqB
   =\sum_{k=0}^{m-1}Q^kqP_WB^k+Q^mqB^m.
\]
Since
\[
 \norm{Q^mqB^m}
 \le\norm q\norm{Q^m}\norm{B^m}
 \longrightarrow0,
\]
we obtain $\mathcal R_Q=q$.
Also, $P_WA=0$ and $B^kA=B^{k-1}$ for $k\ge1$ give
\[
 \mathcal R_SA
 =\sum_{k=1}^{\infty}S^kqP_WB^{k-1}
 =S\mathcal R_S.
\]
Hence $\ker\mathcal R_S$ is closed and $A$-invariant.

\medskip
\noindent \textbf{(ii)} Suppose $\delta_S<1$.
Since $qq^*=I_{M/N}$,
\[
 \norm{\mathcal R_Sq^*-I_{M/N}}\le\delta_S<1.
\]
Thus $V_S=\mathcal R_Sq^*$ is invertible, with
\[
 \norm{V_S^{-1}}\le\frac1{1-\delta_S},
 \qquad
 \mathcal R_S(q^*V_S^{-1})=I_{M/N}.
\]
In particular, $\mathcal R_S$ is onto.
The induced isomorphism $U_S$ satisfies
\[
 \norm{U_S}\le\norm{\mathcal R_S}\le1+\delta_S,
 \qquad
 \norm{U_S^{-1}}\le\frac1{1-\delta_S}.
\]
The identity $\mathcal R_SA=S\mathcal R_S$ gives the asserted similarity.

For $f=n+q^*x$, where $n\in N$ and $x\in M/N$,
\[
 \mathcal R_Sf=0
 \iff x=-V_S^{-1}\mathcal R_Sn,
\]
proving \eqref{ch:local-graph}.
Thus $\mathcal N(S)$ is a bounded graph over $N$.
For $f\in\mathcal N(S)$,
\[
 \operatorname{dist}(f,N)
 =\norm{qf}
 =\norm{(q-\mathcal R_S)f}
 \le\delta_S\norm f.
\]
The two directed gaps between a closed subspace and a bounded graph over it coincide. Hence
\[
 \gap(\mathcal N(S),N)\le\delta_S.
\]

\medskip
\noindent \textbf{(iii)} Let $0<\rho<1$ and suppose $\norm S,\norm Q\le\rho$.
As in Section~\ref{ch:section}, fix an isometry $J:\EE\to M$ with range $W$.
Since $P_W=JJ^*$,
\[
 \mathcal R_S-q
 =\sum_{k=1}^{\infty}(S^k-Q^k)qJJ^*B^k.
\]
For $k\ge1$,
\[
 \norm{S^k-Q^k}
 \le k\rho^{k-1}\norm{S-Q}.
\]
By \eqref{ch:coefficients} and the Cauchy--Schwarz inequality,
\[
 \norm{\mathcal R_S-q}
 \le\norm{qJ}
 \left(\sum_{k=1}^{\infty}
 (k+1)k^2\rho^{2k-2}\right)^{1/2}
 \norm{S-Q}
 =K_\rho\norm{q|_W}\norm{S-Q}.
\]
Since $\norm q=1$, this proves \eqref{ch:local-Lipschitz}.
\end{proof}

Unlike the canonical family in Theorem~\ref{ch:chart},
the map $S\mapsto\mathcal N(S)$ need not be injective.
Indeed, let $V\in\BB(M/N)$ be invertible with $Vq|_W=q|_W$.
For every $S$ with $r(S)<1$, we have $r(VSV^{-1})=r(S)$.
Since $V^{-1}qP_W=qP_W$, \eqref{ch:local-series} gives
\[
 \mathcal R_{VSV^{-1}}=V\mathcal R_S,\qquad
 \mathcal N(VSV^{-1})=\mathcal N(S).
\]
For example, take $M=A^2(\D)$ and $N=z^2M$.
In the orthonormal basis $u=q(1)$, $v=\sqrt2\,q(z)$ of $M/N$, we have $Qu=v/\sqrt2$ and $Qv=0$.
For $0<t<1$, let $Vu=u$ and $Vv=(1+t)v$.
Then $Vq|_W=q|_W$ and $S=VQV^{-1}=(1+t)Q\ne Q$.
We have $\delta_S=\norm{(V-I)q}=t$ and $\mathcal N(S)=\mathcal N(Q)=N$.

Theorem~\ref{ch:local-deformation} also applies to maximal invariant subspaces outside the canonical family.
Suppose that $\dim W=\infty$ and write $\EE=\EE_1\oplus\EE_0$,
where $\dim\EE_1=\infty$ and $\EE_0\ne\{0\}$.
Identify $\EE_1$ unitarily with $\ell^2$.
Set $T=(C/16)\oplus0$, where $C$ is the operator of Theorem~\ref{blk:limit}.

 Let $R_T$ be the canonical map in \eqref{ch:realization}.
Since $R_T$ is onto and $R_TA=TR_T$, the map $P_{\EE_1}R_T$ induces a bounded isomorphism
\[
 M/R_T^{-1}(\EE_0)\longrightarrow\EE_1
\]
that intertwines the quotient operator with $C/16$.
By Theorem~\ref{blk:limit}, $C/16$ is quasinilpotent and has no nontrivial closed invariant subspaces.
Hence $R_T^{-1}(\EE_0)$ is a maximal invariant subspace of infinite codimension in $M$,
and Theorem~\ref{ch:local-deformation} applies.

On the other hand, since $W=J\EE$ and $R_TJ=I_{\EE}$, we have
\[
 R_T^{-1}(\EE_0)\cap W=J\EE_0\ne\{0\}.
\]
As $W\perp zM$, it follows that
\[
 \gap(R_T^{-1}(\EE_0),zM)=1.
\]
By Theorem~\ref{ch:chart}(iii), $R_T^{-1}(\EE_0)$ therefore lies outside the canonical family.

\newpage
\section{Wandering index and localization}
\label{sec:index}

The canonical realization produces infinite-dimensional gaps
whenever the wandering space is infinite-dimensional.
The finite-index theorem of Guo, He, and Hou \cite{GHH2010} gives the converse.

\begin{theorem}\label{idx:criterion}
Let $M$ be a closed invariant subspace of $A^2(\D)$. Then
\begin{equation}\label{idx:equivalence}
\dim(M\ominus zM)=\infty
\quad\Longleftrightarrow\quad
\begin{gathered}
\text{$M$ contains a maximal invariant subspace $N\subsetneq M$}\\[-2pt]
\text{with $\dim(M/N)=\infty$.}
\end{gathered}
\end{equation}
\end{theorem}

\begin{proof}
If $\dim(M\ominus zM)<\infty$, then \cite[Theorem~1.1]{GHH2010} implies that
every maximal proper invariant subspace of a nonzero $M$ has codimension one.
The assertion is also immediate for $M=\{0\}$.

Conversely, suppose $\dim(M\ominus zM)=\infty$.
Choose an isometry 
$$
J:\ell^2\to M
$$
with range $M\ominus zM$ and set $T_*=C/16$, where $C$ is the operator of Theorem~\ref{blk:limit}.
Then
\[
r(T_*)=0,\qquad
\Lat(T_*)=\{\{0\},\ell^2\}.
\]
Theorem~\ref{ch:chart} and Corollary~\ref{tr:lattice} give
\[
M/N_{T_*}\simeq\ell^2,\qquad
[N_{T_*},M]_{\mathrm{inv}}=\{N_{T_*},M\},
\]
proving the converse.
\end{proof}

\begin{figure}[htbp]
\centering
\begin{tikzpicture}[
  box/.style={
    draw,
    line width=.5pt,
    align=center,
    inner sep=5pt,
    font=\small
  },
  arr/.style={
    -{Stealth[length=2mm]},
    line width=.55pt
  }
]

\node[box,minimum width=6.8cm,
      minimum height=2.2cm] (A) at (-3.75,0)
{
 $\dim(M\ominus zM)=\infty$\\[5pt]
 $J:\ell^2\to M$ an isometry\\[3pt]
 $\ran J=M\ominus zM$
};

\node[box,minimum width=6.8cm,
      minimum height=2.2cm] (B) at (3.75,0)
{
 Theorem~\ref{blk:limit}\\[5pt]
 $T_*=C/16,\qquad r(T_*)=0$\\[3pt]
 $\Lat(T_*)=\{\{0\},\ell^2\}$
};

\node[box,minimum width=9.5cm,
      minimum height=2.3cm] (C) at (0,-3.3)
{
 Theorem~\ref{ch:chart}\\[4pt]
 $R_{T_*}:M\longrightarrow\ell^2$
 is onto\\[4pt]
 $R_{T_*}A=T_*R_{T_*},
 \qquad N_{T_*}=\ker R_{T_*}$
};

\node[box,minimum width=6.8cm,
      minimum height=2cm] (D) at (-3.75,-6.5)
{
 $M/N_{T_*}\simeq\ell^2$\\[6pt]
 $\dim(M/N_{T_*})=\infty$
};

\node[box,minimum width=6.8cm,
      minimum height=2cm] (E) at (3.75,-6.5)
{
 Corollary~\ref{tr:lattice}\\[5pt]
 $[N_{T_*},M]_{\mathrm{inv}}=\{N_{T_*},M\}$
};

\node[box,minimum width=10.5cm,
      minimum height=1.4cm] (F) at (0,-9.2)
{
 $N_{T_*}$ is a maximal invariant subspace of $M$\\[4pt]
 of infinite codimension.
};

\draw[arr] (A.south) --
  ([xshift=-3.75cm]C.north);
\draw[arr] (B.south) --
  ([xshift=3.75cm]C.north);

\draw[arr] ([xshift=-3.75cm]C.south) --
  (D.north);
\draw[arr] ([xshift=3.75cm]C.south) --
  (E.north);

\draw[arr] (D.south) --
  ([xshift=-3.75cm]F.north);
\draw[arr] (E.south) --
  ([xshift=3.75cm]F.north);

\end{tikzpicture}
\caption{Construction of a maximal invariant subspace of infinite codimension in $M$.}
\label{fig:idx-infinite}
\end{figure}
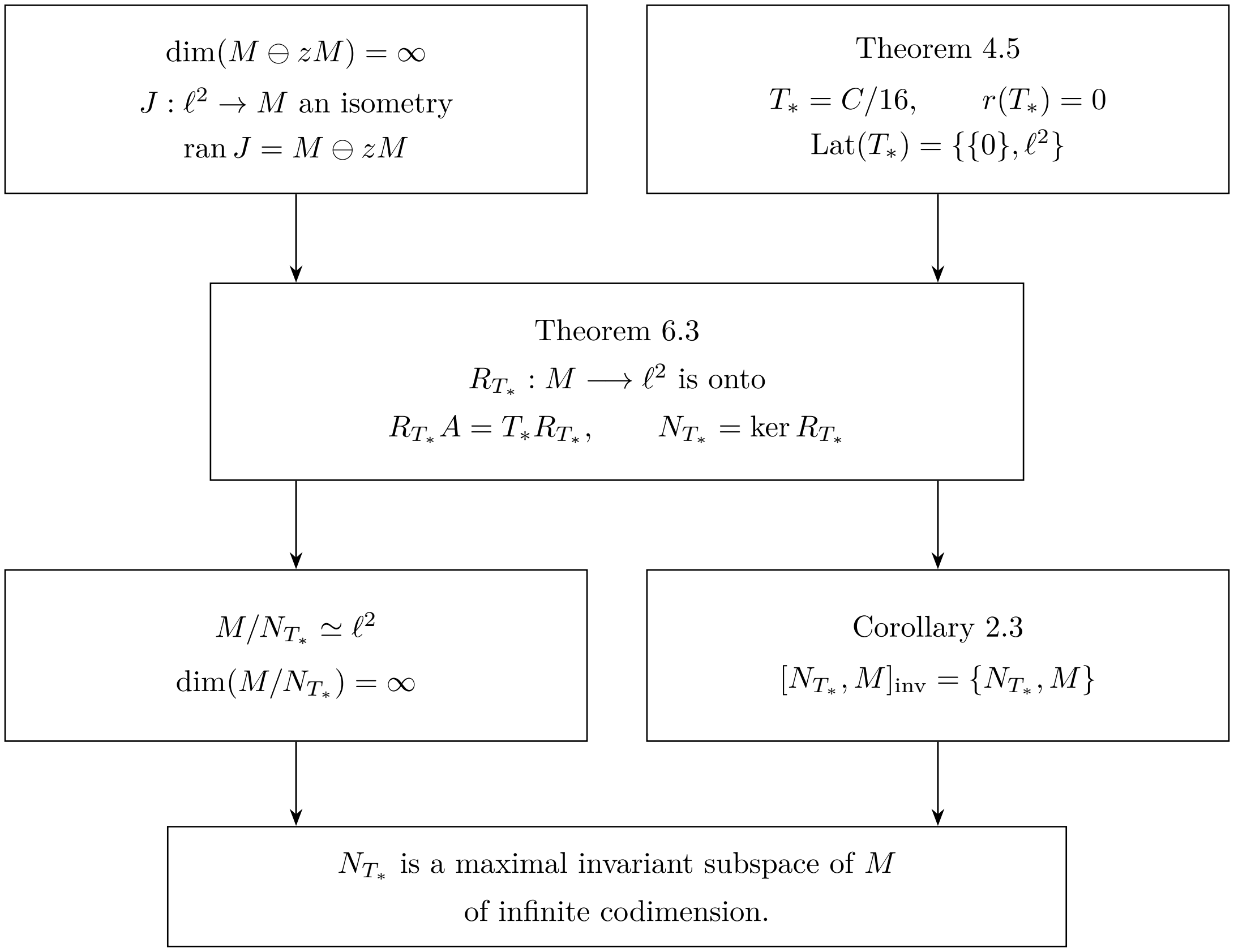

We can also prescribe the spectral point of the quotient
and place the lower subspace arbitrarily close to $(z-\lambda)M$.

\begin{corollary}\label{idx:localization}
Let $M\subseteq A^2(\D)$ be a closed invariant subspace with $\dim(M\ominus zM)=\infty$, and fix an isometry
\[
 J:\ell^2\longrightarrow M,\qquad \ran J=M\ominus zM.
\]
Let $C\in\BB(\ell^2)$ be the operator of Theorem~\ref{blk:limit}.
For $\lambda\in\D$ and $\alpha>0$, set
\[
 T_{\lambda,\alpha}=\lambda I+\alpha C,\qquad
 N_{\lambda,\alpha}=\ker R_{T_{\lambda,\alpha}},
\]
where $R_T$ is defined by \eqref{ch:realization} using the fixed map $J$. Let
\[
 Q_{\lambda,\alpha}
 =P_{M\ominus N_{\lambda,\alpha}}M_z
  \big|_{M\ominus N_{\lambda,\alpha}}.
\]
Then the following hold.

\begin{enumerate}
\item[(i)] $N_{\lambda,\alpha}$ is a maximal invariant subspace of $M$ and
\[
 \dim(M/N_{\lambda,\alpha})=\infty.
\]

\item[(ii)] The quotient compression $Q_{\lambda,\alpha}$ satisfies
\[
 \sigma(Q_{\lambda,\alpha})=\{\lambda\}.
\]

\item[(iii)] If $\norm{T_{\lambda,\alpha}},|\lambda|\le\rho<1$, then
\begin{equation}\label{idx:local-bound}
\begin{aligned}
 c_\rho\alpha\norm C
 &\le\gap(N_{\lambda,\alpha},(z-\lambda)M)
 \le K_\rho\alpha\norm C,\\
 \norm{Q_{\lambda,\alpha}-\lambda I}
 &\le\frac{\alpha\norm C}{1-\rho^2},
\end{aligned}
\end{equation}
where $c_\rho,K_\rho$ are the constants of Proposition~\ref{ch:bounds}.

\item[(iv)] For each fixed $\lambda\in\D$, as $\alpha\downarrow0$,
\[
 \gap(N_{\lambda,\alpha},(z-\lambda)M)\longrightarrow0,
 \qquad
 \norm{Q_{\lambda,\alpha}-\lambda I}\longrightarrow0.
\]
\end{enumerate}
\end{corollary}

\begin{proof}
\noindent \textbf{(i)} Since $\sigma(C)=\{0\}$ and $\alpha>0$,
\[
 \sigma(T_{\lambda,\alpha})=\{\lambda\},
 \qquad
 \Lat(T_{\lambda,\alpha})=\Lat(C)
 =\{\{0\},\ell^2\}.
\]
Thus $r(T_{\lambda,\alpha})=|\lambda|<1$.
By Theorem~\ref{ch:chart} and Corollary~\ref{tr:lattice},
\[
 M/N_{\lambda,\alpha}\simeq\ell^2,
 \qquad
 [N_{\lambda,\alpha},M]_{\mathrm{inv}}
 =\{N_{\lambda,\alpha},M\}.
\]
Hence $N_{\lambda,\alpha}$ is a maximal invariant subspace of $M$ of infinite codimension.

\medskip
\noindent \textbf{(ii)} By Theorem~\ref{ch:chart},
$Q_{\lambda,\alpha}$ is similar to $T_{\lambda,\alpha}$.
Therefore
\[
 \sigma(Q_{\lambda,\alpha})
 =\sigma(T_{\lambda,\alpha})=\{\lambda\}.
\]

\medskip
\noindent \textbf{(iii)} Suppose $\norm{T_{\lambda,\alpha}},|\lambda|\le\rho<1$.
For $T=\lambda I$, we have
\[
 R_{\lambda I}=J^*(I-\lambda B)^{-1}.
\]
By Proposition~\ref{tr:shifted},
\[
 \ker R_{\lambda I}
 =(A-\lambda I)M=(z-\lambda)M,
 \qquad A=M_z|_M.
\]
Since
\[
 \norm{T_{\lambda,\alpha}-\lambda I}
 =\alpha\norm C,
\]
Proposition~\ref{ch:bounds}, applied to $T_{\lambda,\alpha}$ and $\lambda I$, gives
\[
 c_\rho\alpha\norm C
 \le\gap(N_{\lambda,\alpha},(z-\lambda)M)
 \le K_\rho\alpha\norm C.
\]

Let
\[
 U_{\lambda,\alpha}
 =R_{T_{\lambda,\alpha}}
  \big|_{M\ominus N_{\lambda,\alpha}}.
\]
By Proposition~\ref{tr:main} and \eqref{ch:base-bound},
\[
 \norm{U_{\lambda,\alpha}}
 \norm{U_{\lambda,\alpha}^{-1}}
 \le\norm{R_{T_{\lambda,\alpha}}}
 \le\frac1{1-\rho^2}.
\]
Moreover,
\[
 U_{\lambda,\alpha}
 (Q_{\lambda,\alpha}-\lambda I)
 =\alpha C\,U_{\lambda,\alpha}.
\]
Hence
\[
 \norm{Q_{\lambda,\alpha}-\lambda I}
 \le\frac{\alpha\norm C}{1-\rho^2},
\]
proving \eqref{idx:local-bound}.

\medskip
\noindent \textbf{(iv)} Fix $\lambda\in\D$ and choose $|\lambda|<\rho<1$. Since
\[
 \norm{T_{\lambda,\alpha}}
 \le|\lambda|+\alpha\norm C\le\rho
\]
for all sufficiently small $\alpha>0$, both limits follow from \eqref{idx:local-bound}.
\end{proof}

Let $M\subseteq A^2(\D)$ be a nonzero closed invariant subspace.
Set $A=M_z|_M$, $B=(A^*A)^{-1}A^*$, and choose an isometry $J:\EE\to M$ with range $M\ominus zM$.
For $\lambda\in\D$, put $L_\lambda=J^*(I-\lambda B)^{-1}$.

The maximal invariant subspaces of finite codimension in $M$ are precisely
\[
 \{f\in M:\langle L_\lambda f,v\rangle_{\EE}=0\},
 \qquad \lambda\in\D,\quad 0\ne v\in\EE.
\]
Indeed, every finite-dimensional quotient by a maximal invariant subspace is one-dimensional,
with eigenvalue $\lambda\in\D$, and Proposition~\ref{tr:shifted} gives
\[
 \ran L_\lambda=\EE,\qquad
 \ker L_\lambda=(z-\lambda)M.
\]
For the case $\dim(M\ominus zM)=1$, see \cite[Theorem~3.2]{GHH2010}.

We now characterize the quotient operators of $M_z|_M$ with spectral radius less than one, up to similarity.

\begin{proposition}\label{idx:quotient-realization}
Let $M\subseteq A^2(\D)$ be a nonzero closed invariant subspace and set $d=\dim(M\ominus zM)$.

\begin{enumerate}
\item[(i)] Suppose $d<\infty$.
Let $N\subsetneq M$ be a closed invariant subspace and let $Q$ be the quotient operator on $M/N$.
For every integer $m\ge1$,
\[
 \dim(M/N)>md
 \quad\Longrightarrow\quad
 \norm{Q^m}\ge\frac1{\sqrt{m+1}}.
\]
In particular,
\[
 r(Q)<1\quad\Longleftrightarrow\quad
 \dim(M/N)<\infty.
\]

\item[(ii)] Let $X$ be a nonzero separable complex Hilbert space
and let $T\in\BB(X)$ satisfy $r(T)<1$.
Then $T$ is similar to a quotient operator of $M_z|_M$ if and only if either $d=\infty$ or
\[
 \dim X<\infty,\qquad
 \dim\ker(T-\lambda I_X)\le d
 \quad(\lambda\in\sigma(T)).
\]
\end{enumerate}
\end{proposition}

\begin{proof}
Put $A=M_z|_M$ and $W=M\ominus zM$.

\medskip
\noindent \textbf{(i)} Identify $M/N$ with $\mathcal Q=M\ominus N$.
By Proposition~\ref{tr:finite-division}, $\dim(M/A^mM)=md$.
If $\dim\mathcal Q>md$, choose
\[
 0\ne f=A^mg\in\mathcal Q,\qquad g\in M.
\]
Since $Q^mP_{\mathcal Q}g=f$, the Bergman norm gives
\[
 \norm f
 \le\norm{Q^m}\norm g
 \le\sqrt{m+1}\norm{Q^m}\norm f.
\]
This proves the lower bound.
If $r(Q)<1$, then $\sqrt{m+1}\norm{Q^m}<1$ for all sufficiently large $m$, so $\dim\mathcal Q<\infty$.
Conversely, if $\dim\mathcal Q<\infty$, then
\[
 \norm{Qf}\le\norm{zf}<\norm f
 \qquad(0\ne f\in\mathcal Q).
\]
Compactness of the unit sphere gives $\norm Q<1$.

\medskip
\noindent \textbf{(ii)} Suppose $d<\infty$ and $T$ is similar to a quotient operator of $A$.
By (i), $\dim X<\infty$.
There is a bounded surjection $R:M\to X$ satisfying $RA=TR$.
For each $\lambda\in\sigma(T)\subset\D$, $R$ induces a surjection
\[
 M/(A-\lambda I)M
 \longrightarrow X/(T-\lambda I_X)X.
\]
Hence, by Proposition~\ref{tr:shifted},
\[
 \dim\ker(T-\lambda I_X)
 =\dim\bigl(X/(T-\lambda I_X)X\bigr)
 \le\dim\bigl(M/(A-\lambda I)M\bigr)=d.
\]

Conversely, put $B=(A^*A)^{-1}A^*$.
For $D\in\BB(W,X)$, define
\[
 R=\sum_{k=0}^{\infty}T^kDP_WB^k.
\]
Since $r(B)\le1$ by Lemma~\ref{ch:ars} and $r(T)<1$, the series converges in operator norm.
The identities $BA=I$, $P_WA=0$ and $B|_W=0$ give
\[
 RA=TR,\qquad R|_W=D.
\]

If $d=\infty$, choose $D$ onto.
If $d<\infty$, the Jordan form of $T$ has at most $d$ blocks for each eigenvalue.
By grouping cyclic vectors from blocks with distinct eigenvalues
and using polynomial spectral projections,
we obtain $u_1,\ldots,u_d\in X$ such that
\[
 X=\operatorname{span}
 \{T^ku_j:k\ge0,\ 1\le j\le d\}.
\]
Choose an orthonormal basis $e_1,\ldots,e_d$ of $W$ and set $De_j=u_j$. Then
\[
 RA^ke_j=T^ku_j,\qquad k\ge0,\quad 1\le j\le d.
\]
In either case, $R$ is onto.
Thus the quotient operator on $M/\ker R$ is similar to $T$.
\end{proof}

Both the dimension condition and the lower bound in (i) are sharp.
Indeed, for $d<\infty$ and $N=z^mM$,
\[
 \dim(M/N)=md,\qquad Q^m=0.
\]
For $M=A^2(\D)$ and $N=z^{m+1}M$, we have $d=1$ and $\dim(M/N)=m+1$.
Since $Q^m$ maps $1$ to $z^m$ and annihilates $z,\ldots,z^m$,
\[
 \norm{Q^m}=\norm{z^m}=\frac1{\sqrt{m+1}}.
\]

\newpage

\section{Relative fibers and the quotient spectrum}\label{fib:section}

We now relate the spectrum of the quotient operator on $M/N$
to the map between the fibers of $N$ and $M$ at $\lambda\in\D$.
For $N=N_T$, this map is represented by $\lambda I-T$ under suitable changes of coordinates.
For an arbitrary invariant pair $N\subsetneq M$, we describe this relation by an exact sequence.
See \cite[Section~5]{DouglasMisra2003} for the localization of Hilbert modules.

\subsection{The relative-fiber formula on the disk}

Let $M\subseteq A^2(\D)$ be a nonzero closed invariant subspace, $A=M_z|_M$, and $B=(A^*A)^{-1}A^*$.
Fix an isometry $J:\EE\to M$ with range $M\ominus zM$.
Let $T\in\BB(\EE)$ satisfy $r(T)<1$,
and set $N=N_T=\ker R_T$ and $H_T=AJ-JT$, with $R_T$ defined by \eqref{ch:realization}.
For $\lambda\in\D$, put
\[
 A_\lambda=A-\lambda I,\qquad
 B_\lambda=B(I-\lambda B)^{-1},\qquad
 L_\lambda=J^*(I-\lambda B)^{-1}.
\]
Proposition~\ref{tr:shifted} gives
\begin{equation}\label{fib:complements}
 M=J\EE\dotplus A_\lambda M,\qquad
 N=H_T\EE\dotplus A_\lambda N.
\end{equation}
Set
\[
 \begin{aligned}
 W_M(\lambda)&=M\ominus A_\lambda M,\\
 W_N(\lambda)&=N\ominus A_\lambda N,\\
 \mathcal I_\lambda
 &=P_{W_M(\lambda)}|_{W_N(\lambda)}:
 W_N(\lambda)\longrightarrow W_M(\lambda).
 \end{aligned}
\]

\begin{samepage}
\begin{theorem}
For every $\lambda\in\D$, the following hold.\label{fib:pencil}
\begin{enumerate}
\item[(i)] The operators
\begin{equation}\label{fib:frames}
 F_\lambda=P_{W_M(\lambda)}J:\EE\to W_M(\lambda),\qquad
 E_\lambda=P_{W_N(\lambda)}H_T:\EE\to W_N(\lambda)
\end{equation}
are bounded isomorphisms, with
\begin{equation}\label{fib:inverses}
 F_\lambda^{-1}=L_\lambda|_{W_M(\lambda)},\qquad
 E_\lambda^{-1}=R_TB_\lambda|_{W_N(\lambda)}.
\end{equation}

\item[(ii)] The relative-fiber map satisfies
\begin{equation}\label{fib:formula}
 \mathcal I_\lambda=F_\lambda(\lambda I-T)E_\lambda^{-1}.
\end{equation}
Consequently, $\mathcal I_\lambda$ and $\lambda I-T$ have equal kernel dimensions.
The closures of their ranges have equal codimensions.
Closed range, surjectivity, and Fredholmness are equivalent for the two operators.
Their Fredholm indices agree whenever defined.
In particular, $\mathcal I_\lambda$ is invertible if and only if $\lambda\notin\sigma(T)$.
\end{enumerate}
\end{theorem}
\end{samepage}

\begin{proof}
By Proposition~\ref{tr:shifted},
\[
 L_\lambda J=I,\qquad \ker L_\lambda=A_\lambda M.
\]
With $D_\lambda=A_\lambda-J(T-\lambda I)R_T$,
the same proposition gives $D_\lambda J=H_T$, $B_\lambda D_\lambda=I$, and $D_\lambda N=A_\lambda N$.
As $D_\lambda:M\to N$ is an isomorphism,
\[
 R_TB_\lambda H_T=R_TJ=I,\qquad
 \ker(R_TB_\lambda|_N)=A_\lambda N.
\]
Together with \eqref{fib:complements}, these identities show that
$F_\lambda$ and $E_\lambda$ are bounded isomorphisms and give \eqref{fib:inverses}.

Since $H_T=A_\lambda J+J(\lambda I-T)$ and $A_\lambda N\subseteq A_\lambda M$,
\[
 \mathcal I_\lambda E_\lambda
 =P_{W_M(\lambda)}P_{W_N(\lambda)}H_T
 =P_{W_M(\lambda)}H_T
 =F_\lambda(\lambda I-T).
\]
Thus the following diagram commutes, with both vertical maps invertible.
\[
\begin{tikzcd}[column sep=36mm,row sep=12mm]
 \EE \arrow[r,"\lambda I-T"] \arrow[d,"E_\lambda"']
 & \EE \arrow[d,"F_\lambda"] \\
 W_N(\lambda) \arrow[r,"\mathcal I_\lambda"']
 & W_M(\lambda).
\end{tikzcd}
\]
This proves \eqref{fib:formula}.
The remaining assertions follow from composition with bounded isomorphisms.
\end{proof}

We next quantify these identifications uniformly on compact subsets of the disk.

\begin{proposition}\label{fib:bounds}
Under the assumptions of Theorem~\ref{fib:pencil},
let $T\in\BB(\EE)$ satisfy $r(T)<1$
and set $N=N_T=\ker R_T$, where $R_T$ is defined by \eqref{ch:realization}.
For $\lambda\in\D$, let $F_\lambda$ and $E_\lambda$ be the isomorphisms in \eqref{fib:frames}, and let
\[
 \mathcal I_\lambda
 =P_{W_M(\lambda)}|_{W_N(\lambda)}.
\]

Fix $0\le r<1$ and put
\[
 t=\norm T,\qquad K=\norm{R_T},\qquad
 h=\sqrt{1+t^2},\qquad
 \ell_r=\frac1{1-r^2},\qquad
 b_r=\frac{\sqrt2}{(1-r)(1-r^2)}.
\]
For a bounded operator $X$, write $m(X)=\inf_{\norm u=1}\norm{Xu}$ for its minimum modulus.

Then the following hold.

\begin{enumerate}
\item[(i)] For $|\lambda|\le r$,
\begin{equation}\label{fib:frame-bounds}
\begin{aligned}
 \norm{F_\lambda}&\le1,
 &\norm{F_\lambda^{-1}}&\le\ell_r,\\
 \norm{E_\lambda}&\le h,
 &\norm{E_\lambda^{-1}}&\le Kb_r.
\end{aligned}
\end{equation}
If $t<1$, then $K\le(1-t^2)^{-1}$.

\item[(ii)] For $|\lambda|\le r$,
\begin{equation}\label{fib:minmod}
 \frac{m(\lambda I-T)}{\ell_r h}
 \le m(\mathcal I_\lambda)
 \le Kb_r\,m(\lambda I-T).
\end{equation}

\item[(iii)] If $|\lambda|\le r$ and $\lambda\notin\sigma(T)$, then
\begin{equation}\label{fib:inverse-bounds}
 \frac{\norm{(\lambda I-T)^{-1}}}{Kb_r}
 \le\norm{\mathcal I_\lambda^{-1}}
 \le\ell_r h\norm{(\lambda I-T)^{-1}}.
\end{equation}
\end{enumerate}
\end{proposition}

\begin{proof}
\noindent \textbf{(i)} By \eqref{ch:coefficients} and the Cauchy--Schwarz inequality,
\[
 \norm{L_\lambda}
 \le\left(\sum_{k=0}^{\infty}
 (k+1)|\lambda|^{2k}\right)^{1/2}
 =\frac1{1-|\lambda|^2}
 \le\ell_r.
\]

For $\lambda\in\D$, put
\[
 \varphi_\lambda(z)=\frac{\lambda-z}{1-\bar\lambda z}.
\]
Multiplication by $\varphi_\lambda$ is unitarily equivalent to $M_z$ on $A^2(\D)$
via the weighted composition operator
\[
 f\longmapsto
 \frac{1-|\lambda|^2}{(1-\bar\lambda z)^2}
 f(\varphi_\lambda(z)).
\]
Consequently, for $f\in A^2(\D)$,
\begin{equation}\label{fib:division-lower}
 \norm{(z-\lambda)f}
 \ge(1-|\lambda|)\norm{\varphi_\lambda f}
 \ge\frac{1-|\lambda|}{\sqrt2}\norm f.
\end{equation}

Since $A_\lambda B_\lambda=I-JL_\lambda$
and the complementary projections $JL_\lambda$ and $I-JL_\lambda$ have equal norms,
\eqref{fib:division-lower} gives
\[
 \norm{B_\lambda}
 \le\frac{\sqrt2}{1-|\lambda|}
 \norm{I-JL_\lambda}
 =\frac{\sqrt2}{1-|\lambda|}\norm{L_\lambda}
 \le b_r.
\]
Moreover, $AJ\EE\perp JT\EE$, so
\[
 \norm{H_Tu}^2
 =\norm{AJu}^2+\norm{JTu}^2
 \le(1+t^2)\norm u^2
 \qquad(u\in\EE).
\]
Thus \eqref{fib:frames} and \eqref{fib:inverses} give
\[
\begin{aligned}
 \norm{F_\lambda}&\le1,
 &\norm{F_\lambda^{-1}}&\le\norm{L_\lambda}\le\ell_r,\\
 \norm{E_\lambda}&\le\norm{H_T}\le h,
 &\norm{E_\lambda^{-1}}&\le\norm{R_T}\norm{B_\lambda}
 \le Kb_r.
\end{aligned}
\]
This proves \eqref{fib:frame-bounds}.
If $t<1$, then \eqref{ch:base-bound} gives $K\le(1-t^2)^{-1}$.

\medskip
\noindent \textbf{(ii)} By \eqref{fib:formula},
\[
 \mathcal I_\lambda
 =F_\lambda(\lambda I-T)E_\lambda^{-1},
 \qquad
 \lambda I-T
 =F_\lambda^{-1}\mathcal I_\lambda E_\lambda.
\]
Hence
\[
 \frac{m(\lambda I-T)}
 {\norm{F_\lambda^{-1}}\norm{E_\lambda}}
 \le m(\mathcal I_\lambda)
 \le\norm{F_\lambda}\norm{E_\lambda^{-1}}
 m(\lambda I-T).
\]
Applying \eqref{fib:frame-bounds} gives
\[
 \frac{m(\lambda I-T)}{\ell_r h}
 \le m(\mathcal I_\lambda)
 \le Kb_r\,m(\lambda I-T),
\]
which proves \eqref{fib:minmod}.

\medskip
\noindent \textbf{(iii)} If $\lambda\notin\sigma(T)$,
then both $\lambda I-T$ and $\mathcal I_\lambda$ are invertible by Theorem~\ref{fib:pencil}. Since
\[
 m(X)=\frac1{\norm{X^{-1}}}
\]
for every bounded invertible operator $X$, \eqref{fib:minmod} gives
\[
 \frac{\norm{(\lambda I-T)^{-1}}}{Kb_r}
 \le\norm{\mathcal I_\lambda^{-1}}
 \le\ell_r h\norm{(\lambda I-T)^{-1}}.
\]
This proves \eqref{fib:inverse-bounds}.

\end{proof}

\subsection{The exact sequence for an arbitrary invariant pair}

The preceding formula uses the canonical realization.
For an arbitrary invariant pair, the corresponding relation is expressed by an exact sequence.

\begin{proposition}\label{fib:sequence}
Let $N\subseteq M\subseteq A^2(\D)$ be closed invariant subspaces.
Let $q:M\to X=M/N$ be the quotient map, and let $A=M_z|_M$ and $Q\in\BB(X)$ satisfy $Qq=qA$.
For $\lambda\in\D$, set $A_\lambda=A-\lambda I$ and
\[
 W_L(\lambda)=L\ominus(z-\lambda)L\quad(L=N,M),
 \qquad
 \mathcal I_\lambda=P_{W_M(\lambda)}|_{W_N(\lambda)}.
\]
Then the following hold.
\begin{enumerate}
\item[(i)] The sequence
\begin{equation}\label{fib:exact}
\begin{gathered}
0\longrightarrow\ker(Q-\lambda I)
\xrightarrow{\delta_\lambda}N/A_\lambda N
\longrightarrow M/A_\lambda M
\longrightarrow X/\ran(Q-\lambda I)\longrightarrow0
\end{gathered}
\end{equation}
is algebraically exact, where
\[
 \delta_\lambda(qf)=A_\lambda f+A_\lambda N
 \qquad(qf\in\ker(Q-\lambda I)).
\]
The next two maps are induced by the inclusion $N\hookrightarrow M$ and the quotient map $q$, respectively.
They are given by
\[
 n+A_\lambda N\longmapsto n+A_\lambda M,\qquad
 f+A_\lambda M\longmapsto qf+\ran(Q-\lambda I).
\]
The final quotient is algebraic.
The range of $Q-\lambda I$ need not be closed.

\item[(ii)] Under the fiber identifications,
$\delta_\lambda$ is a bounded isomorphism from $\ker(Q-\lambda I)$ onto $\ker\mathcal I_\lambda$.
The ranges of $\mathcal I_\lambda$ and $Q-\lambda I$ are simultaneously closed,
and they are simultaneously dense in their respective target spaces.

\item[(iii)] If these ranges are closed, their cokernels are isomorphic as Hilbert spaces.
Consequently, $\mathcal I_\lambda$ is Fredholm if and only if $Q-\lambda I$ is Fredholm, with equal Fredholm indices.
\end{enumerate}
\end{proposition}

\begin{proof}
Multiplication by $z-\lambda$ is bounded below on $A^2(\D)$ by \eqref{fib:division-lower};
hence $A_\lambda M$ and $A_\lambda N$ are closed.
For $qf\in\ker(Q-\lambda I)$,
\[
 qA_\lambda f=(Q-\lambda I)qf=0.
\]
Changing $f$ by an element of $N$ changes $A_\lambda f$ by an element of $A_\lambda N$.
Thus $\delta_\lambda$ is well defined.
Since $A_\lambda$ is injective, so is $\delta_\lambda$.
The remaining exactness follows from
\[
\begin{aligned}
\ker\bigl(N/A_\lambda N\to M/A_\lambda M\bigr)
 &=\{A_\lambda f+A_\lambda N:
       f\in M,\ A_\lambda f\in N\},\\
\ker\bigl(M/A_\lambda M\to X/\ran(Q-\lambda I)\bigr)
 &=(N+A_\lambda M)/A_\lambda M.
\end{aligned}
\]

For $x=qf\in\ker(Q-\lambda I)$, quotient norms give
\[
\begin{aligned}
\norm{\delta_\lambda x}_{N/A_\lambda N}
 &=\inf_{n\in N}\norm{A_\lambda(f-n)}_M,\\
\frac{1-|\lambda|}{\sqrt2}\norm{x}_X
 &\le\norm{\delta_\lambda x}_{N/A_\lambda N}
 \le(1+|\lambda|)\norm{x}_X.
\end{aligned}
\]
Under the identifications $L/A_\lambda L\simeq W_L(\lambda)$,
the middle map in \eqref{fib:exact} is $\mathcal I_\lambda$.
Thus $\delta_\lambda$ induces the bounded isomorphism in (ii).

Put $Y=N+A_\lambda M$.
Then
\begin{equation}\label{fib:preimage}
 Y=q^{-1}\bigl(\ran(Q-\lambda I)\bigr).
\end{equation}
Let $\pi:M\to M/A_\lambda M$ be the quotient map.
The maps $q$ and $\pi$ are open, and $\pi(N)=Y/A_\lambda M$.
Thus the range of $\mathcal I_\lambda$ is closed, respectively dense,
precisely when $\ran(Q-\lambda I)$ is closed, respectively dense.

If the ranges are closed, the quotient identifications give
\[
 W_M(\lambda)/\ran\mathcal I_\lambda
 \simeq M/Y\simeq X/\ran(Q-\lambda I).
\]
This proves the cokernel and Fredholm assertions.
\end{proof}

\begin{remark}
For nonzero invariant subspaces $N\subseteq M$, put $W_L=L\ominus zL$ for $L=N,M$,
and let $B_M$ be the canonical left inverse of $M_z|_M$.
In the fixed wandering-space coordinates of Lemma~\ref{ch:ars},
the map induced by inclusion on the fibers at $\lambda\in\D$ is represented by
\[
 P_{W_M}(I-\lambda B_M)^{-1}|_{W_N}:
 W_N\longrightarrow W_M.
\]
This representative is analytic in $\lambda$.
\end{remark}

For an infinite-dimensional gap, maximality determines the kernel and range properties in this exact sequence.

\begin{corollary}\label{fib:maximal}
Let $N\subsetneq M\subseteq A^2(\D)$ be closed invariant subspaces,
with $N$ maximal in $M$ and $\dim(M/N)=\infty$.
Let $Q$ be the quotient operator on $X=M/N$.
Then the following hold.
\begin{enumerate}
\item[(i)] For every $\lambda\in\CCFHComplex$,
\[
 \ker(Q-\lambda I)=\{0\},\qquad
 \overline{\ran(Q-\lambda I)}=X.
\]

\item[(ii)] For $\lambda\in\D$, the relative-fiber map $\mathcal I_\lambda:W_N(\lambda)\to W_M(\lambda)$
is injective with dense range, which is nonclosed precisely when $\lambda\in\sigma(Q)$.

\item[(iii)] Both $M$ and $N$ have infinite wandering index.
For every $\lambda\in\D$,
\[
 N\cap(z-\lambda)M=(z-\lambda)N,\qquad
 \overline{N+(z-\lambda)M}=M.
\]
Moreover, $N+(z-\lambda)M=M$ if and only if $\lambda\notin\sigma(Q)$.
\end{enumerate}
\end{corollary}

\begin{proof}
Maximality gives $\Lat(Q)=\{\{0\},X\}$.
For $\lambda\in\CCFHComplex$, both $\ker(Q-\lambda I)$ and $\overline{\ran(Q-\lambda I)}$ are $Q$-invariant.
Since $\dim X=\infty$, we have $Q\ne\lambda I$; hence
\[
 \ker(Q-\lambda I)=\{0\},\qquad
 \overline{\ran(Q-\lambda I)}=X.
\]
Proposition~\ref{fib:sequence} gives (ii) and the first identity in (iii).
By \eqref{fib:preimage},
\[
 \overline{N+(z-\lambda)M}=M,
 \qquad
 N+(z-\lambda)M=M
 \iff\ran(Q-\lambda I)=X
 \iff\lambda\notin\sigma(Q).
\]
Finally, Theorem~\ref{idx:criterion} gives $\dim(M\ominus zM)=\infty$.
Since $\mathcal I_0:N\ominus zN\to M\ominus zM$ has dense range, $\dim(N\ominus zN)=\infty$.
\end{proof}

For every $a\in\D$, the least vanishing orders of nonzero functions in $N$ and $M$ at $a$ coincide.
Indeed, if $s$ is that order for $M$,
the bounded functional $f\mapsto f^{(s)}(a)$ vanishes on $(z-a)M$ but not on $M$.
Since $N+(z-a)M$ is dense in $M$, it cannot vanish on $N$.

For the pair $N_{\lambda_0,\alpha}$ of Corollary~\ref{idx:localization},
the relative-fiber map is invertible on $\D\setminus\{\lambda_0\}$
and has dense nonclosed range at $\lambda_0$.
Put $T=\lambda_0 I+\alpha C$, where $\lambda_0\in\D$ and $\alpha>0$.
Choose $|\lambda_0|<r<1$, and let $K=\norm{R_T}$ and $b_r$ be as in Proposition~\ref{fib:bounds}.
The norm-convergent Laurent expansion
\[
 (\lambda I-T)^{-1}
 =\sum_{j=0}^{\infty}
 \frac{\alpha^jC^j}{(\lambda-\lambda_0)^{j+1}}
 \qquad(\lambda\ne\lambda_0)
\]
and Cauchy's estimate, together with \eqref{fib:inverse-bounds}, give, for $j\ge0$ and $0<s<r-|\lambda_0|$,
\[
 \sup_{|\lambda-\lambda_0|=s}\norm{\mathcal I_\lambda^{-1}}
 \ge\frac{\alpha^j\norm{C^j}}{Kb_r\,s^{j+1}}.
\]
Since $C^j\ne0$ for every $j$,
\[
 \lim_{s\downarrow0}s^m
 \sup_{|\lambda-\lambda_0|=s}
 \norm{\mathcal I_\lambda^{-1}}=\infty
 \qquad(m\ge1).
\]
This is a circle-supremum estimate, not a pointwise lower bound along every approach to $\lambda_0$.

\newpage
\section{Degeneration of invariant intervals}\label{deg:section}

The finite-block approximants have long chains of invariant subspaces,
whereas their norm limit has no nontrivial closed invariant subspaces.
The canonical realization places the corresponding invariant intervals inside a fixed Bergman upper space $M$,
with $M_z$ unchanged.
We study their degeneration in the gap metric and the strong operator topology of the associated projections.
For related stability questions, see \cite{ConwayHadwin1997,BHY2013}.

\subsection{The approximating chains}

\begin{theorem}\label{deg:flags}
Let $M\subseteq A^2(\D)$ be a closed invariant subspace with $\dim(M\ominus zM)=\infty$.
Let $C=\lim_{n\to\infty}\widehat C_n$ be the operator of Theorem~\ref{blk:limit}, acting on $\mathcal K$,
and fix an isometry $J:\mathcal K\to M$ with range $M\ominus zM$.
For $0<\alpha<1$, set
\begin{equation}\label{deg:models}
 T_n=\alpha\widehat C_n,\quad T=\alpha C,\quad
 R_n=R_{T_n},\quad N_n=\ker R_n,\quad N=\ker R_T,
\end{equation}
where $R_S$ is defined by \eqref{ch:realization} with the fixed $J$ and $\EE=\mathcal K$.
Then the following hold.

\begin{enumerate}
\item[(i)] The inclusion $N\subsetneq M$ is maximal, $\dim(M/N)=\infty$,
and the quotient operator on $M/N$ is quasinilpotent. Moreover,
\begin{equation}\label{deg:endpoints}
 \gap(N_n,N)\le2\alpha K_\alpha\tau_{n+1}
 \longrightarrow0,
\end{equation}
where $K_\alpha$ is the constant of Proposition~\ref{ch:bounds}.

\item[(ii)] The quotient operator on $M/N_n$ is nilpotent of exact order $d_n\to\infty$.
For $0\le j\le d_n$, put
\begin{equation}\label{deg:layers}
 L_{n,j}=R_n^{-1}(\ker T_n^j)
 =\{f\in M:z^jf\in N_n\}.
\end{equation}
Then
\[
 N_n=L_{n,0}\subsetneq L_{n,1}\subsetneq\cdots
 \subsetneq L_{n,d_n}=M
\]
is a chain of closed invariant subspaces, with
\[
 \dim(L_{n,j+1}/L_{n,j})=\infty
 \qquad(0\le j<d_n).
\]

\item[(iii)] For $0\le k\le d_n$,
\begin{equation}\label{deg:top}
 \ran T_n^k=\ker T_n^{d_n-k},\qquad
 L_{n,d_n-k}=N_n+A^kM,
\end{equation}
where $A=M_z|_M$.
All these ranges and sums are closed.
\end{enumerate}
\end{theorem}

\begin{proof}
By Theorem~\ref{blk:limit},
\[
 \sigma(T)=\{0\},\qquad
 \Lat(T)=\{\{0\},\mathcal K\}.
\]
Theorem~\ref{ch:chart} and Corollary~\ref{tr:lattice} give $M/N\simeq\mathcal K$, maximality, and quasinilpotence.
Moreover, \eqref{blk:tower-limit} gives
\[
 \norm{T_n-T}\le2\alpha\tau_{n+1},
 \qquad \norm{T_n},\norm T\le\alpha.
\]
Proposition~\ref{ch:bounds} now yields \eqref{deg:endpoints}.

By \eqref{blk:tensor-amplification}, $T_n$ is unitarily equivalent to
\[
 \alpha C_n\otimes I_{\mathcal F_n},
 \qquad \dim\mathcal F_n=\infty.
\]
Since $C_n$ is cyclic nilpotent of exact order $d_n$,
\[
 \ran T_n^k=\ker T_n^{d_n-k}
 \quad(0\le k\le d_n),
\]
and
\[
 \dim\frac{\ker T_n^{j+1}}{\ker T_n^j}
 =\dim\mathcal F_n=\infty
 \quad(0\le j<d_n).
\]
The ranges are closed, and $d_n\to\infty$ by the block construction.

Since $R_n:M\to\mathcal K$ is onto and $R_nA^j=T_n^jR_n$,
\[
 \frac{L_{n,j+1}}{L_{n,j}}
 \simeq\frac{\ker T_n^{j+1}}{\ker T_n^j},
 \qquad
 R_n^{-1}(\ker T_n^j)
 =\{f\in M:A^jf\in N_n\}.
\]
This proves (ii), including the exact nilpotency order of the quotient.

Finally, surjectivity of $R_n$ and $R_nA^k=T_n^kR_n$ give
\[
 N_n+A^kM
 =R_n^{-1}(\ran T_n^k)
 =R_n^{-1}(\ker T_n^{d_n-k})
 =L_{n,d_n-k}.
\]
These sums are closed because $\ran T_n^k$ is closed.
\end{proof}

\subsection{Gap separation and strong limits}

The following lemma is a standard consequence of the perturbation theory of orthogonal projections;
see Kato~\cite[Chapter~I, Section~6.8, Theorem~6.34]{Kato1980}.

\begin{lemma}\label{deg:unit-distance}
Let $E_0,E,L$ be closed subspaces of a Hilbert space.
If $\gap(E_0,E)<1$ and $E_0\subsetneq L$, then
\[
 \gap(L,E)=1.
\]
\end{lemma}

\begin{proof}
Since
\[
\norm{I_E-P_EP_{E_0}|_E}
\le\gap(E_0,E)<1,
\]
we have $P_E(E_0)=E$.
Choose $y\in L\setminus E_0$ and $x\in E_0$ such that $P_Ex=P_Ey$. Then
\[
0\ne y-x\in L\cap E^\perp,
\]
and hence $\gap(L,E)=1$.
\end{proof}

\begin{proposition}\label{deg:gap}
Let $M\subseteq A^2(\D)$ be a closed invariant subspace with $\dim(M\ominus zM)=\infty$,
and let $N_n,N\subsetneq M$ be defined by \eqref{deg:models}.
\begin{enumerate}
\item[(i)] For all sufficiently large $n$,
every closed invariant subspace $N_n\subsetneq L\subsetneq M$ satisfies
\begin{equation}\label{deg:unit-gaps}
 \gap(L,N)=\gap(L,M)=1.
\end{equation}

\item[(ii)] If $n_j\to\infty$ and $N_{n_j}\subsetneq L_j\subsetneq M$ are closed invariant subspaces,
then $(L_j)$ has no gap-convergent subsequence.
\end{enumerate}
Consequently, among proper closed invariant subspaces of $M$,
maximality is not open and nonmaximality is not closed.
\end{proposition}

\begin{proof}
By \eqref{deg:endpoints}, $\gap(N_n,N)<1$ for all sufficiently large $n$.
For $N_n\subsetneq L\subsetneq M$, Lemma~\ref{deg:unit-distance} gives $\gap(L,N)=1$.
Since $M\ominus L\ne\{0\}$, also $\gap(L,M)=1$.

Suppose $n_j\to\infty$ and, along a subsequence, $P_{L_j}\to P_L$ in norm.
Put $A=M_z|_M$.
Since $P_{N_{n_j}}\to P_N$ in norm, passing to the limit in
\[
 P_{L_j}P_{N_{n_j}}=P_{N_{n_j}},\qquad
 P_MP_{L_j}=P_{L_j},\qquad
 (I-P_{L_j})AP_{L_j}=0
\]
gives
\[
 P_LP_N=P_N,\qquad P_MP_L=P_L,\qquad
 (I-P_L)AP_L=0.
\]
Hence $N\subseteq L\subseteq M$ and $L$ is invariant.
By Theorem~\ref{deg:flags}, $N$ is maximal in $M$; thus $L=N$ or $L=M$, contradicting \eqref{deg:unit-gaps}.
Finally, Theorem~\ref{deg:flags} gives strictly intermediate subspaces for all large $n$,
so $N_n$ is nonmaximal, whereas $N_n\to N$ in the gap metric and $N$ is maximal.
\end{proof}

The gap separation does not prevent strong convergence of the associated projections.
The next proposition identifies the limits at fixed positions in the chains.

\begin{proposition}\label{deg:strong}
Let $M\subseteq A^2(\D)$ be a closed invariant subspace with $\dim(M\ominus zM)=\infty$.
Fix the isometry $J:\mathcal K\to M$ with range $M\ominus zM$
and the number $0<\alpha<1$ of Theorem~\ref{deg:flags}.
Let $d_n$ be the nilpotency orders of $T_n$
and let $N_n,N,L_{n,j}$ be defined by \eqref{deg:models} and \eqref{deg:layers}.
For every fixed integer $k\ge1$, as $n\to\infty$ with $d_n>k$,
\begin{equation}\label{deg:strong-limits}
 P_{L_{n,k}}\sot P_N,\qquad
 P_{L_{n,d_n-k}}\sot P_M,
\end{equation}
where the projections act on $A^2(\D)$.
Moreover, for all sufficiently large $n$ and $j\in\{k,d_n-k\}$,
\[
 N_n\subsetneq L_{n,j}\subsetneq M,\qquad
 \gap(L_{n,j},N)=\gap(L_{n,j},M)=1.
\]
\end{proposition}

\begin{proof}
Since $\Lat(T)=\{\{0\},\mathcal K\}$ and $\dim\mathcal K=\infty$,
\[
 \ker T^k=\{0\},\qquad \overline{\ran T^k}=\mathcal K
 \quad(k\ge1).
\]
For fixed $k$, put
\[
 X_n=T_n^kR_n,\qquad X=T^kR_T.
\]
By \eqref{blk:tower-limit} and \eqref{ch:bilipschitz}, $T_n\to T$ and $R_n\to R_T$ in operator norm.
Hence $X_n\to X$ in norm. Moreover,
\[
 \ker X_n=L_{n,k},\qquad \ker X=N.
\]
For $u\in\mathcal K$,
\[
 \norm{P_{L_{n,k}}X^*u}
 =\norm{P_{L_{n,k}}(X^*-X_n^*)u}
 \le\norm{X-X_n}\norm u\longrightarrow0.
\]
Since $\overline{\ran X^*}=N^\perp\cap M$, this gives $P_{L_{n,k}}\to0$ strongly on $N^\perp\cap M$.
For $f\in N$, the inclusion $N_n\subseteq L_{n,k}$ gives
\[
 \norm{(I-P_{L_{n,k}})f}
 \le\norm{(I-P_{N_n})f}\longrightarrow0.
\]
Hence $P_{L_{n,k}}\sot P_N$ on $M$.

Surjectivity of $R_T$ and density of $\ran T^k$ imply
\[
 \overline{N+A^kM}=M,\qquad A=M_z|_M.
\]
By \eqref{deg:top}, $L_{n,d_n-k}=N_n+A^kM$.
Thus, for $f=n_0+A^kh$ with $n_0\in N$ and $h\in M$,
\[
 \norm{(I-P_{L_{n,d_n-k}})f}
 \le\operatorname{dist}(n_0,N_n)
 \le\gap(N_n,N)\norm{n_0}\longrightarrow0.
\]
Density gives $P_{L_{n,d_n-k}}\sot I_M$ on $M$.
All these projections vanish on $M^\perp$, proving \eqref{deg:strong-limits} on $A^2(\D)$.
The final assertions follow from Theorem~\ref{deg:flags} and Proposition~\ref{deg:gap}.
\end{proof}

Table~\ref{tab:limits-chain} compares the strong limits of the projections with the gap distances to $N$ and $M$.
\begin{table}[htbp]
\centering
\caption{Strong limits and gap distances for fixed $k\ge1$.
The constant entries are exact for all sufficiently large $n$ with $d_n>2k$.}
\label{tab:limits-chain}
\smallskip
\renewcommand{\arraystretch}{1.23}
\begin{tabular*}{.94\linewidth}{@{\extracolsep{\fill}}lccc@{}}
\toprule
$E_n$ & $\displaystyle\operatorname*{s-lim}_{n\to\infty}P_{E_n}$
 & $\norm{P_{E_n}-P_N}$ & $\norm{P_{E_n}-P_M}$\\
\midrule
$N_n=L_{n,0}$   & $P_N$ & $\longrightarrow 0$ & $1$\\
$L_{n,k}$       & $P_N$ & $1$ & $1$\\
$L_{n,d_n-k}$   & $P_M$ & $1$ & $1$\\
$M=L_{n,d_n}$   & $P_M$ & $1$ & $0$\\
\bottomrule
\end{tabular*}
\end{table}

The chain, gap, and strong-limit conclusions also hold with a prescribed spectral point $\lambda_0\in\D$.
For $0<\alpha<1-|\lambda_0|$, set
\[
 S_n=\lambda_0I+\alpha\widehat C_n,\quad
 S=\lambda_0I+\alpha C,\quad
 N_n^{(\lambda_0)}=\ker R_{S_n},\quad
 N^{(\lambda_0)}=\ker R_S,
\]
and define
\[
 L_{n,j}^{(\lambda_0)}
 =R_{S_n}^{-1}\bigl(\ker((S_n-\lambda_0 I)^j)\bigr).
\]
Writing $\rho=|\lambda_0|+\alpha<1$, we have
\[
 \gap(N_n^{(\lambda_0)},N^{(\lambda_0)})
 \le 2\alpha K_\rho\tau_{n+1},
\]
and, for every fixed $k\ge1$,
\[
 P_{L_{n,k}^{(\lambda_0)}}\sot P_{N^{(\lambda_0)}},
 \qquad P_{L_{n,d_n-k}^{(\lambda_0)}}\sot P_M.
\]
Indeed, $S_n-\lambda_0I=\alpha\widehat C_n$ and $S-\lambda_0I=\alpha C$;
in the range identities, $A$ is replaced by $A-\lambda_0I$.

For the nonorthogonal realization of Proposition~\ref{app:concrete},
take $M=M_0$ and $\alpha=1/16$, so that $T_n=\widehat C_n/16$ and $T_*=C/16$.
For $S=T_n,T_*$, denote by $R^F_S$ the map in \eqref{tr:series} with $B=B_F$ and parameter $S$.
Write $R_n^F=R^F_{T_n}$ and $R^F=R^F_{T_*}$, and put $H_n=M_zF-FT_n$ and $H=M_zF-FT_*$. Then
\[
 \begin{aligned}
 \norm{R_n^F-R^F}
 &\le\frac{7\norm L}{(1-7/16)^2}\norm{T_n-T_*},\\
 \gap(\ker R_n^F,\ker R^F)
 &\le\frac{224}{9\sqrt7}\,\tau_{n+1},\\
 \norm{H_n-H}
 &\le\frac18\sqrt{\frac{24}{7}}\,\tau_{n+1}.
 \end{aligned}
\]
The first estimate follows from the difference-of-powers identity;
the second uses $R_n^FF=R^FF=I$. 
Define
\begin{equation}\label{deg:explicit-models}
 N_n^F=\ker R_n^F,\qquad
 L_{n,j}^F=(R_n^F)^{-1}(\ker T_n^j)
 \quad(0\le j\le d_n).
\end{equation}
Since $N=\ker R^F$, the preceding estimates imply that $\gap(N_n^F,N)\to0$.
The proof of Theorem~\ref{deg:flags} gives the strict chain
\[
 N_n^F=L_{n,0}^F\subsetneq\cdots
 \subsetneq L_{n,d_n}^F=M
\]
with infinite-dimensional successive quotients.
By Lemma~\ref{deg:unit-distance}, for all sufficiently large $n$ and every $0<j<d_n$,
\[
 \gap(L_{n,j}^F,N)=\gap(L_{n,j}^F,M)=1.
\]
The proof of Proposition~\ref{deg:strong} gives, for every fixed $k\ge1$,
\[
 P_{L_{n,k}^F}\sot P_N,\qquad
 P_{L_{n,d_n-k}^F}\sot P_M.
\]
Moreover, $\sup_j\norm{H_ne_j-He_j}\le\norm{H_n-H}\to0$.
Thus $H_ne_j$ converges to $h_j=He_j$ in the Bergman norm, uniformly in $j$.

\subsection{Local instability of maximality}

The failure of openness in Proposition~\ref{deg:gap} holds for every infinite-dimensional gap
whose quotient operator has spectral radius less than one.
In Theorem~\ref{deg:flags} each successive quotient in the chain is infinite-dimensional.
Here we construct a new sequence $(N'_j)$ and invariant subspaces $L'_j$ with $\dim(L'_j/N'_j)=1$.

\begin{theorem}\label{deg:general-instability}
Let $N\subsetneq M\subseteq A^2(\D)$ be closed invariant subspaces,
with $N$ maximal in $M$ and $\dim(M/N)=\infty$.
Let $Q$ be the quotient operator induced by $M_z|_M$ on $X=M/N$, and suppose $r(Q)<1$.
Then there exist closed invariant subspaces $N'_j\subsetneq L'_j\subsetneq M$ such that
\begin{enumerate}
\item[(i)]
\[
 \gap(N'_j,N)\longrightarrow0,\qquad
 \dim(L'_j/N'_j)=1,\qquad \dim(M/L'_j)=\infty.
\]

\item[(ii)] For all sufficiently large $j$,
every closed invariant subspace $L$ with $N'_j\subsetneq L\subsetneq M$ satisfies
\[
 \gap(L,N)=\gap(L,M)=1.
\]

\item[(iii)] No sequence $(E_j)$ of closed invariant subspaces with $N'_j\subsetneq E_j\subsetneq M$
has a gap-convergent subsequence.
\end{enumerate}
In particular, maximality among proper closed invariant subspaces of $M$ is not open in the gap metric.
\end{theorem}

\begin{proof}
Since $\Lat(Q)=\{\{0\},X\}$ and $\dim X=\infty$,
Corollary~\ref{fib:maximal} gives, for any $\lambda\in\sigma(Q)$,
\[
 \ker(Q-\lambda I)=\{0\},\qquad
 \overline{\ran(Q-\lambda I)}=X,\qquad
 \ran(Q-\lambda I)\ne X.
\]
Hence there exist $x_j\in X$ with
\[
 \norm{x_j}=1,\qquad \norm{(Q-\lambda I)x_j}\longrightarrow0.
\]
Define
\[
 F_jy=-\langle y,x_j\rangle(Q-\lambda I)x_j\quad(y\in X),\qquad
 S_j=Q+F_j.
\]
Then
\[
 \operatorname{rank}F_j\le1,\qquad
 \norm{F_j}\longrightarrow0,\qquad S_jx_j=\lambda x_j.
\]
Since $r(Q)<1$ and the set of operators with spectral radius less than one is norm-open,
$r(S_j)<1$ for large $j$.
Let $q:M\to X$ be the quotient map.
By Theorem~\ref{ch:local-deformation},
\[
 \delta_{S_j}:=\norm{\mathcal R_{S_j}-q}\longrightarrow0.
\]
For sufficiently large $j$, set
\[
 N'_j=\mathcal N(S_j),\qquad
 L'_j=\mathcal R_{S_j}^{-1}(\CCFHComplex x_j).
\]
Theorem~\ref{ch:local-deformation} gives
\[
 \mathcal R_{S_j}A=S_j\mathcal R_{S_j},\qquad
 \mathcal R_{S_j}(M)=X,\qquad
 \gap(N'_j,N)\le\delta_{S_j}\longrightarrow0,
 \quad A=M_z|_M.
\]
Since $S_jx_j=\lambda x_j$, $L'_j$ is invariant, and surjectivity gives
\[
 L'_j/N'_j\simeq\CCFHComplex x_j,\qquad
 M/L'_j\simeq X/\CCFHComplex x_j.
\]
This proves (i).

For $j$ with $\gap(N'_j,N)<1$ and $N'_j\subsetneq L\subsetneq M$,
Lemma~\ref{deg:unit-distance} and $M\ominus L\ne\{0\}$ yield
\[
 \gap(L,N)=\gap(L,M)=1.
\]
To prove (iii), suppose $P_{E_{j_k}}\to P_E$ in norm along a subsequence.
Since $P_{N'_{j_k}}\to P_N$,
\[
 P_EP_N=P_N,\qquad P_MP_E=P_E,\qquad
 (I-P_E)AP_E=0.
\]
Thus $N\subseteq E\subseteq M$ and $E$ is invariant.
Maximality gives $E=N$ or $E=M$, contradicting (ii).
Finally, each $N'_j$ is nonmaximal whereas $N'_j\to N$ in the gap metric.
\end{proof}

Tcaciuc~\cite[Theorem~1.1]{Tcaciuc2022} gives a stronger variant.
There are rank-at-most-one perturbations $F_j\to0$
such that $S_j=Q+F_j$ has a closed invariant subspace $Y_j\subsetneq X$ with
\[
 \dim Y_j=\dim(X/Y_j)=\infty.
\]
For this choice of perturbations, put $\widetilde N_j=\mathcal N(S_j)$
and $\widetilde L_j=\mathcal R_{S_j}^{-1}(Y_j)$ for all sufficiently large $j$.
The local realization gives
\[
 \dim(\widetilde L_j/\widetilde N_j)=\dim(M/\widetilde L_j)=\infty,
\]
with the same gap conclusions.
This variant does not yield the chain and strong-limit conclusions
of Theorem~\ref{deg:flags} and Proposition~\ref{deg:strong}.

\appendix
\section{Finite kernel-sum approximations}\label{seed:appendix}

We approximate the functions $f_j$ in \eqref{seed:generators} by finite sums of Bergman kernels
and the functions $h_j$ in \eqref{app:generators} by rational functions, with explicit error bounds.

Recall from Section~\ref{seed:section} that
\[
 \Lambda=\bigcup_{i\ge1}\Lambda_i,
\]
where $\Lambda_i$ consists of $n_i$ equally spaced points on the circle $|z|=r_i$,
with $r_i$ and $n_i$ given by \eqref{seed:rings}.

\subsection{Specifying the signed weights}

We specify the vectors $w_j^{(k)}$ of Lemma~\ref{seed:weights} by a deterministic selection procedure.
Recall that
\[
 \Lambda^{(j)}=\bigcup_{m\in I_j}\Lambda_m,\qquad
 I_j=\{2^{j-1}(2k-1):k\ge1\},\qquad
 \mathcal P_jc=\sum_{a\in\Lambda^{(j)}}c_aP_a,
\]
where $P_a$ is the Poisson kernel and $dm$ denotes normalized arc length on $\partial\D$.

Fix $j\ge1$.
Starting with $\rho_{j,0}\equiv1$, at stage $k\ge0$
choose a finitely supported vector $c\in\ell^1(\Lambda^{(j)})$ with rational entries such that
\[
 \norm{c}_1<\frac32\,2^{-k},\qquad
 \norm{\rho_{j,k}-\mathcal P_jc}_{L^1(dm)}<2^{-(k+1)}.
\]
Set
\[
 w_j^{(k)}=c,\qquad
 \rho_{j,k+1}=\rho_{j,k}-\mathcal P_jw_j^{(k)}.
\]
Existence follows from the density argument in Lemma~\ref{seed:weights}.
We give a finite verification of the residual inequality.

For $a\in\D$, the Poisson kernel satisfies
\begin{equation}\label{seed:Poisson-derivative}
 \sup_{\theta}
 \left|\frac{d}{d\theta}P_a(e^{i\theta})\right|
 \le\frac4{(1-|a|)^3}.
\end{equation}
Indeed,
\[
 \left|\frac{d}{d\theta}P_a(e^{i\theta})\right|
 \le\frac{2|a|(1-|a|^2)}{(1-|a|)^4}
 \le\frac4{(1-|a|)^3}.
\]
Thus, for any finite real linear combination
\[
 h=c_0+\sum_{a\in F}b_aP_a,
 \qquad F\subseteq\Lambda^{(j)}\text{ finite},
\]
we have
\[
 \operatorname{Lip}(h)
 \le4\sum_{a\in F}\frac{|b_a|}{(1-|a|)^3}.
\]
Writing
\[
 Q_N(h)=\frac1N\sum_{\ell=0}^{N-1}
 \left|h(e^{2\pi i\ell/N})\right|,
\]
the equal-arc quadrature estimate gives
\[
 \left|\norm{h}_{L^1(dm)}-Q_N(h)\right|
 \le\frac{\pi}{N}\operatorname{Lip}(h).
\]
In the quadrature test, $h=\rho_{j,k}-\mathcal P_jc$ has rational coefficients $c_0,b_a$.
Since the points of $\Lambda$ and the roots of unity are algebraic,
each term of $Q_N(h)$ admits rational enclosures of arbitrarily small width.

Enumerate all finitely supported rational vectors $c$ and quadrature precisions in a fixed order.
At stage $k$, select the first candidate for which the preceding estimates certify
\[
 \norm{c}_1<\frac32\,2^{-k},\qquad
 \norm{\rho_{j,k}-\mathcal P_jc}_{L^1(dm)}<2^{-(k+1)}.
\]
The strict inequalities and Lemma~\ref{seed:weights} ensure that each stage terminates.

\subsection{Inverses of finite Gram matrices}

For $m\ge1$, let $\Lambda_{\le m}=\bigcup_{i=1}^m\Lambda_i$.
We regard $\ell^2(\Lambda_{\le m})$ as a subspace of $\ell^2(\Lambda)$ by extending vectors by zero.
Let $\Pi_m$ be the orthogonal projection onto this subspace.

Let $G$ be the Gram operator of the normalized Bergman kernels $(k_a)_{a\in\Lambda}$, as in Lemma~\ref{seed:gram}.
The Gram matrix of $(k_a)_{a\in\Lambda_{\le m}}$ is then
\[
 G^{(m)}=\Pi_m G|_{\ran\Pi_m}.
\]
By \eqref{seed:gram-bound},
\[
 \norm{G^{-1}},\ \norm{(G^{(m)})^{-1}}\le\frac87.
\]
Moreover, \eqref{seed:cross-block} gives
\begin{equation}\label{seed:tail-Gram}
\norm{(I-\Pi_m)G\Pi_m}
\le\frac14\sum_{i=1}^{m}\sum_{k=m+1}^{\infty}4^{-k}
=\frac m{12}4^{-m}=:\beta_m.
\end{equation}

\begin{proposition}\label{seed:finite-approximation}
For $j\ge1$ and $s\ge0$, set
\[
w_j^{[s]}=\sum_{k=0}^{s}w_j^{(k)},\qquad
a_j^{[s]}(a)=
\begin{cases}
|w_j^{[s]}(a)|^{1/2},&a\in\Lambda^{(j)},\\
0,&a\notin\Lambda^{(j)}.
\end{cases}
\]
Choose $m$ such that $\Pi_ma_j^{[s]}=a_j^{[s]}$, and define
\[
b_j^{(m,s)}=(G^{(m)})^{-1}a_j^{[s]},\qquad
f_j^{(m,s)}
=\sum_{a\in\Lambda_{\le m}}
(b_j^{(m,s)})_ak_a.
\]
Then
\begin{equation}\label{seed:finite-error}
\norm{f_j-f_j^{(m,s)}}
\le\sqrt{\frac{24}{7}}\,2^{-(s+1)/2}
+\sqrt{\frac98}\frac{64\sqrt3}{49}\,\beta_m.
\end{equation}
\end{proposition}

\begin{proof}
By \eqref{seed:weight-stages} and $\bigl||u|^{1/2}-|v|^{1/2}\bigr|^2\le|u-v|$,
\[
\begin{aligned}
\norm{a_j-a_j^{[s]}}_2^2
&\le\norm{w_j-w_j^{[s]}}_1
\le3\cdot2^{-(s+1)},\\
\norm{a_j^{[s]}}_2^2
&=\norm{w_j^{[s]}}_1\le3.
\end{aligned}
\]

Put $b=b_j^{(m,s)}$.
Then
\[
\norm{b}_2\le\frac87\sqrt3,\qquad
Gb-a_j^{[s]}=(I-\Pi_m)G\Pi_mb.
\]
Hence \eqref{seed:tail-Gram} gives
\[
\norm{G^{-1}a_j^{[s]}-b}_2
\le\norm{G^{-1}}\,
\norm{(I-\Pi_m)G\Pi_m}\,\norm{b}_2
\le\frac{64\sqrt3}{49}\,\beta_m.
\]

Since $f_j=\mathsf V a_j=\mathsf K G^{-1}a_j$ and $f_j^{(m,s)}=\mathsf Kb$,
Lemma~\ref{seed:gram} yields
\[
\begin{aligned}
\norm{f_j-f_j^{(m,s)}}
&\le\norm{\mathsf V}\norm{a_j-a_j^{[s]}}_2
 +\norm{\mathsf K}\norm{G^{-1}a_j^{[s]}-b}_2\\
&\le\sqrt{\frac{24}{7}}\,2^{-(s+1)/2}
 +\sqrt{\frac98}\frac{64\sqrt3}{49}\,\beta_m,
\end{aligned}
\]
proving \eqref{seed:finite-error}.
\end{proof}

\subsection{Finite approximations of the defining relations}
\label{seed:finite-relations}

Fix $j\ge1$ and $m$ with $j\le d_m$.
Relative to the fixed ordered basis of $\mathcal K\simeq\ell^2$,
let $c^{(m)}=(c_i^{(m)})_{i\ge1}$ be the coordinate vector of $C_me_j/16$, extended by zero for $i>d_m$.
Since $T_*=C/16$, the formula for $h_j$ in \eqref{app:generators}
and the bounds \eqref{blk:tower-limit} and \eqref{seed:FL-bounds} give
\[
\begin{aligned}
 \norm{T_*e_j-c^{(m)}}_{\ell^2}&\le\frac18\tau_{m+1},\\
 \norm{h_j-\bigl(zf_j-\sum_{i=1}^{d_m}c_i^{(m)}f_i\bigr)}_{A^2(\D)}
 &\le\frac18\sqrt{\frac{24}{7}}\,\tau_{m+1}.
\end{aligned}
\]

For $1\le i\le d_m$, choose $m_i,s_i$ as in Proposition~\ref{seed:finite-approximation},
and set $g_i=f_i^{(m_i,s_i)}$, so that $\norm{f_i-g_i}\le\epsilon_i$, where
\[
 \epsilon_i=\sqrt{\frac{24}{7}}\,2^{-(s_i+1)/2}
 +\sqrt{\frac98}\frac{64\sqrt3}{49}\,\beta_{m_i}.
\]
Set
\[
 h_j^{(m)}=zg_j-\sum_{i=1}^{d_m}c_i^{(m)}g_i.
\]
Since $\norm{M_z}\le1$,
\[
 \norm{h_j-h_j^{(m)}}
 \le\frac18\sqrt{\frac{24}{7}}\,\tau_{m+1}
 +\epsilon_j+\sum_{i=1}^{d_m}|c_i^{(m)}|\epsilon_i.
\]
For each fixed $j$, the right-hand side can be made arbitrarily small
by increasing $m$ and then refining the finitely many approximations $g_i$.
Thus $h_j$ admits finite rational-function approximations in Bergman norm, and hence locally uniformly on $\D$. 
Since each kernel $k_a(z)=(1-|a|^2)/(1-\overline a z)^2$, $a\in\D$, has no poles in $\overline{\D}$,
neither $g_j$ nor $h_j^{(m)}$ has a pole in $\overline{\D}$.

\newpage

\begingroup
\renewcommand{\addcontentsline}[3]{}
\subsection*{Funding}
\leavevmode\par
\endgroup

\vspace{\baselineskip}
\noindent

G.~Cheng is supported by the National Natural Science Foundation of China (NSFC), grant no.~12371126.
X.~Fang is supported by the National Science and Technology Council (NSTC), Taiwan, grant no.~114-2115-M-A49-003-MY3.
S. Hou is supported by the National Natural Science Foundation of China (NSFC), grant no.~12371133.

\vspace{5mm}

\begingroup
\renewcommand{\addcontentsline}[3]{}
\subsection*{Use of AI}
\leavevmode\par
\endgroup

\vspace{\baselineskip}
\noindent

OpenAI's ChatGPT was used extensively in the exploration and development of the arguments.
It was also used to prepare the exposition and \LaTeX{} source.
The finite-block method is credited to Claude (Anthropic) \cite{Claude2026},
with its stated antecedents described in the introduction.
A separate Lean formalization of Claude's original construction
is available in the GitHub repository linked in \cite{Claude2026}.
We have not rerun that formalization.
This paper is self-contained; the authors take full responsibility for all mathematical content.

\providecommand{\bysame}{\leavevmode\hbox to3em{\hrulefill}\thinspace}
\providecommand{\MR}{\relax\ifhmode\unskip\space\fi MR }
\providecommand{\MRhref}[2]{%
  \href{http://www.ams.org/mathscinet-getitem?mr=#1}{#2}
}
\providecommand{\href}[2]{#2}
\ifdefined\XeTeXversion\else
  \microtypesetup{expansion=false}
\fi
\renewcommand{\bibliofont}{\small}

\end{document}